\documentclass[11pt]{article}
\usepackage{mathrsfs,amssymb,amsthm}
\usepackage[hidelinks,linktoc=all]{hyperref}
\usepackage{amsmath,amscd}
\usepackage{pslatex}
\usepackage[title]{appendix}
\usepackage{needspace}

\makeatletter
\renewcommand\section{\@startsection{section}{1}{\z@}%
  {-2.7ex plus -.7ex minus -.2ex}{1.6ex plus .2ex}{\normalfont\Large\bfseries}}
\renewcommand\subsection{\@startsection{subsection}{2}{\z@}%
  {-2.3ex plus -.6ex minus -.2ex}{1.1ex plus .2ex}{\normalfont\large\bfseries}}
\makeatother

\begin{document}
\setlength{\topsep}{6pt plus 2pt minus 2pt}
\setlength{\partopsep}{1pt plus 1pt minus 1pt}
\frenchspacing
\brokenpenalty=10000
\lefthyphenmin=3
\righthyphenmin=3
\hyphenation{Theorem Theorems Lemma Lemmas Corollary Corollaries Proposition Propositions Remark Remarks Example Examples Criterion Section Appendix}

\newtheorem{Theo}{Theorem}[section]
\newtheorem{GSCquestion}{Question}
\renewcommand{\theGSCquestion}{\Alph{GSCquestion}}
\newtheorem{Crit}[Theo]{Criterion}
\newtheorem{Prop}[Theo]{Proposition}
\newtheorem{Lem}[Theo]{Lemma}
\newtheorem{Koro}[Theo]{Corollary}
\theoremstyle{definition}
\newtheorem{Rem}[Theo]{Remark}
\newtheorem{Ex}[Theo]{Example}

\renewcommand{\labelenumi}{\textup{(\arabic{enumi})}}
\renewcommand{\theenumi}{\arabic{enumi}}

% Keep the spacing of numbered assertions uniform throughout the paper.
\makeatletter
\let\gsc@enumerate\enumerate
\renewcommand{\enumerate}{%
  \def\@listi{\leftmargin\leftmargini
    \topsep 4pt plus 1pt minus 1pt
    \parsep 0pt
    \itemsep 3pt plus 1pt minus 1pt}%
  \gsc@enumerate}
\makeatother

\newcommand{\add}{{\rm add}}
\newcommand{\con}{{\rm con}}
\newcommand{\gd}{{\rm gldim}}
\newcommand{\sd}{{\rm stdim}}
\newcommand{\sr}{{\rm sr}}
\newcommand{\dm}{{\rm domdim}}
\newcommand{\cdm}{{\rm codomdim}}
\newcommand{\tdim}{{\rm dim}}
\newcommand{\E}{{\rm E}}
\newcommand{\Mor}{{\rm Morph}}
\newcommand{\End}{{\rm End}}
\newcommand{\ind}{{\rm ind}}
\newcommand{\rsd}{{\rm resdim}}
\newcommand{\rd} {{\rm rd}}
\newcommand{\ol}{\overline}
\newcommand{\overpr}{$\hfill\square$}
\newcommand{\rad}{{\rm rad}}
\newcommand{\soc}{{\rm soc}}
\renewcommand{\top}{{\rm top}}
\newcommand{\pd}{{\rm pdim}}
\newcommand{\id}{{\rm idim}}
\newcommand{\fld}{{\rm fdim}}
\newcommand{\Fac}{{\rm Fac}}
\newcommand{\Gen}{{\rm Gen}}
\newcommand{\fd} {{\rm findim}}
\newcommand{\Fd} {{\rm Findim}}
\newcommand{\Pf}[1]{{\mathscr P}^{<\infty}(#1)}
\newcommand{\DTr}{{\rm DTr}}
\newcommand{\cpx}[1]{#1^{\bullet}}
\newcommand{\D}[1]{{\mathscr D}(#1)}
\newcommand{\Dz}[1]{{\mathscr D}^+(#1)}
\newcommand{\Df}[1]{{\mathscr D}^-(#1)}
\newcommand{\Db}[1]{{\mathscr D}^b(#1)}
\newcommand{\C}[1]{{\mathscr C}(#1)}
\newcommand{\Cz}[1]{{\mathscr C}^+(#1)}
\newcommand{\Cf}[1]{{\mathscr C}^-(#1)}
\newcommand{\Cb}[1]{{\mathscr C}^b(#1)}
\newcommand{\Dc}[1]{{\mathscr D}^c(#1)}
\newcommand{\K}[1]{{\mathscr K}(#1)}
\newcommand{\Kz}[1]{{\mathscr K}^+(#1)}
\newcommand{\Kf}[1]{{\mathscr  K}^-(#1)}
\newcommand{\Kb}[1]{{\mathscr K}^b(#1)}
\newcommand{\DF}[1]{{\mathscr D}_F(#1)}
\newcommand{\Kac}[1]{{\mathscr K}_{\rm ac}(#1)}
\newcommand{\Keac}[1]{{\mathscr K}_{\mbox{\rm e-ac}}(#1)}
\newcommand{\modcat}{\ensuremath{\mbox{{\rm -mod}}}}
\newcommand{\Modcat}{\ensuremath{\mbox{{\rm -Mod}}}}
\newcommand{\Spec}{{\rm Spec}}
\newcommand{\stmc}[1]{#1\mbox{{\rm -{\underline{mod}}}}}
\newcommand{\Stmc}[1]{#1\mbox{{\rm -{\underline{Mod}}}}}
\newcommand{\prj}[1]{#1\mbox{{\rm -proj}}}
\newcommand{\inj}[1]{#1\mbox{{\rm -inj}}}
\newcommand{\Prj}[1]{#1\mbox{{\rm -Proj}}}
\newcommand{\Inj}[1]{#1\mbox{{\rm -Inj}}}
\newcommand{\PI}[1]{#1\mbox{{\rm -Prinj}}}
\newcommand{\GP}[1]{#1\mbox{{\rm -GProj}}}
\newcommand{\GI}[1]{#1\mbox{{\rm -GInj}}}
\newcommand{\gp}[1]{#1\mbox{{\rm -Gproj}}}
\newcommand{\gi}[1]{#1\mbox{{\rm -Ginj}}}
\newcommand{\opp}{^{\rm op}}
\newcommand{\otimesL}{\otimes^{\mathbb L}}
\newcommand{\rHom}{\mathbb R\!\operatorname{Hom}}
\newcommand{\pdim}{\pd}
\newcommand{\Hom}{{\rm Hom}}
\newcommand{\Coker}{{\rm Coker}}
\newcommand{ \Ker  }{{\rm Ker}}
\newcommand{ \Cone }{{\rm Con}}
\newcommand{ \Img  }{{\rm Im}}
\newcommand{\Ext}{{\rm Ext}}
\newcommand{\StHom}{{\rm \underline{Hom}}}
\newcommand{\StEnd}{{\rm \underline{End}}}
\newcommand{\KK}{I\!\!K}
\newcommand{\gm}{{\rm _{\Gamma_M}}}
\newcommand{\gmr}{{\rm _{\Gamma_M^R}}}
\def\vez{\varepsilon}\def\bz{\bigoplus}  \def\sz {\oplus}
\def\epa{\xrightarrow} \def\inja{\hookrightarrow}
\newcommand{\lra}{\longrightarrow}
\newcommand{\llra}{\longleftarrow}
\newcommand{\lraf}[1]{\stackrel{#1}{\lra}}
\newcommand{\llaf}[1]{\stackrel{#1}{\llra}}
\newcommand{\ra}{\rightarrow}
\newcommand{\dk}{{\rm dim_{_{k}}}}
\newcommand{\holim}{{\rm Holim}}
\newcommand{\hocolim}{{\rm Hocolim}}
\newcommand{\colim}{{\rm colim\, }}
\newcommand{\limt}{{\rm lim\, }}
\newcommand{\Add}{{\rm Add }}
\newcommand{\Prod}{{\rm Prod }}
\newcommand{\Tor}{{\rm Tor}}
\newcommand{\Cogen}{{\rm Cogen}}
\newcommand{\Tria}{{\rm Tria}}
\newcommand{\Loc}{{\rm Loc}}
\newcommand{\Coloc}{{\rm Coloc}}
\newcommand{\tria}{{\rm tria}}
\newcommand{\Con}{{\rm Con}}
\newcommand{\Thick}{{\rm Thick}}
\newcommand{\thick}{{\rm thick}}
\newcommand{\Sum}{{\rm Sum}}

{\Large\bfseries
\begin{center}
Gorenstein symmetry for trivial extensions\\
of finite-dimensional algebras
\end{center}}
\hypersetup{pdftitle={Gorenstein symmetry for trivial extensions of finite-dimensional algebras},
pdfauthor={Hongxing Chen and Jiangsheng Hu},
  pdfkeywords={Derived tensor product, Gorenstein symmetry conjecture, Thick subcategory, Trivial extension}}
\begingroup
\renewcommand{\thefootnote}{}
\medskip\centerline{\textbf{Hongxing Chen and Jiangsheng Hu}}
\endgroup

\begin{abstract}
We study when Gorenstein symmetry passes to trivial extensions of finite-dimensional algebras over an arbitrary field.
Suppose that the base algebra is Iwanaga--Gorenstein and that the extension has finite left self-injective dimension $d$.
We prove that the extension has finite right self-injective dimension if and only if the descending chain of thick subcategories generated by successive derived tensor powers of the bimodule stabilizes.
The stabilization index is then at most $d+1$, and this bound is sharp even for semisimple base algebras.
A key step in the proof is a semiorthogonal analogue of the Fitting decomposition.
Every trivial extension of a self-injective or piecewise hereditary algebra satisfies Gorenstein symmetry.
The same holds for any Iwanaga--Gorenstein algebra whose category of perfect complexes satisfies the descending chain condition on finitely generated thick subcategories.
If the base satisfies Gorenstein symmetry, so does the extension whenever the bimodule is projective on at least one side or is a direct sum of at least two copies of the same bimodule.
Finally, from any counterexample to the Gorenstein symmetry conjecture we construct a trivial extension for which the chain is strictly descending although all its terms are equivalent.
\end{abstract}

\begingroup
\footnotesize
\makeatletter
\renewcommand*\l@section[2]{%
  \addpenalty{-\@highpenalty}\addvspace{.55em}%
  \begingroup\bfseries\parindent\z@\parfillskip\z@\@tempdima 1.5em
  \leavevmode #1\hfil\nobreak\hb@xt@\@pnumwidth{\hss #2}\par\endgroup}
\makeatother
\tableofcontents
\endgroup
\clearpage

\addtolength{\abovedisplayskip}{-3.5pt}\addtolength{\belowdisplayskip}{-3.5pt}
\section{Introduction}

A finite-dimensional algebra satisfies \emph{Gorenstein symmetry} if its left and right self-injective dimensions are either both finite or both infinite.
The Gorenstein symmetry conjecture asserts that every finite-dimensional algebra has this property (see~\cite[p.~410, \mbox{Conjecture}~(13)]{ARS}).

Enomoto recently announced a counterexample over every field (see~\cite[Theorem~7.5]{Enomoto}).
Following the same approach, Tang proposed a shorter, self-contained proof (see~\cite[Theorem~1.1]{TangShort}).
These developments draw attention to the classes of algebras that satisfy Gorenstein symmetry and the constructions that preserve it.

Gorenstein symmetry is known for algebras satisfying Auslander's condition on vanishing of cohomology on both sides (see~\cite[Theorem~B]{ChristensenHolm}).
It also holds for endomorphism algebras of almost $n$-ortho-symmetric generator-cogenerators (see~\cite[Corollary~3.24]{ChenKoenig}) and stable Auslander algebras of connected nonsemisimple Nakayama algebras given by bound quivers (see~\cite[Theorem~D]{GiatagantzidisEtAl}).
Further examples include all virtually Gorenstein algebras, in particular all algebras of finite representation type (see~\cite[Example~8.4\textup{(1)} and Theorem~11.4]{Beligiannis}).

We study when Gorenstein symmetry passes to trivial extensions.
Unless otherwise stated, all algebras, modules and bimodules are finite-dimensional over a fixed field~$k$.
An algebra is \emph{Iwanaga--Gorenstein} if both its self-injective dimensions are finite.
For an algebra $R$ and an $R$-bimodule $M$, let $A=R\ltimes M$ be the corresponding trivial extension.

\begin{GSCquestion}\label{intro:question-pair}
If $R$ satisfies Gorenstein symmetry, under what conditions on $M$ does $R\ltimes M$ also satisfy it?
\end{GSCquestion}

Preservation for all such pairs $(R,M)$ is equivalent to the conjecture itself by Theorem~\ref{intro:transfer}.
For self-injective or piecewise hereditary $R$, we prove that $R\ltimes M$ satisfies Gorenstein symmetry for every $R$-bimodule $M$.

\subsection{The stabilization criterion}

Our main result relates Gorenstein symmetry for $A$ to the stabilization of a descending chain of thick subcategories in $\operatorname{per}(R)$, the category of perfect complexes over $R$.

Let $F=M\otimesL_R\mathord{-}$ act on the derived category of left $R$-modules.
When $F$ preserves $\operatorname{per}(R)$, the successive derived tensor powers of $M$ give the chain
\[
 \operatorname{per}(R)=\mathcal T_0\supseteq\mathcal T_1\supseteq\mathcal T_2\supseteq\cdots,
 \qquad \mathcal T_n=\thick(F^nR).
\]
Our criterion for finite right self-injective dimension requires just one equality in this chain.

\Needspace{5\baselineskip}
\begin{Theo}\label{intro:completion}
Suppose that $A$ has finite left self-injective dimension $d$.
Assume that $R$ is Iwanaga--Gorenstein, or that $R$ satisfies Gorenstein symmetry and $M$ has finite projective dimension over $R$ on at least one side.
Then $F$ preserves $\operatorname{per}(R)$, and the following are equivalent.

\begin{enumerate}
\item $A$ has finite right self-injective dimension.
\item The descending chain $(\mathcal T_n)_{n\ge0}$ stabilizes.
\item $\mathcal T_{d+1}=\mathcal T_{d+2}$.
\end{enumerate}
\end{Theo}

For $n\ge d+1$, $F$ already induces an equivalence $\mathcal T_n\to\mathcal T_{n+1}$. What matters in \textup{(3)} is whether these equivalent subcategories \emph{coincide} in $\operatorname{per}(R)$. The bound $d+1$ on the stabilization index is sharp even for semisimple $R$ (Example~\ref{selfinj:sharp}).

For Iwanaga--Gorenstein $R$, the implication \textup{(1)}$\Rightarrow$\textup{(2)} follows from work of Minamoto and Yamaura (see~\cite[Theorem~4.1 and Lemma~4.16\textup{(1)}]{MY2}).
Their two-sided criterion for $A$ to be Iwanaga--Gorenstein assumes that $M$ has finite projective dimension on both sides and is formulated in terms of an admissible subcategory of $\operatorname{per}(R)$ (see~\cite[Theorem~4.10]{MY2}).
For the converse, we must show that stabilization forces the stable term to be admissible and the right $R$-module $M$ to have finite projective dimension.

We prove a semiorthogonal analogue of the Fitting decomposition for exact endofunctors of triangulated categories (Theorem~\ref{abstract:fitting}).
Minamoto and Yamaura's one-sided criterion \cite[Theorem~5.10]{MY1} supplies the required condition on morphisms.
When the chain stabilizes, $F$ acts as an autoequivalence on the stable term and nilpotently on its right orthogonal.
To obtain a right adjoint to the inclusion, we apply a high power of $F$ and then invert it on the stable term.
Using this adjoint and a comparison in the singularity category, we prove that the right $R$-module $M$ has finite projective dimension (Corollary~\ref{extension:right-perfectness}).

Under the alternative hypotheses on $R$ and $M$ in Theorem~\ref{intro:completion}, finite left self-injective dimension of $A$ and stabilization together force $R$ to be Iwanaga--Gorenstein.

Section~\ref{layers:section} shows how to test stabilization in smaller categories. Once stabilization is known on an $F$-invariant thick subcategory, it suffices to check it on the idempotent completion of the Verdier quotient (Proposition~\ref{abstract:gluing}).
If a positive power of $F$ preserves a finite filtration by finitely generated thick subcategories, we can use different criteria on the successive quotients (Corollary~\ref{abstract:flag-criteria}).

\Needspace{8\baselineskip}
\subsection{Preservation of Gorenstein symmetry}

Our answer to Question~\ref{intro:question-pair} applies even when both self-injective dimensions of $R$ are infinite.
For a left $R$-module $X$, we write $\pd_R(X)$ and $\id_R(X)$ for its projective and injective dimensions, respectively.

\begin{Theo}\label{intro:preservation}
Suppose that $R$ satisfies Gorenstein symmetry. Then $A$ satisfies Gorenstein symmetry in each of the following cases.
\begin{enumerate}
\item $M$ is projective as a left $R$-module or as a right $R$-module.
\item $\pd_R(M)<\infty$ and $M=Me$ for some primitive idempotent $e\in R$.
\item $M$ is a direct sum of at least two copies of the same $R$-bimodule.
\end{enumerate}
\end{Theo}

In \textup{(1)}, suppose that $M_R$ is projective and $A$ has finite left self-injective dimension.
For the left adjoint $L$ of $F$ on $\operatorname{per}(R)$, the Euler pairing shows that only finitely many isomorphism classes occur among the $L^nR$. We use this repetition to prove stabilization (Proposition~\ref{extension:projective-stabilization}).

Part~\textup{(1)} fails in general for infinite-dimensional algebras. In characteristic different from two, Shaul constructs a two-sided noetherian hereditary algebra $R$ and an $R$-bimodule $M$ with $M_R$ free of rank one such that $R\ltimes M$ fails Gorenstein symmetry (see~\cite[Theorem~3.40 and Corollary~3.41]{Shaul}).

Part~\textup{(2)} applies in particular when the left $R$-module $M$ is indecomposable of finite projective dimension.
Part~\textup{(3)} requires no bound on projective dimensions and follows from a result on removing bimodule summands (Theorem~\ref{closure:multiplicities}).

We next ask for which bases $R$ the extension $R\ltimes M$ satisfies Gorenstein symmetry for \emph{every} $R$-bimodule $M$.
For algebras of finite representation type this follows from Wei's results (see~\cite[Corollaries~2.4 and~2.9]{Wei}).
We prove it for all self-injective algebras $R$. For such $R$ with $t$ simple left $R$-modules up to isomorphism, the self-injective dimensions of $A$, when finite, are at most $t-1$. This bound is sharp (Theorem~\ref{selfinj:symmetry} and Example~\ref{selfinj:sharp}).

\Needspace{5\baselineskip}
Section~\ref{layers:section} gives two further cases. Here \textup{(FDCC)} denotes the descending chain condition on finitely generated thick subcategories.

\smallskip
\noindent\textbf{Corollary~\ref{hereditary:extensions}.}\enspace\textit{Suppose that $R$ is piecewise hereditary, or that $R$ is Iwanaga--Gorenstein and $\operatorname{per}(R)$ satisfies \textup{(FDCC)}.
Then $A$ satisfies Gorenstein symmetry for every $R$-bimodule $M$.}
\smallskip

By Theorem~\ref{intro:completion} and passage to opposite algebras, it suffices to prove stabilization when $A$ has finite left self-injective dimension.
Under \textup{(FDCC)}, this follows since each $\mathcal T_n$ has a single generator.
For piecewise hereditary $R$, however, \textup{(FDCC)} can fail, as it does for every connected wild hereditary algebra over an algebraically closed field (Theorem~\ref{hereditary:fdcc-type}).

Tang proved the result for algebras derived equivalent to hereditary algebras (see~\cite[Theorem~1.1]{Tang}).
We adapt his argument with the Euler pairing (see~\cite[proof of Theorem~3.4]{Tang}) to verify the orthogonality criterion for stabilization (Lemma~\ref{abstract:equivalences}\textup{(3)} and Theorem~\ref{hereditary:heart-stabilization}).
This also covers algebras derived equivalent to split canonical algebras with distinct $k$-rational marked points (Remark~\ref{layers:canonical}).

\Needspace{7\baselineskip}
Our results for self-injective and piecewise hereditary algebras suggest the following question.

\begin{GSCquestion}\label{intro:question-ig}
Does $R\ltimes M$ satisfy Gorenstein symmetry for every $R$-bimodule $M$ in the following cases?
\begin{enumerate}
\item $R$ has self-injective dimension one on both sides.
\item $R$ has finite global dimension.
\end{enumerate}
\end{GSCquestion}

In both cases, Theorem~\ref{intro:completion} and passage to opposite algebras reduce the question to proving that the chain $(\mathcal T_n)_{n\ge0}$ stabilizes whenever $R\ltimes M$ has finite left self-injective dimension.

\subsection{Failure of stabilization}

In Enomoto's construction, a thick subcategory admits a fully faithful endofunctor with proper essential image (see~\cite[Setting~2.3 and Theorem~2.4]{Enomoto}).
Starting from any counterexample to the conjecture, we realize this phenomenon on all of $\operatorname{per}(R)$ by a derived tensor functor.

\Needspace{9\baselineskip}
\begin{Theo}\label{intro:transfer}
Suppose that the Gorenstein symmetry conjecture fails over $k$. Then there exist a finite-dimensional $k$-algebra $R$ satisfying Gorenstein symmetry and an indecomposable $R$-bimodule $M$ such that the following hold.
\begin{enumerate}
\item The trivial extension $A=R\ltimes M$ has finite left and infinite right self-injective dimension.
\item The functor $F$ is fully faithful on $\operatorname{per}(R)$, and
\[
 \operatorname{per}(R)=\mathcal T_0\supsetneq\mathcal T_1\supsetneq\mathcal T_2\supsetneq\cdots.
\]
\end{enumerate}
\end{Theo}

Each $F^n$ induces an equivalence $\operatorname{per}(R)\to\mathcal T_n$, so equality in Theorem~\ref{intro:completion}\textup{(3)} is essential.

For $M\oplus M$, the $n$th derived tensor power is a direct sum of $2^n$ copies of $F^nR$. The chain is unchanged, but $R\ltimes(M\oplus M)$ satisfies Gorenstein symmetry by Theorem~\ref{intro:preservation}\textup{(3)}. Since the left $R$-module $M$ is perfect, Theorem~\ref{intro:completion} forces both self-injective dimensions of this extension to be infinite.

Both self-injective dimensions of $R$ are infinite (Theorem~\ref{transfer:detail}), so neither case of Question~\ref{intro:question-ig} arises.

After the preliminaries in Section~\ref{prelim:section}, we prove Theorems~\ref{intro:completion}, \ref{intro:preservation} and~\ref{intro:transfer} in Sections~\ref{abstract:section}, \ref{preservation:section} and~\ref{reduction:section}, respectively. Sections~\ref{layers:section} and~\ref{classes:section} give criteria and applications. Appendix~\ref{hered:appendix} treats hereditary categories.

\section{Preliminaries}\label{prelim:section}

We recall Minamoto and Yamaura's criterion for finite left self-injective dimension of $A$ and relate it to the action of the derived tensor functor on morphisms.

\subsection{Modules and triangulated categories}\label{prelim:notation}

All algebras are nonzero, associative and unital. All modules are unital. Unless otherwise specified, an $R$-module is a left $R$-module. The two $k$-actions on a
bimodule agree. For an $R$-bimodule $L$, we write ${}_RL$ and $L_R$ for
its underlying left and right $R$-modules, respectively. We compose morphisms from right to left.
Unless otherwise stated, categories and functors are linear over the ground field, and equivalences of triangulated categories are triangle equivalences.
A category is essentially small if the isomorphism classes of its objects form a set. It is idempotent-complete if every idempotent splits.
All subcategories are full and closed under isomorphism.

\vspace{-0.5\baselineskip}
\paragraph{Algebras and modules.}
For an algebra $R$, write $R^{\rm op}$ for its opposite algebra, $R^e=R\otimes_kR^{\rm op}$ for its enveloping algebra, and $Z(R)$ for its center.
We regard an $R$-bimodule $L$ as a left $R^e$-module
via \mbox{$(r\otimes s^{\rm op})x=rxs$} for $r,s\in R$ and $x\in L$. For an $R$-$E$-bimodule $L$, the \emph{opposite bimodule}
$L^{\rm op}$ has the same underlying vector space, with
$E^{\rm op}$-$R^{\rm op}$-action $s^{\rm op}xr^{\rm op}=rxs$
for $r\in R$, $s\in E$ and $x\in L$. We apply this construction degreewise~to~complexes.
The duality $D=\Hom_k(-,k)$ between finite-dimensional left and right
$R$-modules extends to their bounded derived categories by reversing degrees,
with $H^i(DX)\simeq DH^{-i}(X)$.

For an $R$-bimodule $L$, the bimodule structure on $DL$ is given by
$(a\lambda b)(z)=\lambda(bza)$ for $a,b\in R$, $\lambda\in DL$ and $z\in L$.
We write $R\text{-}\mathrm{mod}$ for the category of finite-dimensional left $R$-modules.
Its full subcategories of projective and injective left $R$-modules are denoted by
$R\text{-}\mathrm{proj}$ and $R\text{-}\mathrm{inj}$, respectively.
For an object $L$ of an additive category, let $L^{\oplus n}$ be the direct sum of $n$ copies of $L$. Then $\add(L)$ consists of all direct summands of such sums for $n\ge0$.
For a collection of objects, we use the same notation and allow finite direct sums of objects from the collection.
For a quiver $Q$, we write $kQ$ for its path algebra and compose paths from right to left.
We denote the Jacobson radical of $R$ by $\rad(R)$ and call $R$ \emph{local} if $R/\rad(R)$ is a~division~algebra.

For right $R$-modules we use $\pd_{R^{\rm op}}$ and $\id_{R^{\rm op}}$ for projective and injective dimension, respectively.
An algebra $R$ is \emph{self-injective} if the left and right regular $R$-modules are injective.
It is \emph{hereditary} if its global dimension $\gd(R)$ is at most one.

\vspace{-0.5\baselineskip}
\paragraph{Complexes and derived categories.}
We use cohomological indexing and write each complex as
\mbox{$P^\bullet=(P^j,d_P^j)_{j\in\mathbb Z}$}. Our shift convention is
$(P^\bullet[a])^j=P^{j+a}$ with differential $d_{P[a]}^j=(-1)^a d_P^{j+a}$. Modules are
concentrated in degree zero, and their projective resolutions are placed in nonpositive degrees.

For an additive category $\mathcal A$, write $\Kb{\mathcal A}$ for the
homotopy category of bounded complexes in $\mathcal A$. We use
$\Db{R}=\Db{R\text{-}\mathrm{mod}}$ for the bounded derived category of finite-dimensional
left $R$-modules and $\D{R}$ for the unbounded derived category
of all left $R$-modules. We regard $\Db{R}$ as the full subcategory of $\D{R}$
consisting of complexes with bounded, finite-dimensional cohomology. An object of $\Db{R}$ is \emph{perfect} if it is isomorphic to a bounded
complex of finitely generated projective left $R$-modules. We write $\operatorname{per}(R)$
for the full subcategory of perfect objects and identify it with
$\Kb{R\text{-}\mathrm{proj}}$ via the canonical fully faithful functor. Similarly,
we identify $\Kb{R\text{-}\mathrm{inj}}$ with its
essential image in $\Db{R}$, consisting of the objects isomorphic to bounded complexes of
finite-dimensional injective left $R$-modules. If $\gd(R)<\infty$, then
$\Db{R}=\Kb{R\text{-}\mathrm{proj}}=\Kb{R\text{-}\mathrm{inj}}$.

We write $U\otimesL_R V$ for the derived tensor product of a complex $U$ of right $R$-modules and a complex $V$ of left $R$-modules. For complexes $X$ and $Y$ of left $R$-modules, we write $\rHom_R(X,Y)$ for their derived Hom. For complexes of right $R$-modules we use $\rHom_{R^{\rm op}}(X,Y)$. For finite-dimensional left
$R$-modules $U,V$, we use the canonical identification
$\Hom_{\Db{R}}(U,V[a])\simeq\Ext_R^a(U,V)$ for $a\ge0$ and $\Hom_{\Db{R}}(U,V[a])=0$ for $a<0$. If $U$ is a right $R$-module and $V$ a left
$R$-module, then $\Tor_i^R(U,V)\simeq H^{-i}(U\otimesL_RV)$ for every $i\ge0$.

For a complex $X\in\D{R}$ and an integer $d$, we write $\id_R(X)\le d$ if $X$ has an
injective resolution $X\to I^\bullet$ with $I^j=0$ for $j>d$
(see~\cite[Definitions~3.1 and~3.2(2)]{MY1}). Here each $I^j$ is an injective left $R$-module and every cochain
map from an acyclic complex to $I^\bullet$ is null-homotopic. We say that $X$ has
\emph{finite injective dimension} if such a $d$ exists. For $X\in\Db{R}$, this is
equivalent to $X\in\Kb{R\text{-}\mathrm{inj}}$.

An object $X$ of $\Db{R}$ is perfect if and only if,
for each $Y\in\Db{R}$, $\Hom_{\Db{R}}(X,Y[i])=0$ for all sufficiently large $i$.
A bounded complex of projective left $R$-modules has this vanishing. Conversely, take $Y=R/\rad(R)$
and a bounded-above minimal projective resolution $P^\bullet$ of $X$.
Minimality makes the differentials in $\Hom_R(P^\bullet,Y)$ zero, so
$\Hom_{\Db{R}}(X,Y[i])\simeq\Hom_R(P^{-i},Y)$. Every nonzero $P^{-i}$ has a simple quotient
isomorphic to a summand of $Y$, so $P^{-i}=0$ for all sufficiently large $i$.
Dually, an object $X\in\Db{R}$ belongs to $\Kb{R\text{-}\mathrm{inj}}$ if and only if, for every $Y\in\Db{R}$, one has $\Hom_{\Db{R}}(Y,X[i])=0$ for all sufficiently large $i$.

\vspace{-0.5\baselineskip}
\paragraph{Thick subcategories and generators.}
For a collection $\mathcal C$
of objects of a triangulated category $\mathcal K$, let $\thick_{\mathcal K}(\mathcal C)$
be the smallest triangulated subcategory containing $\mathcal C$ and closed under
direct summands. We omit the subscript when the category is clear and write
$\thick_R(\mathcal C)$ when it is $\D{R}$. An object $C$ is a \emph{classical generator}
of $\mathcal K$ if $\mathcal K=\thick(C)$. We write $\Cone(f)$ for a cone of a
morphism $f$. An exact functor between triangulated categories is a triangle functor.

A thick subcategory is \emph{finitely generated} if it has a classical generator, equivalently if it is the thick closure of a finite set of objects.
Condition \textup{(FDCC)} means that descending chains of finitely generated thick subcategories stabilize.
It passes to thick subcategories and is invariant under triangle equivalences.

An object $P$ of a triangulated category is a \emph{strong generator} if every object can be obtained
from shifts of $P$ by taking finite direct sums, direct summands and a uniformly bounded number of successive extensions.
For any algebra $B$, the direct sum of the simple left \mbox{$B$-modules}, one from each isomorphism class, strongly generates $\Db{B}$.
Indeed, if $J=\rad(B)$ and $J^\ell=0$, the filtration of a bounded complex
$X^\bullet$ by $J^hX^\bullet$ has at most $\ell$ successive quotients. Each is a
bounded complex over the semisimple algebra $B/J$, hence a finite direct sum of
shifts of simple left $B$-modules in $\Db{B}$.

\vspace{-0.5\baselineskip}
\paragraph{Admissibility and Serre duality.}
For a full subcategory $\mathcal U\subseteq\mathcal K$, its \emph{right perpendicular} is
$\mathcal U^\perp=\{X\in\mathcal K\mid\Hom_{\mathcal K}(U,X[r])=0\text{ for all }U\in\mathcal U,r\in\mathbb Z\}$.
The \emph{left perpendicular} ${}^\perp\mathcal U$ consists of the objects $X\in\mathcal K$ with
$\Hom_{\mathcal K}(X,U[r])=0$ for all $U\in\mathcal U$ and $r\in\mathbb Z$. For a thick subcategory $\mathcal U\subseteq\mathcal K$, let
$i:\mathcal U\hookrightarrow\mathcal K$ be the inclusion. We call $\mathcal U$
\emph{right admissible} if $i$ has a right adjoint $i^!:\mathcal K\to\mathcal U$, and \emph{left
admissible} if $i$ has a left adjoint $i^*:\mathcal K\to\mathcal U$. We call it
\emph{admissible} if both adjoints exist, in which case $i^*\dashv i\dashv i^!$.

For full triangulated subcategories $\mathcal U,\mathcal V\subseteq\mathcal K$, the notation
$\mathcal K=\langle\mathcal U,\mathcal V\rangle$ denotes a \emph{semiorthogonal decomposition}.
This means that $\Hom_{\mathcal K}(V,U[r])=0$ for all $U\in\mathcal U$, $V\in\mathcal V$ and $r\in\mathbb Z$,
and that every $X\in\mathcal K$ fits into a triangle $V\to X\to U\to V[1]$ with $V\in\mathcal V$ and $U\in\mathcal U$.

For a thick subcategory
$\mathcal E\subseteq\mathcal K$, the \emph{Verdier quotient} $\mathcal K/\mathcal E$ is obtained by inverting
the morphisms whose cones belong to $\mathcal E$.
For a triangulated category $\mathcal C$, we write $\mathcal C^\natural$ for its
idempotent completion, equipped with the canonical triangulated structure. Every object
of $\mathcal C^\natural$ is a direct summand of an object~of~$\mathcal C$.

A $k$-linear category $\mathcal C$ is \emph{Hom-finite} if $\Hom_{\mathcal C}(X,Y)$ is finite-dimensional over $k$ for all $X,Y\in\mathcal C$. It is \emph{Krull--Schmidt} if
every object is a finite direct sum of indecomposable objects with local endomorphism
rings, uniquely up to isomorphism and permutation. Every idempotent-complete Hom-finite
additive category has this property. A Hom-finite abelian category is \emph{representation-finite} if it has only finitely many indecomposable objects up to isomorphism.

A triangulated category $\mathcal K$ is \emph{proper} if
$\sum_{r\in\mathbb Z}\dim_k\Hom_{\mathcal K}(X,Y[r])<\infty$ for all $X,Y\in\mathcal K$.
In particular, $\operatorname{per}(R)$ is proper, and so is $\Db{R}$ when $\gd(R)<\infty$.

A \emph{Serre functor} on a Hom-finite triangulated category $\mathcal C$ is a triangle autoequivalence $S$ equipped with bifunctorial isomorphisms $D\Hom_{\mathcal C}(X,Y)\simeq\Hom_{\mathcal C}(Y,SX)$.

The thick subcategories $\operatorname{per}(R)$ and $\Kb{R\text{-}\mathrm{inj}}$ of $\Db{R}$ are generated by $R$ and $DR$, respectively.
Thus they coincide if and only if $\id_R(R)<\infty$ and $\pd_R(DR)<\infty$.
Since $\pd_R(DR)=\id_{R^{\rm op}}(R)$, this is equivalent to $R$ being Iwanaga--Gorenstein.
By the Hom-vanishing criteria above, an equivalence of bounded derived categories preserves both subcategories and hence the Iwanaga--Gorenstein property.
It also preserves finiteness of global dimension, since $\operatorname{per}(R)=\Db{R}$
if and only if every simple left $R$-module has finite projective dimension.

If $R$ is Iwanaga--Gorenstein, the equality
$\operatorname{per}(R)=\Kb{R\text{-}\mathrm{inj}}$ shows that a left $R$-module has finite projective dimension if and only if it has finite injective dimension. Applying this equality over $R^{\rm op}$, we see that $D$
induces a contravariant equivalence between $\operatorname{per}(R)$ and
$\operatorname{per}(R^{\rm op})$. The Nakayama equivalence $P\mapsto D\Hom_R(P,R)$ between
projective and injective left $R$-modules extends to their bounded homotopy categories. Since $\Kb{R\text{-}\mathrm{inj}}=\operatorname{per}(R)$, the Nakayama equivalence induces the Serre functor \mbox{$S_R=DR\otimesL_R\mathord{-}$} on $\operatorname{per}(R)$. The Serre isomorphisms follow from evaluation for perfect complexes.

\vspace{-0.5\baselineskip}
\paragraph{Hereditary categories.}
An abelian category $\mathcal H$ is \emph{hereditary} if $\Ext^2_{\mathcal H}(-,-)=0$.
For a hereditary category $\mathcal H$, \emph{Ext-finiteness} means that $\Hom_{\mathcal H}(X,Y)$ and $\Ext^1_{\mathcal H}(X,Y)$
are finite-dimensional for all $X,Y\in\mathcal H$. A \emph{length category} is an abelian category whose objects have
finite composition series.

An algebra $R$ is \emph{piecewise hereditary} if $\Db{R}\simeq\Db{\mathcal H}$ for some essentially small Ext-finite hereditary abelian category $\mathcal H$.
Such an algebra has finite global dimension. Indeed, choose one simple left $R$-module from each isomorphism class. Their images in $\Db{\mathcal H}$ have cohomology in a common interval $[u,v]$.
Since $\mathcal H$ is hereditary, each image splits into shifts of its cohomology objects.
Thus $\Ext_R^i(S,T)=0$ for all simple left $R$-modules $S,T$ and all $i>v-u+1$.
Induction on composition length gives the same bound for all finite-dimensional left $R$-modules.

\Needspace{4\baselineskip}
\vspace{-0.5\baselineskip}
\paragraph{Trivial extensions and tensor powers.}
The trivial extension $A=R\ltimes M$ has underlying $k$-vector space $R\oplus M$ and multiplication
$(r,m)(r',m')=(rr',rm'+mr')$.
The projection $A\to R$ has square-zero kernel $0\oplus M$ and algebra section $r\mapsto(r,0)$.
Passing to opposite algebras gives
$(R\ltimes M)^{\rm op}\simeq R^{\rm op}\ltimes M^{\rm op}$.

For an algebra $C$, the trivial extension $T(C)=C\ltimes DC$ is symmetric and hence self-injective.

For a trivial extension we use the notation
\[
 \mathcal K=\operatorname{per}(R),\qquad
 F=M\otimesL_R\mathord{-},\qquad G=\rHom_R(M,-).
\]
The adjunction $F\dashv G$ holds on $\D{R}$ without any projective dimension assumption on $M$.
If $M_R$ is perfect, $F$ preserves $\Db{R}$. If ${}_RM$ is perfect, $G$ preserves $\Db{R}$.
Since $\mathcal K=\thick(R)$ and $FR\simeq M$, $F$ preserves $\mathcal K$ exactly when ${}_RM$ is perfect.
In that case we call $\mathcal T_n=\thick(F^nR)=\thick(F^n(\mathcal K))$ the \emph{thick image} of $F^n$ for $n\ge0$.

Write $M^{\otimes_R n}$ for the ordinary $n$-fold tensor product, with
$M^{\otimes_R0}=R$. The derived bimodule powers are $C_0=R$ and
$C_n=M\otimesL_R\cdots\otimesL_RM\in\D{R^e}$ with $n$ factors for $n\ge1$. Forgetting the
right $R$-action identifies $C_n$ with $F^nR$ in $\D{R}$. We also write $C_n$ for the underlying complex of left or right $R$-modules when the side is clear.
We call $M$ \emph{perfect on both sides} if it has finite projective dimension as a left $R$-module and as a right $R$-module, regardless of its projective dimension over $R^e$.

If $\Tor_i^R(M,M^{\otimes_R j})=0$ for all $i,j\ge1$, then induction on $n$ gives
$C_n\simeq M^{\otimes_R n}$ for every $n$. This Tor vanishing is part of Chen and Lu's definition of a perfect bimodule (see~\cite[Definition~4.4]{ChenLu} and \cite[Definition~3.15(iii)]{Kostas}).

\subsection{The mixed Hom condition and finite self-injective dimension}\label{prelim:mixed}

We first state the condition on morphisms for a general exact endofunctor. It restricts the source but allows any target.

Let $\mathcal K$ be an essentially small idempotent-complete triangulated category with a
classical generator $C$, and let $F:\mathcal K\to\mathcal K$ be an exact endofunctor. For
$n\ge0$, put $\mathcal T_n=\thick_{\mathcal K}(F^nC)$. Since $FC\in\thick(C)$, exactness gives $\mathcal T_{n+1}\subseteq\mathcal T_n$.
If the chain stabilizes, its \emph{stabilization index} is the least $n\ge0$ with $\mathcal T_n=\mathcal T_{n+1}$.

For an integer $a\ge1$, we say that $F$ satisfies the \emph{mixed Hom condition} $(\mathrm M_a)$ if, for all $X\in\mathcal T_a$, $Y\in\mathcal K$ and $r\in\mathbb Z$, $F$ induces an isomorphism
\[
 \Hom_{\mathcal K}(X,Y[r])\longrightarrow
 \Hom_{\mathcal K}(FX,FY[r]),\qquad f\longmapsto F(f),
\]
using the shift isomorphism $F(Y[r])\simeq(FY)[r]$.

\begin{Rem}\label{prelim:generator-test}
To check $(\mathrm M_a)$, it suffices to show that the map
$\Hom_{\mathcal K}(F^aC,C[r])\to\Hom_{\mathcal K}(F^{a+1}C,FC[r])$ induced by $F$ is an isomorphism for all $r\in\mathbb Z$.
Indeed, with the source fixed at $F^aC$, the targets for which these maps are
isomorphisms in every degree form a thick subcategory. Since it contains the
generator $C$, the maps are isomorphisms for every target in $\mathcal K$.
The sources for which this holds for every target also form a thick subcategory.
It contains $F^aC$ and hence all of $\mathcal T_a$, as required.
\end{Rem}

We return to $\mathcal K=\operatorname{per}(R)$. The adjunction $F\dashv G$ of Subsection~\ref{prelim:notation} is taken on $\D{R}$. For a left $R$-module $Y$, the left
$R$-action on $\Hom_R(M,Y)$ is
$(r\cdot f)(m)=f(mr)$ for $r\in R$, $f\in\Hom_R(M,Y)$ and $m\in M$. Let
$\eta:\operatorname{Id}_{\D{R}}\to GF$ be the unit. Under $F(R)\simeq M$,
its component $\lambda=\eta_R$ is the composite
\[
 R\xrightarrow{\,r\mapsto\rho_r\,}\Hom_R(M,M)\longrightarrow\rHom_R(M,M)
 \qquad\text{in }\D{R},
\]
where $\rho_r(m)=mr$ for $r\in R$, $m\in M$, and the second arrow is canonical.
The first arrow is left $R$-linear since $a\cdot\rho_r=\rho_{ar}$ for $a\in R$.
Choose a cone $C_\lambda$ of $\lambda$ in $\D{R}$. Since $G$ is exact, $G^jC_\lambda$ is a cone of $G^j\lambda$ for every $j\ge0$.

Since $C_j\otimesL_R\mathord{-}\simeq F^j$ for $j\ge0$, taking right adjoints identifies
$\rHom_R(C_j,\lambda)$ with $G^j\lambda$.

Recall that $A=R\ltimes M$ is the trivial extension of $R$ by the $R$-bimodule $M$.
We apply Minamoto and Yamaura's criterion for right $A^{\rm op}$-modules.
Left multiplication on $M^{\rm op}$ by $r^{\rm op}$ is right multiplication on $M$ by $r$, so the map in their criterion becomes $\lambda$.

\Needspace{4\baselineskip}
\begin{Crit}[{\cite[Theorem~5.10]{MY1}}]\label{prelim:minamoto-yamaura}
The left self-injective dimension of $A$ is finite if and only if the following conditions hold.
\begin{enumerate}
\item The left $R$-module $M$ has finite injective dimension.
\item For every $j\ge0$, the complex $G^jC_\lambda$ has finite injective dimension over $R$.
\item For all sufficiently large $j$, the morphism $G^j\lambda:G^jR\to G^{j+1}M$
is an isomorphism in $\D{R}$.
\end{enumerate}
\end{Crit}

The next proposition gives an explicit bound for the vanishing of $G^aC_\lambda$.
When ${}_RM$ is perfect, adjunction turns this vanishing into the isomorphisms of Remark~\ref{prelim:generator-test} for $C=R$.

\Needspace{4\baselineskip}
\begin{Prop}\label{extension:one-sided}
Suppose that $d=\id_A(A)<\infty$. Then the following hold.
\begin{enumerate}
\item The left $R$-module $M$ has finite injective dimension, and $G^jC_\lambda\in\Kb{R\text{-}\mathrm{inj}}$ for every
$j\ge0$. Moreover, $G^aC_\lambda=0$ for every $a>d$.
\item If ${}_RM$ is perfect, then $F|_{\mathcal K}$ satisfies $(\mathrm M_a)$ for every $a>d$.
\item If $R$ is Iwanaga--Gorenstein, then ${}_RM$ and all the complexes $G^jC_\lambda$,
$j\ge0$, are perfect.
\end{enumerate}
\end{Prop}
\begin{proof}
For \textup{(1)}, consider the graded right regular $A^{\rm op}$-module, with $R^{\rm op}$ in degree zero and $M^{\rm op}$ in degree one.
Its graded and ungraded injective dimensions agree. The maps in Minamoto and Yamaura's dimension formula are $G^j\lambda$, with cones $G^jC_\lambda$.
Thus by \cite[Corollary~2.13 and Theorem~5.3]{MY1} we have
\[
 \id_A(A)=\max\!\left\{\id_R(M),\ \sup_{j\ge0}\bigl(\id_R(G^jC_\lambda)+j+1\bigr)\right\},
\]
where zero complexes have injective dimension $-\infty$.
The triangle $R\xrightarrow{\lambda}GM\to C_\lambda\to R[1]$ gives $H^r(C_\lambda)=0$ for $r<-1$.
The complex $GM$ has finite-dimensional cohomology in each degree, and hence so does $C_\lambda$.
Both properties persist under $G$, since we can compute $G$ using a resolution by finite-dimensional injective left $R$-modules starting in degree $-1$.
The formula gives $\id_R(M)\le d$ and $\id_R(G^jC_\lambda)\le d-j-1$.
Thus $G^jC_\lambda$ has cohomology only in degrees $-1\le r\le d-j-1$.
It therefore lies in $\Db{R}$ and has finite injective dimension, so it belongs to $\Kb{R\text{-}\mathrm{inj}}$.
For $j>d$ the interval is empty, giving $G^jC_\lambda=0$.

For \textup{(2)}, we identify the map in Remark~\ref{prelim:generator-test} with the map on cohomology induced by $G^a\lambda$.
This identification requires only that ${}_RM$ be perfect, so that $F$ preserves $\mathcal K$.
Fix $a\ge1$ and $r\in\mathbb Z$, and put $X=F^aR$ and $Y=R[r]$.
Then $FX=F^{a+1}R$ and $FY\simeq M[r]$. The adjunctions give a commutative diagram of $k$-vector spaces
\[
\begin{CD}
 H^r(G^aR) @>{H^r(G^a\lambda)}>> H^r(G^{a+1}M) \\
 @V{\simeq}VV @V{\simeq}VV \\
 \Hom_{\D{R}}(X,Y) @>{f\,\mapsto\,\eta_Y\circ f}>> \Hom_{\D{R}}(X,GFY) \\
 @| @V{\simeq}VV \\
 \Hom_{\D{R}}(X,Y) @>{f\,\mapsto\,F(f)}>> \Hom_{\D{R}}(FX,FY).
\end{CD}
\]
The upper vertical isomorphisms come from the identification
$H^r(Z)\simeq\Hom_{\D{R}}(R,Z[r])$ and the adjunction $F^a\dashv G^a$.
The upper square commutes by naturality in the target, since
$\lambda[r]=\eta_Y$ under the shift isomorphisms. For the lower square, the
adjoint of $F(f)$ under $F\dashv G$ is $G(F(f))\circ\eta_X=\eta_Y\circ f$ by
naturality of the unit. The bottom row is precisely the map in the generator test.
Thus $(\mathrm M_a)$ holds if and only if $H^r(G^a\lambda)$ is an isomorphism for every $r$. This is equivalent to $G^aC_\lambda=0$
(see also \cite[Proposition~4.14\textup{(1)--(3)} and Remark~4.15]{MY2}).
For $a>d$ this vanishing follows from part~\textup{(1)}.

For \textup{(3)}, if $R$ is Iwanaga--Gorenstein, then $\Kb{R\text{-}\mathrm{inj}}=\mathcal K$ by Subsection~\ref{prelim:notation}. Part~\textup{(1)} places ${}_RM$ and every $G^jC_\lambda$ in this category.
\end{proof}

Over an Iwanaga--Gorenstein base we can replace the injective dimension conditions in Criterion~\ref{prelim:minamoto-yamaura} by perfectness conditions.

\Needspace{4\baselineskip}
\begin{Koro}\label{extension:finite-unit-criterion}
Suppose that $R$ is Iwanaga--Gorenstein and ${}_RM$ is perfect.
For every $a\ge1$, condition $(\mathrm M_a)$
holds if and only if $G^aC_\lambda=0$. Moreover, $\id_A(A)<\infty$ if and only if, for
some $a\ge1$,
\[
 G^jC_\lambda\in\mathcal K\quad(0\le j<a),
 \qquad G^aC_\lambda=0.
\]
\end{Koro}
\begin{proof}
The first equivalence follows from the adjunction diagram in the proof of Proposition~\ref{extension:one-sided}\textup{(2)}.

If $\id_A(A)<\infty$, Proposition~\ref{extension:one-sided}\textup{(1)(3)} gives
the required perfectness and eventual vanishing. Conversely, suppose that the displayed
conditions hold for some $a\ge1$. Since $R$ is Iwanaga--Gorenstein, the perfect
module ${}_RM$ and the perfect complexes $G^jC_\lambda$ for $0\le j<a$ have finite
injective dimension. From $G^aC_\lambda=0$ we obtain $G^jC_\lambda=0$ for every
$j\ge a$, so $G^j\lambda$ is an isomorphism for all such $j$. All three conditions
of Criterion~\ref{prelim:minamoto-yamaura} hold, giving $\id_A(A)<\infty$.
\end{proof}

We conclude with the two-sided criterion used in the proof of Theorem~\ref{intro:completion}.
As before, we apply the criterion to $(R^{\rm op},M^{\rm op})$ to work with left $R$-modules.

\begin{Crit}[{\cite[Definition~4.3\textup{(1)} and Theorem~4.10\textup{(1)(2)}]{MY2}}]\label{prelim:two-sided}
Suppose that $R$ is Iwanaga--Gorenstein and $M$ is perfect on both sides.
Then $A$ is Iwanaga--Gorenstein if and only if $\mathcal K$ has an admissible
subcategory $\mathcal T$ satisfying the following conditions.
\begin{enumerate}
\item $F$ restricts to an autoequivalence of $\mathcal T$.
\item $F(\mathcal T^\perp)\subseteq\mathcal T^\perp$ and $F^b(\mathcal T^\perp)=0$ for some $b\ge1$.
\end{enumerate}
\end{Crit}

\section{Proof of the stabilization criterion}\label{abstract:section}

To prove Theorem~\ref{intro:completion}, we use stabilization to construct a right adjoint to the inclusion of the stable term. For Iwanaga--Gorenstein $R$, this shows that $G$ preserves perfect complexes and that $M_R$ is perfect.

We begin in a more general setting. Let $\mathcal K$ be an essentially small idempotent-complete
triangulated category with a classical generator $C$, and let $F$ be an exact endofunctor of $\mathcal K$.
We use the notation $\mathcal T_n=\thick(F^nC)$ and condition $(\mathrm M_a)$ from
Subsection~\ref{prelim:mixed}. Since $\mathcal K=\thick(C)$ and $F$ is exact,
\mbox{$\mathcal T_n=\thick(F^n(\mathcal K))$}. Thus $\mathcal T_n$ is independent of the
chosen generator. Put
\[
 \mathcal N=\{X\in\mathcal K\mid F^nX=0\text{ for some }n\ge1\}
           =\bigcup_{n\ge1}\Ker(F^n).
\]
The kernels are thick and increase with $n$, so $\mathcal N$ is thick and $F$-invariant. Here $n$ may depend on $X$.

\subsection{Stable images and adjoints}\label{abstract:admissibility}

By exactness, $F^n(\mathcal K)\subseteq\mathcal T_n$, $\mathcal T_{n+1}\subseteq\mathcal T_n$
and $\thick(F(\mathcal T_n))=\mathcal T_{n+1}$.
Under $(\mathrm M_a)$, successive terms are equivalent from index $a$ onwards.
We show that if two such terms coincide, then $\mathcal T_a=\mathcal T_{a+1}$.

\Needspace{4\baselineskip}
\begin{Lem}\label{abstract:equivalences}
Assume $(\mathrm M_a)$. Then the following hold.
\begin{enumerate}
\item For every $b\ge a$, the restriction $F:\mathcal T_b\to\mathcal T_{b+1}$ is an
equivalence. For $X\in\mathcal T_a$, $Y\in\mathcal K$, $r\in\mathbb Z$ and $m\ge0$,
the functor $F^m$ induces an isomorphism $\Hom_{\mathcal K}(X,Y[r])\xrightarrow{\sim}\Hom_{\mathcal K}(F^mX,F^mY[r])$. Moreover, $\mathcal N=\Ker(F^a)=\Ker(F^n)$ for every $n\ge a$.
\item For every $b\ge a$, we have $\mathcal T_b=\mathcal T_{b+1}$ if and only if
$\mathcal T_a=\mathcal T_{a+1}$. In particular, if $\mathcal T_a$ satisfies
\textup{(FDCC)}, then $\mathcal T_a=\mathcal T_{a+1}$.
\item Suppose that $F$ has a right adjoint $G:\mathcal K\to\mathcal K$. Then
$\mathcal T_a=\mathcal T_{a+1}$ if and only if
$\mathcal T_a\cap\mathcal T_{2a+1}^{\perp}=0$.
\end{enumerate}
\end{Lem}
\begin{proof}
For (1), fix $b\ge a$. Since $\mathcal T_b\subseteq\mathcal T_a$, the mixed Hom condition makes $F$ fully faithful on $\mathcal T_b$.
The essential image is triangulated by fullness and closed under direct summands by full faithfulness and idempotent completeness of $\mathcal T_b$.
It therefore equals its thick closure $\mathcal T_{b+1}$.
For $X\in\mathcal T_a$, every iterate $F^jX$ belongs to $\mathcal T_{a+j}\subseteq\mathcal T_a$.
Thus we can iterate the mixed Hom isomorphism $m$ times with no restriction on $Y$.

We next show that $F^a$ kills every object of $\mathcal N$.
If $F^nX=0$ for some $n\ge1$, then
\[
 F^n(F^aX)=F^a(F^nX)=0.
\]
Since $F^aX\in\mathcal T_a$ and $F^n$ is fully faithful on $\mathcal T_a$,
it follows that $F^aX=0$. Thus $\mathcal N=\Ker(F^a)$. For $n\ge a$, the
inclusions $\Ker(F^a)\subseteq\Ker(F^n)\subseteq\mathcal N$ give the remaining equalities.

For (2), the equivalence $F^{b-a}:\mathcal T_a\to\mathcal T_b$ restricts to an
equivalence $\mathcal T_{a+1}\to\mathcal T_{b+1}$ by (1).
It therefore identifies the two inclusions, so one is an equality if and only if the other is.
If $\mathcal T_a$ satisfies \textup{(FDCC)}, the chain $(\mathcal T_b)_{b\ge a}$ stabilizes because each term is generated by $F^bC$. Hence $\mathcal T_a=\mathcal T_{a+1}$.

For (3), if $\mathcal T_a=\mathcal T_{a+1}$, then (2) gives
$\mathcal T_{2a+1}=\mathcal T_a$, so $\mathcal T_a\cap\mathcal T_{2a+1}^\perp=0$.
Conversely, suppose that this intersection is zero. To prove equality, it suffices to
show that the generator $Y=F^aC$ of $\mathcal T_a$ lies in $\mathcal T_{a+1}$. For $m=a+1$,
the counit $\varepsilon_Y:F^mG^mY\to Y$ of $F^m\dashv G^m$ has source in $\mathcal T_{a+1}$.
Both terms belong to $\mathcal T_a$, so a cone $Z$ of $\varepsilon_Y$ also belongs to $\mathcal T_a$. To prove that the counit
is an isomorphism, it remains to show $Z\in\mathcal T_{2a+1}^\perp$.
For each $r\in\mathbb Z$ we consider the maps
\[
 \Hom_{\mathcal K}(Y,G^mY[r])\xrightarrow{\ F^m\ }\Hom_{\mathcal K}(F^mY,F^mG^mY[r])
 \xrightarrow{\ (\varepsilon_Y[r])_*\ }\Hom_{\mathcal K}(F^mY,Y[r]).
\]
The second map is postcomposition with $\varepsilon_Y[r]$.
The first map is an isomorphism by (1), and the composite is the adjunction isomorphism. Hence the second map is an isomorphism in every degree. The long exact
Hom sequence gives $\Hom_{\mathcal K}(F^mY,Z[r])=0$ for all $r$. Since $F^mY=F^{2a+1}C$
generates $\mathcal T_{2a+1}$, we obtain $Z\in\mathcal T_a\cap\mathcal T_{2a+1}^\perp=0$.
Thus $Y\simeq F^mG^mY\in\mathcal T_{a+1}$, as required.
\end{proof}
Parts~\textup{(1)} and~\textup{(2)} of the following theorem give a semiorthogonal
analogue of the Fitting decomposition, with $F$ acting nilpotently on $\Ker(F^a)$
and as an autoequivalence on $\mathcal T_a$.

\Needspace{4\baselineskip}
\begin{Theo}\label{abstract:fitting}
Suppose that $(\mathrm M_a)$ holds and $\mathcal T_a=\mathcal T_{a+1}$.
Set $\mathcal T=\mathcal T_a$ and $E=F|_{\mathcal T}:\mathcal T\to\mathcal T$.
Let $i:\mathcal T\hookrightarrow\mathcal K$ and $j:\mathcal N\hookrightarrow\mathcal K$
be the inclusions. Then the following hold.
\begin{enumerate}
\item $E$ is an autoequivalence, and $\mathcal T_n=\mathcal T$ for $n\ge a$.
The inclusion $i$ has a right adjoint
$i^!=E^{-a}F^a:\mathcal K\to\mathcal T$, where $F^a$ is regarded as taking values in
$\mathcal T$ and $E^{-a}$ is a quasi-inverse of $E^a$.
\item $\mathcal N=\mathcal T^\perp=\Ker(F^a)$. The inclusion $j$ has a left adjoint
$j^*:\mathcal K\to\mathcal N$,
determined by the triangle
\[
 ii^!X\longrightarrow X\longrightarrow jj^*X\longrightarrow(ii^!X)[1]
 \qquad(X\in\mathcal K).
\]
Moreover, $\mathcal K=\langle\mathcal N,\mathcal T\rangle$,
${}^\perp\mathcal N=\mathcal T$ and $\mathcal K/\mathcal N\simeq\mathcal T$.
\item Suppose that $F$ has a right adjoint $G:\mathcal K\to\mathcal K$.
Let $\eta:\operatorname{Id}_{\mathcal K}\to GF$ be the unit of $F\dashv G$ and
set $C_\eta=\Cone(\eta_C)$. Denote by
$\eta^{(a)}:\operatorname{Id}_{\mathcal K}\to G^aF^a$ the unit of the iterated
adjunction $F^a\dashv G^a$. Then $\mathcal N=\Ker(G^a)$ and
\[
 \mathcal N=\thick(G^hC_\eta\mid 0\le h<a)
 =\thick\bigl(\Cone(\eta_C^{(a)})\bigr).
\]
The inclusion $j$ also has a right adjoint $j^!:\mathcal K\to\mathcal N$, determined by
\[
 jj^!X\longrightarrow X\xrightarrow{\eta_X^{(a)}}G^aF^aX
 \longrightarrow jj^!X[1]\qquad(X\in\mathcal K).
\]
The functor $H=G^aF^a$ takes values in $\mathcal N^\perp$. Regarded as a functor
$\mathcal K\to\mathcal N^\perp$, it is left adjoint to the inclusion
$\mathcal N^\perp\hookrightarrow\mathcal K$, with unit $\eta^{(a)}$.
As an endofunctor of $\mathcal K$, $H$ satisfies $H^2\simeq H$ and
$\Ker(H)=\mathcal N$.
\item Suppose that $F$ has a left adjoint $L:\mathcal K\to\mathcal K$.
Then $L^a(\mathcal K)\subseteq\mathcal T$. With $L^a$ regarded as a functor
to $\mathcal T$, the composite $i^*=E^aL^a:\mathcal K\to\mathcal T$ is left adjoint to $i$.
\end{enumerate}
\end{Theo}
\begin{proof}
For (1), Lemma~\ref{abstract:equivalences}\textup{(1)} and the equality
$\mathcal T_a=\mathcal T_{a+1}$ show that $E$ is an autoequivalence of $\mathcal T$.
Hence $\mathcal T_n=\mathcal T$ for every $n\ge a$.
For $X\in\mathcal K$, we have $F^aX\in\mathcal T$, where we can invert $E^a$.
For $Z\in\mathcal T$, iterating $(\mathrm M_a)$ gives natural isomorphisms
\[
 \Hom_{\mathcal K}(iZ,X)\simeq\Hom_{\mathcal K}(F^aiZ,F^aX)
 \simeq\Hom_{\mathcal T}(Z,E^{-a}F^aX).
\]
The second isomorphism uses $F^ai\simeq iE^a$ and full faithfulness of $i$. Thus $i\dashv i^!$.

For (2), the adjunction shows that $X\in\mathcal T^\perp$ if and only if $i^!X=0$,
or equivalently $F^aX=0$. Lemma~\ref{abstract:equivalences}\textup{(1)} identifies $\Ker(F^a)$ with
$\mathcal N$. Since $\mathcal T$ is right admissible, \cite[Proposition~3.2.8]{Krause} gives a triangle
$ii^!X\to X\to N_X\to(ii^!X)[1]$ with $N_X\in\mathcal N$, together with
${}^\perp\mathcal N=\mathcal T$ and $\mathcal K/\mathcal N\simeq\mathcal T$.
This triangle gives the required semiorthogonal decomposition. Applying
$\Hom_{\mathcal K}(-,jN)$ for $N\in\mathcal N$ gives
$\Hom_{\mathcal N}(N_X,N)\simeq\Hom_{\mathcal K}(X,jN)$, so $j^*X=N_X$ defines a left adjoint to $j$.

For (3), suppose that $F\dashv G$. We first identify $\mathcal N$ with $\Ker(G^a)$. By (2) and
$\mathcal T=\thick(F^aC)$, an object $X$ belongs to $\mathcal N$ if and only if
$\Hom_{\mathcal K}(F^aC,X[r])=0$ for every $r\in\mathbb Z$. By adjunction these groups are
isomorphic to $\Hom_{\mathcal K}(C,G^aX[r])$. Since $C$ generates $\mathcal K$, they all
vanish if and only if $G^aX=0$. Hence $\mathcal N=\Ker(G^a)$ is preserved by $G$.

Set $H=G^aF^a$. We show that the unit $\eta_X^{(a)}:X\to HX$ gives the projection onto $\mathcal N^\perp$.
This requires two facts, namely $\Cone(\eta_X^{(a)})\in\mathcal N$ and $HX\in\mathcal N^\perp$.

For the first, let $\eta^{(m)}$ be the unit of $F^m\dashv G^m$.
We treat $m=a$ and $m=1$ together, since we will use the latter case to find generators of $\mathcal N$.
For $Z\in\mathcal T$ and $r\in\mathbb Z$, consider the composite
\[
 \Hom_{\mathcal K}(Z,X[r])\xrightarrow{\ (\eta_X^{(m)}[r])_*\ }
 \Hom_{\mathcal K}(Z,G^mF^mX[r])\xrightarrow{\ \sim\ }\Hom_{\mathcal K}(F^mZ,F^mX[r]).
\]
By adjunction, the composite sends $f$ to $F^mf$.
Since $Z\in\mathcal T_a$, the composite is an isomorphism by Lemma~\ref{abstract:equivalences}\textup{(1)}.
The first arrow is therefore an isomorphism in every degree.
The long exact Hom sequence gives $\Cone(\eta_X^{(m)})\in\mathcal T^\perp=\mathcal N$.

For the second fact, if $N\in\mathcal N$, then $F^aN=0$ by (2), so
$\Hom_{\mathcal K}(N,HX[r])\simeq\Hom_{\mathcal K}(F^aN,F^aX[r])=0$ for every $r$. Thus $HX\in\mathcal N^\perp$.

We now complete $\eta_X^{(a)}$ to a triangle
$K_X\to X\xrightarrow{\eta_X^{(a)}}HX\to K_X[1]$.
Its first term $K_X\simeq\Cone(\eta_X^{(a)})[-1]$ belongs to $\mathcal N$.
For $N\in\mathcal N$, applying $\Hom_{\mathcal K}(jN,-)$ to the triangle gives
$\Hom_{\mathcal N}(N,K_X)\xrightarrow{\sim}\Hom_{\mathcal K}(jN,X)$ because $HX\in\mathcal N^\perp$.
This universal property defines $j^!$ on morphisms and identifies $jj^!X$ with $K_X$.

For $W\in\mathcal N^\perp$, applying $\Hom_{\mathcal K}(-,W)$ to this triangle gives
\mbox{$\Hom_{\mathcal N^\perp}(HX,W)\xrightarrow{\sim}\Hom_{\mathcal K}(X,W)$} because $K_X\in\mathcal N$.
Thus $H:\mathcal K\to\mathcal N^\perp$ is left adjoint to the inclusion $\mathcal N^\perp\hookrightarrow\mathcal K$, with unit $\eta^{(a)}$. Since the inclusion is fully faithful,
the restriction of $H$ to $\mathcal N^\perp$ is naturally isomorphic to the identity,
and hence $H^2\simeq H$. The equality $F^a(\mathcal N)=0$ also gives $H(\mathcal N)=0$.
Conversely, if $HX=0$, the triangle gives $X\simeq K_X\in\mathcal N$.
Thus~$\Ker(H)=\mathcal N$.

We can now find a single generator of $\mathcal N$. The exact functor $jj^!$ restricts to the identity up to isomorphism on $\mathcal N$.
Applying it to $\mathcal K=\thick(C)$ gives
$\mathcal N=\thick(jj^!C)=\thick\bigl(\Cone(\eta_C^{(a)})\bigr)$,
where the last equality follows from the triangle at $C$.

It remains to express $\mathcal N$ in terms of the original unit $\eta$. Put
$\mathcal U=\thick(G^hC_\eta\mid 0\le h<a)$.
The case $m=1$ of the cone calculation gives $C_\eta\in\mathcal N$. Since $G$ preserves
$\mathcal N=\Ker(G^a)$, we have $\mathcal U\subseteq\mathcal N$. For the reverse
inclusion, it suffices to show that the quotient functor
$q:\mathcal K\to\mathcal K/\mathcal U$ inverts $\eta_C^{(a)}$, since the cone of this map generates
$\mathcal N$. For each $0\le h<a$, the natural transformation
$qG^h\eta:qG^h\to qG^{h+1}F$ is an isomorphism at $C$, because $q$ kills
$G^hC_\eta$. With the shift isomorphism on $G$ induced by adjunction, $qG^h\eta$ is compatible with shifts and triangles.
Thus the objects at which it is an isomorphism form a thick subcategory containing $C$, hence all of $\mathcal K$.
Evaluating at $F^hC$, we see that $q$ inverts each map
\[
 G^hF^hC\xrightarrow{\,G^h\eta_{F^hC}\,}G^{h+1}F^{h+1}C
 \qquad(0\le h<a).
\]
Their composite in order of increasing $h$ is the unit $\eta_C^{(a)}$ of the
iterated adjunction. Thus $\Cone(\eta_C^{(a)})\in\Ker(q)=\mathcal U$, which
proves $\mathcal N=\mathcal U$.

For (4), suppose that $L\dashv F$. To see that $L^a$ takes values in
$\mathcal T$, fix $X\in\mathcal K$ and $N\in\mathcal N$. For every $r\in\mathbb Z$ the
adjunction $L^a\dashv F^a$ gives
$\Hom_{\mathcal K}(L^aX,N[r])\simeq\Hom_{\mathcal K}(X,F^aN[r])=0$, since $F^aN=0$ by (2).
It follows that $L^aX\in{}^\perp\mathcal N=\mathcal T$.

We now verify the adjunction for $i^*=E^aL^a$. For $Y\in\mathcal T$, the
autoequivalence $E^a$ of $\mathcal T$ and the adjunction $L^a\dashv F^a$ give
natural isomorphisms
\[
\begin{aligned}
 \Hom_{\mathcal T}(E^aL^aX,Y)
 &\simeq \Hom_{\mathcal T}(L^aX,E^{-a}Y)
  = \Hom_{\mathcal K}(L^aX,iE^{-a}Y)\\
 &\simeq \Hom_{\mathcal K}(X,F^aiE^{-a}Y)
  \simeq \Hom_{\mathcal K}(X,iY).
\end{aligned}
\]
The last isomorphism uses $F^ai\simeq iE^a$ from (1). This proves $i^*\dashv i$.
\end{proof}

\begin{Koro}\label{abstract:canonical-quotient}
Suppose that $(\mathrm M_a)$ holds. Let $p:\mathcal K\to\mathcal Q=(\mathcal K/\mathcal N)^\natural$
be the quotient by the objects killed by some positive power of $F$, followed by
idempotent completion. Then $\mathcal T_a=\mathcal T_{a+1}$ if and only if
$pFC$ is a classical generator of $\mathcal Q$.
\end{Koro}
\begin{proof}
Since $C$ generates $\mathcal K$, its image $pC$ generates $\mathcal Q$.
If $\mathcal T_a=\mathcal T_{a+1}$, applying $p$ to the triangle for $C$ in
Theorem~\ref{abstract:fitting}\textup{(2)} gives $pC\simeq pT$ for some
$T\in\mathcal T_a\subseteq\mathcal T_1=\thick(FC)$. Hence $pFC$ generates $\mathcal Q$.

Conversely, suppose that $pFC$ generates $\mathcal Q$. By Lemma~\ref{abstract:equivalences}\textup{(1)}, $\mathcal N=\Ker(F^a)$.
Thus $F^a$ factors through $\mathcal K/\mathcal N$ and, since
$\mathcal K$ is idempotent-complete, induces an exact functor
$H:\mathcal Q\to\mathcal K$ with $Hp\simeq F^a$. Applying $H$ to $pC\in\thick_{\mathcal Q}(pFC)$ gives
$F^aC\in\thick(F^{a+1}C)=\mathcal T_{a+1}$. Thus $\mathcal T_a=\mathcal T_{a+1}$.
\end{proof}

To restrict the tensor--Hom adjunction to perfect complexes, we need a criterion for the right adjoint to preserve them.
We give one for a general adjunction on $\D{R}$.
Here $\mathcal K=\operatorname{per}(R)$ and $q:\Db{R}\to\mathscr D_{\rm sg}(R)=\Db{R}/\mathcal K$ is the quotient functor to the singularity category.

\begin{Prop}\label{abstract:adjoint-perfectness}
Let $F\dashv G$ be an adjunction of exact endofunctors of $\D{R}$, with unit
$\eta:\operatorname{Id}_{\D{R}}\to GF$. Suppose that $F(\mathcal K)\subseteq\mathcal K$ and
$G(\Db{R})\subseteq\Db{R}$. Fix $b\ge1$ and assume $G^j\Cone(\eta_R)\in\mathcal K$ for
$0\le j<b$. If $\mathcal T_b=\thick(F^bR)$ is right admissible in $\mathcal K$, then
$G(\mathcal K)\subseteq\mathcal K$.
\end{Prop}
\begin{proof}
We first use the unit to compare $G$ and $G^bF^{b-1}$ in the singularity category.
This will reduce the problem to showing that $G^b$ preserves perfect objects.

For $0\le h<b$, consider the natural transformation $qG^h\eta:qG^h\to qG^{h+1}F$ on $\mathcal K$.
Both functors are defined there since $F$ preserves $\mathcal K$ and $G$ preserves $\Db{R}$.
At $R$ the map is invertible because $G^h\Cone(\eta_R)$ is perfect.
With the shift isomorphism on $G$ induced by adjunction, the map is compatible with shifts and triangles.
The objects at which it is invertible therefore form a thick subcategory containing the generator $R$.
Thus $qG^hY\to qG^{h+1}FY$ is invertible for every $Y\in\mathcal K$.
Fix $0\le j\le b$. For each $h=j,\ldots,b-1$, evaluate this transformation at $F^{h-j}Y\in\mathcal K$.
Composing the resulting isomorphisms gives $qG^jY\simeq qG^bF^{b-j}Y$, with the identity map for $j=b$.

Taking $j=0$ and $Y=R$ shows that $qG^bF^bR=0$. Hence $G^bF^bR$ is perfect,
so $G^b$ sends $\mathcal T_b=\thick(F^bR)$ into $\mathcal K$.
For $N\in\mathcal T_b^\perp$, adjunction gives
$H^r(G^bN)\simeq\Hom_{\D{R}}(F^bR,N[r])=0$ for every $r$, so $G^bN=0$.
By right admissibility, each $X\in\mathcal K$ fits into a triangle
$T_X\to X\to N_X\to T_X[1]$ with $T_X\in\mathcal T_b$ and
$N_X\in\mathcal T_b^\perp$. Thus $G^bX\simeq G^bT_X$ is perfect.

Returning to the comparison with $j=1$, we obtain $qGY\simeq qG^bF^{b-1}Y=0$ for every $Y\in\mathcal K$, since $F^{b-1}Y$ is perfect.
Thus $GY$ is perfect.
\end{proof}

\subsection{From stabilization to finite self-injective dimension}\label{extension:main-proofs}

We return to $A=R\ltimes M$ and the tensor--Hom adjunction $F\dashv G$ on $\D{R}$.
The inclusion $R\hookrightarrow A$ induces a restriction functor
$\operatorname{Res}:\D{A}\to\D{R}$ that sends $\Db{A}$ into $\Db{R}$.

To prove Theorem~\ref{intro:completion}, we first ask when finiteness of the left self-injective dimension of $A$ descends to $R$.
The next lemma gives this implication when $M_R$ is perfect.
When ${}_RM$ is perfect, Proposition~\ref{extension:gsc-base} gives the same implication under the additional assumption that the thick images stabilize.

\begin{Lem}\label{extension:descent}
If $d=\id_A(A)<\infty$ and $u=\pd_{R^{\rm op}}(A)<\infty$, then $\id_R(R)\le d+u$. In
particular, if $\pd_{R^{\rm op}}(M)<\infty$ and $R$ satisfies Gorenstein symmetry, finite
left self-injective dimension of $A$ forces $R$ to be Iwanaga--Gorenstein.
\end{Lem}
\begin{proof}
By $k$-duality, the right $A$-module $DA$ has a projective resolution of length $d$.
After restriction to $R$, its terms belong to $\add(A_R)$
and thus have projective dimension at most $u$ over $R^{\rm op}$. Dimension shifting gives
$\pd_{R^{\rm op}}(DA)\le d+u$. Dualizing ${}_RA\simeq R\oplus M$ shows that $DR$
is a direct summand of $DA$ as a right $R$-module. Hence
$\id_R(R)=\pd_{R^{\rm op}}(DR)\le d+u$. For the last assertion, use $A_R\simeq R_R\oplus M_R$ and Gorenstein symmetry of $R$.
\end{proof}

We next use right admissibility to prove that $M_R$ is perfect.

\begin{Koro}\label{extension:right-perfectness}
Suppose that $R$ is Iwanaga--Gorenstein and $\id_A(A)<\infty$. If
$\mathcal T_b$ is right admissible in $\mathcal K$ for some $b\ge1$, then $G$
preserves $\mathcal K$ and $M_R$ is perfect.
\end{Koro}
\begin{proof}
By Proposition~\ref{extension:one-sided}, ${}_RM$ and $G^jC_\lambda$ for $0\le j<b$ are perfect.
In particular, $F$ preserves $\mathcal K$ and $G$ preserves $\Db{R}$.
Right admissibility of $\mathcal T_b$ now implies that $G$ preserves perfect objects by
Proposition~\ref{abstract:adjoint-perfectness}. Since $R$ is Iwanaga--Gorenstein, $D$ exchanges
$\operatorname{per}(R)$ and $\operatorname{per}(R^{\rm op})$. The injective left $R$-module
$DR$ is perfect, and $G(DR)\simeq D(M_R)$. Thus $M_R\simeq D(G(DR))$ is perfect.
\end{proof}

Suppose now that $M$ is perfect as a left $R$-module. We write $j:\D{R}\to\D{A}$ for restriction along the projection $A\twoheadrightarrow R$, also called inflation. Thus $M$ acts trivially on every term of an inflated complex.
For $X\in\mathcal K$ with $F^aX=0$ for some $a\ge1$, the perfectness of $jX$ over $A$
also follows from \cite[Corollary~4.18]{MY1} by passing to the opposite algebra
and forgetting the grading. We prove this directly below.

\begin{Lem}\label{extension:nilpotent-descent}
Suppose that ${}_RM$ is
perfect and $\id_A(A)<\infty$. If $X\in\mathcal K$ satisfies $F^aX=0$ for some
$a\ge1$, then $X\in\Kb{R\text{-}\mathrm{inj}}$.
\end{Lem}
\begin{proof}
We first show that $jX$ is perfect. Let $I=A\otimesL_R\mathord{-}:\D{R}\to\D{A}$ be derived induction along \mbox{$R\hookrightarrow A$}.
In the short exact sequence $0\to M\to A\to R\to0$ of $A$-$R$-bimodules, the
left $A$-actions on $M$ and $R$ factor through $R$. Taking the derived tensor product over $R$ with
$Y\in\mathcal K$ gives a triangle
\[
 jFY\longrightarrow IY\longrightarrow jY\longrightarrow jFY[1].
\]
The functor $I$ sends perfect objects to perfect objects, and $F$ preserves
$\mathcal K$. Since $F^aX=0$, descending induction on $r=a-1,\ldots,0$ in
these triangles with $Y=F^rX$ gives $jX\in\operatorname{per}(A)$.

The assumption
$\id_A(A)<\infty$ gives $\operatorname{per}(A)\subseteq\Kb{A\text{-}\mathrm{inj}}$, so
$jX$ is represented by a bounded complex of \mbox{injective left $A$-modules}.

Let $J=\rHom_A(R,-):\D{A}\to\D{R}$ be the right adjoint of $j$.
Since inflation along $A\to R$ is exact, its right adjoint
$\Hom_A(R,-)$ sends injective left $A$-modules to injective left $R$-modules. Applying it to a bounded injective
resolution of $jX$ gives $JjX\in\Kb{R\text{-}\mathrm{inj}}$.

To recover $X$ from $JjX$, we show that the unit $\eta_X:X\to JjX$ of $j\dashv J$ is a split monomorphism.
Let $\varepsilon$ be the counit of $j\dashv J$. Restriction along $R\hookrightarrow A$
satisfies $\operatorname{Res}j=\operatorname{Id}_{\D{R}}$.
Applying it to $\varepsilon_{jX}\circ j(\eta_X)=1_{jX}$ gives
$\operatorname{Res}(\varepsilon_{jX})\circ\eta_X=1_X$.
Thus $X$ is a direct summand of $JjX$ and belongs to $\Kb{R\text{-}\mathrm{inj}}$.
\end{proof}

\begin{Rem}\label{extension:inflation-reflection}
Let $\pi:B\twoheadrightarrow S$ be an algebra homomorphism admitting an algebra section, and let \mbox{$\pi_*:\Db{S}\to\Db{B}$} denote inflation along $\pi$. If $\pi_*X$ has finite injective dimension over $B$, then $X$ has finite injective dimension over $S$, by the retraction in the proof of Lemma~\ref{extension:nilpotent-descent}. Applying this implication to $\pi^{\rm op}$ and using $k$-duality shows that if $\pi_*X$ is perfect over $B$, then $X$ is perfect over $S$.
\end{Rem}

\Needspace{5\baselineskip}
We now prove descent when the chain stabilizes.

\begin{Prop}\label{extension:gsc-base}
Suppose that ${}_RM$ is perfect and $\id_A(A)<\infty$. If the chain $(\mathcal T_n)_{n\ge0}$ stabilizes,
then $\id_R(R)<\infty$.
\end{Prop}
\begin{proof}
Proposition~\ref{extension:one-sided} gives $\id_R(M)<\infty$ and $(\mathrm M_a)$ for all
sufficiently large $a$. By stabilization we can choose such an $a$ with
$\mathcal T_a=\mathcal T_{a+1}$. Theorem~\ref{abstract:fitting}\textup{(2)} gives a triangle
$T\to {}_RR\to N\to T[1]$ in $\mathcal K$ with
$T\in\mathcal T_a\subseteq\mathcal T_1=\thick(M)$ and $F^aN=0$.
Since $M\in\Kb{R\text{-}\mathrm{inj}}$, we have
$T\in\Kb{R\text{-}\mathrm{inj}}$, and Lemma~\ref{extension:nilpotent-descent} gives
$N\in\Kb{R\text{-}\mathrm{inj}}$. Closure under extensions now gives $R\in\Kb{R\text{-}\mathrm{inj}}$, as required.
\end{proof}

\begin{proof}[\textup{\textbf{Proof of Theorem~\ref{intro:completion}.}}\nopunct]
Set $a=d+1$. We begin with the case in which the base algebra $R$ is Iwanaga--Gorenstein. By Proposition~\ref{extension:one-sided}\textup{(2)(3)}, $F$ preserves $\mathcal K$ and satisfies $(\mathrm M_a)$. Thus \textup{(2)} and \textup{(3)} are equivalent by Lemma~\ref{abstract:equivalences}\textup{(2)}.

To prove \textup{(3)}$\Rightarrow$\textup{(1)}, suppose that $\mathcal T_a=\mathcal T_{a+1}$. We verify Criterion~\ref{prelim:two-sided} for $\mathcal T=\mathcal T_a$.
Theorem~\ref{abstract:fitting}\textup{(1)(2)} gives right admissibility of
$\mathcal T$, an autoequivalence $F|_{\mathcal T}$, and
$\mathcal T^\perp=\{X\in\mathcal K\mid F^aX=0\}$. Thus $F$ preserves $\mathcal T^\perp$ and $F^a$ vanishes on it.

It remains to prove that $M_R$ is perfect and that $\mathcal T$ is left admissible.
Since $\mathcal T$ is right admissible, $M_R$ is perfect by Corollary~\ref{extension:right-perfectness}. Thus its derived dual $M^\vee=\rHom_{R^{\rm op}}(M,R)\in\D{R^e}$ is perfect
as a complex of left $R$-modules. The left $R$-action on $M^\vee$ comes from the target $R$, and the right $R$-action
from the left $R$-action on $M$. The tensor--Hom evaluation isomorphism for the perfect right $R$-module $M$ identifies
$\rHom_R(M^\vee,-)$ with $F$ on $\D{R}$. Thus $M^\vee\otimesL_R\mathord{-}$ restricts to a left adjoint of $F$ on $\mathcal K$. Theorem~\ref{abstract:fitting}\textup{(4)} now gives left
admissibility of $\mathcal T$. Criterion~\ref{prelim:two-sided} therefore shows that $A$ is Iwanaga--Gorenstein.

For \textup{(1)}$\Rightarrow$\textup{(2)}, suppose that $A$ has finite right self-injective dimension. Then $A$ is Iwanaga--Gorenstein.
Proposition~\ref{extension:one-sided}\textup{(3)} applied to $A$ and $A^{\rm op}$ shows that $M$ is perfect on both sides.
Let $\mathcal T$ be the admissible subcategory supplied by Criterion~\ref{prelim:two-sided}, and choose $b\ge1$ with $F^b(\mathcal T^\perp)=0$.
We claim that $\mathcal T=\mathcal T_b$. The projection triangle for $R$ has the form
$T\to R\to N\to T[1]$ with $T\in\mathcal T$ and $N\in\mathcal T^\perp$.
Applying $F^b$ gives $F^bR\simeq F^bT\in\mathcal T$, so $\mathcal T_b\subseteq\mathcal T$.
For the reverse inclusion, each $X\in\mathcal T$ is isomorphic to $F^bY$ for some $Y\in\mathcal T$ because $F$ acts on $\mathcal T$ as an autoequivalence.
Since $Y\in\thick(R)$, we obtain $X\in\thick(F^bR)=\mathcal T_b$.
Thus $\mathcal T_b=\mathcal T$ and $\mathcal T_{b+1}=\thick(F(\mathcal T_b))=\mathcal T_b$, proving stabilization.

Now suppose that $R$ satisfies Gorenstein symmetry and $M$ is perfect on at least one side.
If $M_R$ is perfect, Lemma~\ref{extension:descent} shows that $R$ is Iwanaga--Gorenstein, so the first case applies.

Suppose that ${}_RM$ is perfect. Then $F$ preserves $\mathcal K$ and satisfies $(\mathrm M_a)$ by Proposition~\ref{extension:one-sided}\textup{(2)}. Again \textup{(2)} and \textup{(3)} are equivalent by Lemma~\ref{abstract:equivalences}\textup{(2)}.
To prove the equivalence of \textup{(1)} and \textup{(2)}, it suffices to show that either condition forces $R$ to be Iwanaga--Gorenstein.
Under \textup{(1)}, Lemma~\ref{extension:descent} applied to $A^{\rm op}$ gives $\id_{R^{\rm op}}(R)<\infty$.
Under \textup{(2)}, Proposition~\ref{extension:gsc-base} gives $\id_R(R)<\infty$.
In either case the assertion follows from Gorenstein symmetry of $R$.
\end{proof}

The failure of symmetry imposes a restriction on the entire chain, including its first $d+1$ terms.

\begin{Koro}\label{extension:strict}
Under the hypotheses of Theorem~\ref{intro:completion}, suppose that $A$ has infinite right self-injective dimension. Then
\[
 \operatorname{per}(R)=\mathcal T_0\supsetneq\mathcal T_1\supsetneq\mathcal T_2\supsetneq\cdots.
\]
For every $n\ge d+1$, the functor $F:\mathcal T_n\to\mathcal T_{n+1}$ is an equivalence.
\end{Koro}
\begin{proof}
Equality at any step would persist under $F$ and thick closure, contrary to Theorem~\ref{intro:completion}.
Since $F$ preserves $\mathcal K$, $M\simeq F(R)$ is perfect as a left $R$-module.
Proposition~\ref{extension:one-sided}\textup{(2)} gives $(\mathrm M_{d+1})$, so the equivalences follow from Lemma~\ref{abstract:equivalences}\textup{(1)}.
\end{proof}

\begin{Rem}\label{extension:bounded-comparison}
Suppose that the $R$-bimodule $M$ is perfect on both sides, that $\Tor_i^R(M,M^{\otimes_R j})=0$ for all $i,j\ge1$ and that $M^{\otimes_R N}=0$ for some $N\ge1$.
Then $F^NR\simeq M^{\otimes_R N}=0$ by Subsection~\ref{prelim:notation}, so the chain stabilizes at zero.
By Kostas's criterion, $A$ is Iwanaga--Gorenstein if and only if $R$ is (see~\cite[Definition~3.15 and Corollary~5.10]{Kostas}).

In fact, $A$ has finite right self-injective dimension if and only if $R$ does.
Here we consider all right $R$-modules and all right $A$-modules, including infinitely generated ones. The trivial extension $A=R\ltimes M$ induces a cleft extension of these categories (see~\cite[p.~190]{Kostas}).
By \cite[Lemma~3.17]{Kostas}, the functor $-\otimes_R M$ on right $R$-modules is perfect and nilpotent.
By \cite[Proposition~4.3]{Kostas}, the injective dimensions of projective right $A$-modules are uniformly bounded if and only if those of projective right $R$-modules are uniformly bounded.
It suffices to test the right regular $A$-module $A_A$ and the right regular $R$-module $R_R$, respectively. For $B=A$ or $R$, every projective right $B$-module is a summand of a direct sum of copies of $B_B$, and arbitrary direct sums of injective right $B$-modules are injective since $B$ is right noetherian.
By \cite[Lemma~3.16(i)]{Kostas}, the Tor vanishing also holds over $R^{\rm op}$, so the same argument applies to left $A$-modules and left $R$-modules.
Thus $A$ satisfies Gorenstein symmetry if and only if $R$ does.
\end{Rem}

\section{Preservation under trivial extensions}\label{preservation:section}

Throughout this section, $\mathcal K=\operatorname{per}(R)$ and $F=M\otimesL_R\mathord{-}$.
We prove the three parts of Theorem~\ref{intro:preservation} in turn.
For self-injective bases we also obtain a sharp bound on the finite self-injective dimensions of $A$ and a test for finiteness using ordinary tensor powers.

\subsection{One-sided projectivity}\label{preservation:projectivity}

Suppose that $M_R$ is projective. Then the left adjoint $L$ of $F$ on $\D{R}$ preserves projective left $R$-modules.
Under the additional hypotheses of Proposition~\ref{extension:projective-stabilization}, we use the Euler pairing to show that only finitely many isomorphism classes occur among the $L^nR$.
We then use a repetition in this sequence to prove that the thick images of $F$ stabilize.

For a proper triangulated category $\mathcal U$, the \emph{Euler pairing} is $\chi(X,Y)=\sum_r(-1)^r\dim_k\Hom_{\mathcal U}(X,Y[r])$. It
descends to the \emph{Grothendieck group} $K_0(\mathcal U)$, generated by isomorphism classes
$[X]$ with relations \mbox{$[Y]=[X]+[Z]$} for triangles $X\to Y\to Z\to X[1]$.
An exact functor $J:\mathcal U\to\mathcal L$ induces
\[
 J_*=K_0(J):K_0(\mathcal U)\longrightarrow K_0(\mathcal L),\qquad [X]\longmapsto[JX].
\]
We use
$\chi$ also for its bilinear extensions to rational or real coefficients.

The next lemma explains how a generator fixed by one functor controls the iterates of its right adjoint.

\begin{Lem}\label{extension:fixed-tilting-generator}
Let $\mathcal U$ be an idempotent-complete algebraic $k$-linear triangulated category.
Suppose that $P$ is a classical generator of $\mathcal U$ with finite-dimensional endomorphism algebra over $k$, and that $\Hom_{\mathcal U}(P,P[r])=0$ for every $r\ne0$.
Let $H\dashv J$ be a pair of $k$-linear triangle endofunctors of $\mathcal U$.
If $HP\simeq P$, then the sequence $\bigl(\thick_{\mathcal U}(J^nP)\bigr)_{n\ge0}$ is eventually constant.
\end{Lem}
\begin{proof}
If $P=0$, then $\mathcal U=0$ and the chain is constant.
Assume that $P\ne0$ and set $B=\End_{\mathcal U}(P)^{\rm op}$. By \cite[Section~8.7]{Keller}, there is a triangle equivalence
$\mathcal U\simeq\operatorname{per}(B)$ taking $P$ to the left regular $B$-module. Fix an isomorphism $u:HP\to P$. This defines an endomorphism $\sigma$ of $B$ by
$\sigma(g^{\rm op})=(uH(g)u^{-1})^{\rm op}$ for $g\in\End_{\mathcal U}(P)$.
Under the equivalence, the degree-$r$ cohomology of $J^nP$ is
$\Hom_{\mathcal U}(P,J^nP[r])\simeq\Hom_{\mathcal U}(H^nP,P[r])$,
which vanishes for $r\ne0$. In degree zero, $g^{\rm op}$ acts by
precomposition with $H^n(g)$. Identifying $H^nP$ with $P$ by iterating $u$,
we obtain the left $B$-module with underlying space $B$ and action
$b\cdot x=\sigma^n(b)x$ for $b,x\in B$.

Choose $N$ such that $S=\operatorname{im}\sigma^N=\operatorname{im}\sigma^{N+1}$.
The restriction $\alpha=\sigma|_S:S\to S$ is surjective by the choice of $N$, hence bijective by finite dimensionality.
For the inclusion $\iota:S\hookrightarrow B$ and the retraction
$\pi=\alpha^{-N}\sigma^N:B\to S$, we have $\sigma^n=\iota\alpha^n\pi$ for $n\ge N$.
For such $n$, let $X_n$ denote $B$ regarded as a left $S$-module via $\iota\alpha^n$.
Then $J^nP$ corresponds to $\pi_*X_n$, where $\pi_*$ is restriction along $\pi$.
Since $\pi_*X_n$ is perfect and $\pi$ is split, Remark~\ref{extension:inflation-reflection} shows that $X_n$ is perfect over $S$.
Moreover, $\pi\iota=1_S$, so $S$ is a direct summand of $B$ as a left $S$-module via $\iota$.
Twisting by $\alpha^n$ preserves the isomorphism class of the left regular $S$-module,
so $S$ is a summand of $X_n$. Thus $\thick_{\D{S}}(X_n)=\operatorname{per}(S)$.
Restriction along $\pi$ now gives
$\thick_{\D{B}}(\pi_*X_n)=\thick_{\D{B}}(\pi_*S)$ for all $n\ge N$.
The common generator $\pi_*S$ is perfect over $B$ as a summand of $\pi_*X_n$.
\end{proof}

\Needspace{5\baselineskip}
\begin{Prop}\label{extension:projective-stabilization}
Suppose that $R$ is Iwanaga--Gorenstein, ${}_RM$ is perfect and $M_R$ is projective.
If $F$ satisfies $(\mathrm M_a)$ for some $a\ge1$, then $\mathcal T_a=\mathcal T_{a+1}$.
\end{Prop}
\begin{proof}
Since $M_R$ is projective, $F$ agrees with the exact functor $M\otimes_R\mathord{-}$ on left $R$-modules. On $\mathcal K$, the restriction of $F$ has left adjoint
$L=M^\vee\otimesL_R\mathord{-}$, where $M^\vee=\Hom_{R^{\rm op}}(M,R)$, as in the proof of
Theorem~\ref{intro:completion}. Since the left $R$-module $M^\vee$ is projective, $L$ preserves
finitely generated projective left $R$-modules.

We first show that only finitely many isomorphism classes occur among the $L^nR$.
If an indecomposable projective left $R$-module occurs with multiplicity $m$ in $L^nR$, its copies contribute at least $m^2$ to $\dim_k\End_R(L^nR)$.
Since there are only finitely many such modules up to isomorphism, it suffices to bound this dimension independently of $n$.

Consider the Euler pairing $\chi$ on $K_0(\mathcal K)\otimes_{\mathbb Z}\mathbb Q$.
This space is finite dimensional since the classes of the indecomposable projective left $R$-modules span it. With $S_*=(S_R)_*$, Serre duality gives $\chi(y,x)=\chi(x,S_*y)$ for all $x,y$. Since $S_*$ is surjective,
$\chi(x,-)=0$ if and only if $\chi(-,x)=0$. Thus the left and right radicals of $\chi$ agree.
The adjunction identity $\chi(L_*x,y)=\chi(x,F_*y)$
shows that $L_*$ preserves the left radical and $F_*$ preserves the right radical. Thus both maps descend to the quotient $V$ by the common radical, where they induce adjoint maps $\ell$ and $f$, respectively.

Nondegeneracy on $V$ implies that $\ell^j$ and $f^j$ have equal ranks for every $j\ge0$.
We claim that their images coincide for large $j$.

For $X\in\mathcal T_a$ and $Y\in\mathcal K$, the map
$\Hom_{\mathcal K}(X,Y)\to\Hom_{\mathcal K}(FX,FY)$ identifies under adjunction with
precomposition by the counit $LFX\to X$. It is an isomorphism by $(\mathrm M_a)$, so the counit is invertible by Yoneda.
Taking $X=F^aQ$ for each indecomposable projective left $R$-module $Q$ gives $\ell f^{a+1}=f^a$.
Choose $d\ge a$ such that
$W=\operatorname{im}f^d=\operatorname{im}f^{d+1}$. On $W$, $f$ is invertible and
$\ell|_W=(f|_W)^{-1}$ because $\ell f^{a+1}=f^a$ and
$W\subseteq\operatorname{im}f^a$. Hence $W=\ell^dW\subseteq\operatorname{im}\ell^d$, and
equality follows from $\operatorname{rank}\ell^d=\operatorname{rank}f^d$.

For $n\ge d$ and $y\in V$, we have $\ell^ny\in W$, so $f\ell^{n+1}y=\ell^ny$. Hence for $x,y\in V$ we obtain
\[
 \chi(\ell^{n+1}x,\ell^{n+1}y)
 =\chi(\ell^nx,f\ell^{n+1}y)=\chi(\ell^nx,\ell^ny).
\]
Take $x=y$ to be the image of $[R]$ in $V$.
Since $L^nR$ is projective, $\chi(\ell^nx,\ell^nx)=\dim_k\End_R(L^nR)$.
Thus these dimensions are eventually constant, as required.

We next pass to a subcategory on which a power of $L$ fixes a generator.
Choose $b,h\ge a$ such that $L^{b+h}R\simeq L^bR$, and set $P=L^bR$, $\mathcal U=\thick(P)$, $H=L^h$ and $J=F^h$.
Then $HP\simeq P$, so $H$ preserves $\mathcal U$.
To see that $J$ does as well, take $X\in\mathcal T_a$. Since every $F^iX$ belongs to $\mathcal T_a$, iterating the counit isomorphism gives
$X\simeq L^bF^bX\in\thick(L^bR)=\mathcal U$.
As $h\ge a$, we have $J(\mathcal K)\subseteq\mathcal T_h\subseteq\mathcal T_a\subseteq\mathcal U$. Thus
$H\dashv J$ restricts to an adjunction on $\mathcal U$.

The projective left $R$-module $P$ has no self-extensions in nonzero degrees, and $\End_{\mathcal U}(P)=\End_R(P)$ is finite dimensional.
As a thick subcategory of $\mathcal K$, $\mathcal U$ is algebraic and idempotent-complete.
Lemma~\ref{extension:fixed-tilting-generator} applied to this adjunction shows that $\thick(J^nP)$ stabilizes.

Finally, apply $J^n$ to $J(\mathcal K)\subseteq\mathcal U\subseteq\mathcal K$ and take thick closures. This gives
$\mathcal T_{(n+1)h}\subseteq\thick(J^nP)\subseteq\mathcal T_{nh}$.
Hence $\thick(J^{n+1}P)\subseteq\mathcal T_{(n+1)h}\subseteq\thick(J^nP)$,
with equal outer terms for large $n$. Thus the descending chain of the
$\mathcal T_n$ stabilizes, and
Lemma~\ref{abstract:equivalences}\textup{(2)} gives $\mathcal T_a=\mathcal T_{a+1}$.
\end{proof}

\begin{proof}[\textup{\textbf{Proof of Theorem~\ref{intro:preservation}\textup{(1)}.}}\nopunct]
Passing to opposite algebras if necessary, we may assume that $M_R$ is projective. If $\id_A(A)<\infty$,
Lemma~\ref{extension:descent} shows that $R$ is Iwanaga--Gorenstein.
By Proposition~\ref{extension:one-sided}, the left $R$-module $M$ is perfect and $F$ satisfies $(\mathrm M_a)$ for some $a\ge1$.
The thick images stabilize by Proposition~\ref{extension:projective-stabilization},
so Theorem~\ref{intro:completion} gives $\id_{A^{\rm op}}(A)<\infty$.

Conversely, suppose that $\id_{A^{\rm op}}(A)<\infty$. The functor $\mathord{-}\otimesL_R M$ preserves finitely generated projective right $R$-modules since $M_R$ is projective.
The additive closures of the successive iterates of $R_R$ therefore form a descending chain in $\add(R_R)$. Each strict inclusion removes at least one isomorphism class of indecomposable projective right $R$-modules, so the additive closures stabilize. Their thick closures stabilize as well.
Theorem~\ref{intro:completion} over $R^{\rm op}$ now gives $\id_A(A)<\infty$.
\end{proof}

\begin{Rem}\label{extension:silting-discrete}
Every silting-discrete algebra $R$ satisfies Gorenstein symmetry.
Here silting-discreteness means that each interval in the silting order on the
isomorphism classes of basic silting objects of $\operatorname{per}(R)$ is finite
(see~\cite[Section~2]{AM}).

Suppose that $R_R$ has finite injective dimension. Dualizing a finite injective
resolution of $R_R$ shows that $I=D(R_R)$ is perfect. Since $I$ is an injective
left $R$-module, $\Ext_R^i(I,I)=0$ for all $i>0$, so $I$ is presilting.
The category $\mathcal K$ is Krull--Schmidt because it is Hom-finite and idempotent-complete. For $X,Y\in\mathcal K$, bases of the morphism spaces from $X$ to $Y$ and from $Y$ to $X$ give right and left $\add(X)$-approximations of $Y$, respectively.
By~\cite[Theorem~2.15]{AM}, $I$ is a summand of a silting object $T$.
The summand count in \cite[Corollary~2.28]{AI} shows that $T$ has as many pairwise nonisomorphic
indecomposable summands as there are simple left \mbox{$R$-modules} up to isomorphism.
The injective envelope of each simple left $R$-module occurs in $I$, so $\add(I)=\add(T)$.
Thus $I$ generates $\mathcal K$. In particular, the left regular $R$-module
belongs to $\Kb{\inj{R}}$ and has finite injective dimension.
The duality $\rHom_R(-,R)$ reverses the silting order, so $R^{\rm op}$ is also
silting-discrete. The same argument over $R^{\rm op}$ gives the converse.

Thus, if $R$ is silting-discrete and $M$ is projective as a left $R$-module or as a right $R$-module, then $A$ satisfies Gorenstein symmetry by Theorem~\ref{intro:preservation}\textup{(1)}.
\end{Rem}

% Keep the local spacing changes within this subsection.
\begingroup
\setlength{\topsep}{6pt plus 2pt minus 2pt}
\addtolength{\abovedisplayskip}{-2pt}\addtolength{\belowdisplayskip}{-2pt}
\setlength{\partopsep}{1pt plus 1pt minus 1pt}
\subsection{Bimodules supported at a primitive idempotent}\label{support:section}

We prove Theorem~\ref{intro:preservation}\textup{(2)}. Suppose that $R$ satisfies Gorenstein symmetry, $M=Me$ for a primitive idempotent $e\in R$ and $m=\pd_R(M)<\infty$. We may assume $M\ne0$.
Let $P^\bullet$ be a minimal projective resolution of the left $R$-module $M$, with
\[
 P^{-i}\simeq (Re)^{\oplus b_i}\oplus Q_i,\qquad Q_i\in\add(R(1-e))\qquad(0\le i\le m).
\]
Since $M\otimes_R Re\simeq M$ and $M\otimes_R R(1-e)=0$, no summand of $R(1-e)$ is isomorphic to $Re$.
Thus $b_i$ is the multiplicity of $Re$ in $P^{-i}$.

These multiplicities control both directions of the proof. When $A$ has finite left self-injective dimension, we use the degrees in which $Re$ occurs. When it has finite right self-injective dimension, we prove that $\sum_i b_i\le1$.

For an object $X$ of a triangulated category $\mathcal D$, write $h(X)=\max\{r\in\mathbb Z\mid\Hom_{\mathcal D}(X,X[r])\ne0\}$ whenever this maximum exists. The next lemma computes $h$ from the two ends of a filtration.

\Needspace{6\baselineskip}
\begin{Lem}\label{support:extreme}
Let $\mathcal E$ be an additive category and $H:\Kb{\mathcal E}\to\mathcal D$ a triangle functor. Let $P^\bullet\in\Kb{\mathcal E}$ and $Q=H(P^\bullet)$.
Fix isomorphisms $X_i=H(P^i)\simeq X^{\oplus r_i}$ for an object $X$ with $h(X)$ defined.
Assume that $r_i>0$ for some $i$, and let $u$ and $v$ be the least and greatest such indices.
If all entries of the maps $d_i=H(d_P^i):X_i\to X_{i+1}$ lie in a nilpotent subring $N$ of $\End_{\mathcal D}(X)$, not necessarily containing the identity, then $h(Q)=h(X)+v-u$.
\end{Lem}
\begin{proof}
Put $h=h(X)$, $s=h+v-u$ and $U_i=X_i[-i]$.
The brutal truncations of $P^\bullet$ give a filtration of $Q$ with layers $U_i$. Write $Q_{[i,j]}$ for the image under $H$ of the complex truncated to degrees $i$ through $j$.
Thus $Q\simeq Q_{[u,v]}$. If $u=v$, the assertion follows from $Q\simeq U_u$.

All morphisms below are taken in $\mathcal D$. For $t>h+j-i$ we have $\Hom(U_i,U_j[t])=0$. Applying the truncation triangles successively to the source and target gives
\[
 \Hom(Q_{[i,i']},Q_{[j',j]}[t])=0\qquad(t>h+j-i).
\]
In particular, $\Hom(Q,Q[t])=0$ for $t>s$. At $t=s$, inclusion of the highest layer and projection onto the lowest layer induce surjections
\[
 \Hom(X_u,X_v[h])\xrightarrow{\alpha}\Hom(U_u,Q[s])
 \xrightarrow{\beta}\Hom(Q,Q[s]).
\]
We need to show that $\beta\circ\alpha$ is nonzero.

By the triangle for $U_v\to Q\to Q_{[u,v-1]}$, the kernel of $\alpha$ comes from maps $U_u\to Q_{[u,v-1]}[s-1]$.
By the vanishing above, these maps factor through $U_{v-1}[s-1]$. Thus $\ker\alpha$ consists of maps obtained by postcomposition with $d_{v-1}[h]$.

Similarly, the triangle for $Q_{[u+1,v]}\to Q\to U_u$ shows that $\ker\beta$ comes from maps $Q_{[u+1,v]}\to Q[s-1]$.
Each such map factors through the projection onto $U_{u+1}$, and the resulting map lifts to $U_v[s-1]$, again by the same vanishing.
Thus each element of $\ker\beta$ lifts under $\alpha$ to a map of the form $f\circ d_u$.

Let $V=\Hom(X,X[h])$. Every matrix in $\ker(\beta\circ\alpha)$ therefore has entries in $NV+VN$, where $N$ acts by shifted postcomposition and by precomposition.
Choose $p\ge1$ with $N^p=0$. If $V=NV+VN$, iterating $2p-1$ times gives $V=0$, a contradiction.
A matrix with one entry outside $NV+VN$ now gives a nonzero map $Q\to Q[s]$.
\end{proof}

\Needspace{5\baselineskip}
\begin{proof}[\textup{\textbf{Proof of Theorem~\ref{intro:preservation}\textup{(2)}.}}\nopunct] Assume $\id_A(A)<\infty$. 
Set $a=\id_A(A)+1$ and $X=F^aR$. By Theorem~\ref{intro:completion}, it suffices to prove $\mathcal T_a=\mathcal T_{a+1}$. We may assume $X\ne0$.
Proposition~\ref{extension:one-sided}\textup{(2)} gives $(\mathrm M_a)$, so $F$ is fully faithful on $\thick(X)$. In particular, $FX\ne0$ and $h(FX)=h(X)$, where $h(X)$ exists since $X$ is perfect.

Apply Lemma~\ref{support:extreme} to $H=F^a$ on $\mathcal K=\Kb{\prj{R}}$ and to $P^\bullet$. We have $F^a(P^\bullet)\simeq FX$.
Since $F(Re)\simeq M$ and $F(R(1-e))=0$, we have $F^a(P^{-i})\simeq X^{\oplus b_i}$.
By minimality, the entries of the differentials between copies of $Re$ belong to $\rad(\End_R(Re))$. Its image under $F^a$ is a nilpotent subring of $\End_{\mathcal K}(X)$.
The equality $h(FX)=h(X)$ now forces all nonzero layers to occur in one degree, say $-j$.
Thus $FX\simeq X^{\oplus b_j}[j]$, and $\thick(FX)=\thick(X)$ as required.
\end{proof}

For the converse, let $T=-\otimesL_R M$ on $\D{R\opp}$. We now view the derived tensor powers $C_n\simeq T^nR$ as complexes of right $R$-modules.
The right action on $M$ factors through $\Gamma=R/R(1-e)R$. This is a nonzero quotient of the local algebra $eRe$. We regard right $\Gamma$-modules as right $R$-modules via $R\twoheadrightarrow\Gamma$.
For $Y\in\Db{R\opp}$, resolving $Y$ by projective right $R$-modules shows that each $H^i(TY)$ is a right $\Gamma$-module.

\Needspace{5\baselineskip}
\begin{Lem}\label{support:right}
Suppose that $R$ satisfies Gorenstein symmetry, $0\ne M=Me$ for a primitive idempotent $e\in R$ and $\pd_R(M)<\infty$. If $A$ has finite right self-injective dimension, then $R$ is Iwanaga--Gorenstein, $M_R$ is perfect and $\sum_{i=0}^m b_i\le1$.
\end{Lem}
\begin{proof}
Put $d=\id_{A\opp}(A)$. Since $\pd_R(M)<\infty$, Lemma~\ref{extension:descent} applied to $A\opp$ gives $\id_{R\opp}(R)<\infty$. Hence $R$ is Iwanaga--Gorenstein.
By Proposition~\ref{extension:one-sided}\textup{(2)(3)} over $R\opp$, $M_R$ is perfect and $T$ satisfies $(\mathrm M_{d+1})$.
Thus for each $s\in\mathbb Z$ the spaces $\Hom_{\mathcal K'}(C_n,C_n[s])$ are isomorphic for all $n\ge d+1$, where $\mathcal K'=\operatorname{per}(R\opp)$.
We first use the degrees of nonzero self-maps, then the dimensions of the endomorphism spaces.

Let $S$ be the unique simple right $\Gamma$-module up to isomorphism, and write $\ell$ for composition length over $\Gamma$.
The complex $S\otimes_R P^\bullet$ has zero differentials by minimality, and only the copies of $Re$ contribute.
Thus $\dim_k H^{-i}(TS)=b_i\dim_k S$, so $\ell(H^{-i}(TS))=b_i$.
If $TS=0$, the assertion follows.

Let $a$ and $b$ be the lowest and highest degrees of nonzero cohomology of $TS$.
They are also the extreme degrees for $TY$ whenever $Y$ is a nonzero right $\Gamma$-module.
Indeed, induction on length using $0\to Y'\to Y\to S\to0$ gives vanishing outside $[a,b]$, an injection $H^a(TY')\to H^a(TY)$ and a surjection $H^b(TY)\to H^b(TS)$.

For $n\ge1$, let $u$ and $v$ be the lowest and highest degrees of nonzero cohomology of $C_n$. Applying $T$ to the standard truncation triangles of $C_n$ gives
\[
 H^{u+a}(C_{n+1})\simeq H^a(T H^u(C_n)),\qquad
 H^{v+b}(C_{n+1})\simeq H^b(T H^v(C_n)),
\]
with vanishing outside $[u+a,v+b]$. Since $C_1=M$, it follows that $v-u=(n-1)(b-a)$.
A simple quotient of $H^v(C_n)$ and a simple submodule of $H^u(C_n)$ give a composite
\[
 C_n\longrightarrow H^v(C_n)[-v]\longrightarrow S[-v]
 \longrightarrow H^u(C_n)[-v]\longrightarrow C_n[u-v]
\]
which is nonzero on $H^v$.
For $n\ge d+1$, the set of degrees $s$ with $\Hom_{\mathcal K'}(C_n,C_n[s])\ne0$ is independent of $n$ and finite since $C_{d+1}$ is perfect.
It contains $u-v=-(n-1)(b-a)$, so $a=b$.

It remains to show that $t=\ell(H^a(TS))=\sum_i b_i$ is one.
The functor $H^aT$ is exact on right $\Gamma$-modules and multiplies lengths by $t$.
Thus $C_n$ is a shift of a right $\Gamma$-module $Y_n$ of length $t^{n-1}\ell(M)$ for $n\ge1$.
If $\top(Y_n)\simeq S^{\oplus q_n}$, the projective cover over $\Gamma$ gives $\ell(Y_n)\le q_n\ell(\Gamma)$.
Composing the projections onto the $q_n$ copies of $S$ with a fixed embedding $S\to Y_n$ gives $q_n$ linearly independent endomorphisms of $Y_n$.
Hence $q_n\le\dim_k\End_{\mathcal K'}(C_n)$, which is constant for $n\ge d+1$.
The bound on $\ell(Y_n)$ forces $t=1$.
\end{proof}

If $Re$ occurs just once, $T$ acts on right $\Gamma$-modules by restriction of scalars followed by a shift. We use this to prove stabilization, even when $e$ is not primitive.

\Needspace{5\baselineskip}
\begin{Lem}\label{support:orbit}
Let $e\in R$ be an idempotent with $M=Me$, and suppose that $M_R$ is perfect.
Assume that the left $R$-module $M$ has a finite projective resolution with terms $P^{-i}\simeq (Re)^{\oplus b_i}\oplus Q_i$, where $Q_i\in\add(R(1-e))$ and $\sum_i b_i\le1$.
Then the chain $\thick_{R\opp}(T^nR)$ stabilizes.
\end{Lem}
\begin{proof}
If $M=0$, then $TR=0$. Assume $M\ne0$ and put $\Gamma=R/R(1-e)R$.
For a right $\Gamma$-module $Y$, we compute $H^i(TY)$ as a $k$-space by tensoring $Y$ with the given resolution.
Since $Y\otimes_R Q_i=0$ and \mbox{$Y\otimes_R Re\simeq Y$}, we have $TY=0$ if all $b_i$ vanish. In this case $T^2R\simeq TM=0$.

Otherwise $b_j=1$ for a unique $j$. Then $H^{-j}(TY)\simeq Y$ naturally as $k$-spaces, and all other cohomology vanishes.
Write $y\cdot c$ for the right $\Gamma$-action on $Y$ under this identification. For $Y=\Gamma$, set $\sigma(c)=1\cdot c$. Naturality for the maps $\Gamma\to Y$, $1\mapsto y$, gives $y\cdot c=y\sigma(c)$, and the module axioms imply that $\sigma$ is a $k$-algebra endomorphism of $\Gamma$. Thus $TY\simeq Y_\sigma[j]$, where $Y_\sigma$ denotes $Y$ with this action.

Choose $h\ge0$ such that $\Delta=\sigma^h(\Gamma)=\sigma^{h+1}(\Gamma)$. Then $\tau=\sigma|_\Delta$ is an automorphism.
For $s\in\mathbb Z$, let $Y_s$ be the right $R$-module obtained from $M|_\Delta$ by restriction along $R\twoheadrightarrow\Gamma\xrightarrow{\tau^s\circ\sigma^h}\Delta$. The formula for $TY$ gives
\[
 T^{h+1}R\simeq Y_0[hj],\qquad TY_s\simeq Y_{s+1}[j].
\]
Since $M_R$ is perfect, $T$ preserves $\operatorname{per}(R\opp)$. Thus $Y_s$ is perfect for $s\ge0$.
To obtain $Y_0$ up to shift from higher powers of $T$, we show that $Y_s$ is perfect for negative $s$ as well.

Put $p=\pd_{R\opp}(Y_0)$ and $\overline R=R/\rad(R)$. Fix a resolution of $\overline R$ by finitely generated free left $R$-modules. Tensoring with $Y_s$ gives a complex
$U\xrightarrow{a_s}V\xrightarrow{b_s}W$ in degrees $-p-2,-p-1,-p$, where the underlying $k$-spaces are independent of $s$. For $r=\dim_k V$, we have
\[
 \dim_k\Tor_{p+1}^R(Y_s,\overline R)=r-\operatorname{rank}(a_s\oplus b_s).
\]
Since the rank is $r$ at $s=0$, we can fix an $r\times r$ minor of $a_s\oplus b_s$ whose value $c_s$ satisfies $c_0\ne0$ (take $c_s=1$ if $r=0$). Whenever $c_s\ne0$, the Tor group vanishes. A minimal projective resolution of the right $R$-module $Y_s$ then gives $\pd_{R\opp}(Y_s)\le p$.

Suppose that $Y_{s_0}$ is not perfect for some $s_0<0$. Since $TY_s\simeq Y_{s+1}[j]$ and $T$ preserves perfect complexes, no $Y_s$ with $s\le s_0$ is perfect. Thus $c_s=0$ for $s\le s_0$. As $c_0\ne0$, the sequence $(c_s)_{s\in\mathbb Z}$ has a first nonzero term. Its translates $(c_{s+t})_{s\in\mathbb Z}$, $t\in\mathbb Z$, are linearly independent because their first nonzero terms occur at distinct indices.

However, in fixed bases the entries of $a_s$ and $b_s$ depend linearly on those of $\tau^s$ by the definition of the right $R$-action on $Y_s$. Hence $c_s=f(\tau^s)$ for a polynomial $f$ of degree at most $r$ in the matrix entries. For $t\in\mathbb Z$, put $f_t(X)=f(X\tau^t)$. Then $c_{s+t}=f_t(\tau^s)$ and $\deg f_t\le r$. Since the $f_t$ span a finite-dimensional space, so do the translates, a contradiction.

Take $q=h+2$. Since $Y_{-q}$ is perfect, $\thick_{R\opp}(T^qR)$ contains $T^qY_{-q}\simeq Y_0[qj]$ and hence also $T^{h+1}R$. The terms at $h+1$ and $h+2$ coincide, proving stabilization.
\end{proof}

\Needspace{4\baselineskip}
\begin{proof}[\textup{\textbf{Completion of the proof of Theorem~\ref{intro:preservation}\textup{(2)}.}}\nopunct]
Suppose that $\id_{A\opp}(A)<\infty$. By Lemma~\ref{support:right}, $M_R$ is perfect and $\sum_i b_i\le1$.
By Lemma~\ref{support:orbit}, the chain in $\operatorname{per}(R\opp)$ stabilizes. Applying Theorem~\ref{intro:completion} to $A\opp$, we obtain $\id_A(A)<\infty$.
\end{proof}

In particular, if either self-injective dimension of $A$ is finite, then $Re$ occurs at most once in the entire minimal projective resolution of the left $R$-module $M$ by Lemma~\ref{support:right}.
If $Re$ is absent, $F^2R=0$. If it occurs in degree $-j$, tensoring on the left with $M$ gives $F^2R\simeq M[j]$ in $\operatorname{per}(R)$, so $F^nR\simeq M[(n-1)j]$ for $n\ge1$.
Thus each nonzero derived tensor power of $M$ has cohomology in a single degree.

If the left $R$-module $M$ is indecomposable, the support condition $M=Me$ holds automatically. Indeed, for a primitive orthogonal decomposition $1_R=\sum_i e_i$, the sum $M=\bigoplus_i Me_i$ is direct as a left $R$-module, so exactly one summand is nonzero.

\endgroup

\Needspace{6\baselineskip}
\subsection{Bimodule summands}\label{closure:section}

We ask when removing $W$ from $M=N\oplus W$ preserves finiteness of the left self-injective dimension.
Part~\textup{(1)} below allows us to use $N$ in the generation condition. Part~\textup{(2)} uses only the summands of $W$.

\Needspace{6\baselineskip}
\begin{Theo}\label{closure:multiplicities}
Let $M=N\oplus W$ be a direct sum of $R$-bimodules, where $W=\bigoplus_{i=1}^t W_i$.
Put $A=R\ltimes M$ and $B=R\ltimes N$. Regard $W$ as a $B$-bimodule via $B\to R$.
For $1\le i\le t$, put $W(i)=\bigoplus_{j\ne i}W_j$. Then the \mbox{following hold.}
\begin{enumerate}
\item Suppose that $\id_A(A)<\infty$ and that
\[
 {}_R W_i\in\thick_{\Db{R}}({}_R N\oplus {}_R W(i))\qquad(1\le i\le t).
\]
Then $\id_B(B)<\infty$. If $B$ is Iwanaga--Gorenstein, then so is $A$, and
$W^{\otimes_B^{\mathbb L}n}=0$ in $\D{B^e}$ for some $n\ge1$.
The analogous assertions hold with left and right interchanged.
\item Suppose that $B$ is Iwanaga--Gorenstein and that either
\[
 {}_R W_i\in\thick_{\Db{R}}({}_R W(i))\quad\text{for all }i,
 \qquad\text{or}\qquad
 (W_i)_R\in\thick_{\Db{R^{\rm op}}}(W(i)_R)\quad\text{for all }i.
\]
Then $A$ satisfies Gorenstein symmetry. Moreover, $A$ is Iwanaga--Gorenstein if and only if $W$ is perfect on both sides over $B$ and $W^{\otimes_B^{\mathbb L}n}=0$ in $\D{B^e}$ for some $n\ge1$.
\end{enumerate}
\end{Theo}
\begin{proof}
As $M^2=0$ in $A$, we have $A\simeq B\ltimes W$.
For \textup{(1)}, we first show $\id_A(W)<\infty$.
Let \mbox{$G=\rHom_R(M,-)$}. The unit $\lambda:R\to GM$ has zero off-diagonal components relative to $M=N\oplus W_1\oplus\cdots\oplus W_t$.
Indeed, for summands $X$ and $Y$ in different positions, the map $R\to\rHom_R(X,Y)$ is determined by the image of $1_R$ in $\Hom_R(X,Y)$, which is the zero composite $X\hookrightarrow M\twoheadrightarrow Y$.
Thus $\rHom_R(X,Y)$ is a direct summand of $C_\lambda$ in~$\D{R}$, with left $R$-action induced by the right $R$-action on $X$.
Applying $\rHom_R(W_i,-)$ to the hypothesis in \textup{(1)} shows that $\rHom_R(W_i,W_i)$ also belongs to $\thick_{\D{R}}(C_\lambda)$. Hence $GW\in\thick_{\D{R}}(C_\lambda)$.

By Proposition~\ref{extension:one-sided}\textup{(1)}, $W$ has finite injective dimension over $R$ as a summand of $M$.
The same proposition gives $G^jC_\lambda\in\Kb{R\text{-}\mathrm{inj}}$ for $j\ge0$ and $G^jC_\lambda=0$ for all sufficiently large $j$.
Applying $G^j$ to $GW\in\thick_{\D{R}}(C_\lambda)$ gives $G^{j+1}W\in\thick_{\D{R}}(G^jC_\lambda)$, so both conclusions hold for $G^{j+1}W$.
Since the $A$-action on $W$ factors through $R$, the formula of Minamoto and Yamaura \cite[Corollary~5.4]{MY1} applied~to~$A^{\rm op}$~gives
\[
 \id_A(W)=\sup_{j\ge0}\{\id_R(G^jW)+j\}<\infty.
\]
The exact sequence $0\to W\to A\to B\to0$ now gives $\id_A(B)<\infty$.
Since the projection $A\to B$ has an algebra section, Remark~\ref{extension:inflation-reflection} gives $\id_B(B)<\infty$.

Suppose that $B$ is Iwanaga--Gorenstein. Then $DB\in\operatorname{per}(B)=\thick_B(B)$.
After inflation along \mbox{$A\to B$} we have $DB\in\thick_A(B)$, so $\id_A(B)<\infty$ implies $\id_A(DB)<\infty$.
We now work over $B$ and put \mbox{$G_W=\rHom_B(W,-)$}. Applying \cite[Corollary~5.4]{MY1} over $B^{\rm op}$ gives
\[
 \id_B(G_W^n(DB))+n\le\id_A(DB)\qquad(n\ge0).
\]
For $n>\id_A(DB)$ the inequality forces $G_W^n(DB)=0$, since this complex has no negative cohomology.
By tensor--Hom adjunction, $G_W^n(DB)\simeq D((W^{\otimes_B^{\mathbb L}n})_B)$.
Thus the derived tensor powers of $W$ over $B$ eventually vanish. By Theorem~\ref{intro:completion} over $B$, the functor $W\otimesL_B\mathord{-}$ preserves $\operatorname{per}(B)$. Its thick images stabilize at zero, so the same theorem shows that $A$ is Iwanaga--Gorenstein.
The right-hand assertions follow by passing to opposite algebras.

For \textup{(2)}, we may assume the first of the two generation conditions by passing to opposite algebras if necessary.
If $\id_A(A)<\infty$, then $A$ is Iwanaga--Gorenstein by \textup{(1)}.

Conversely, assume $\id_{A^{\rm op}}(A)<\infty$. We must now use the generation condition on left $R$-modules to control the derived tensor powers of $W$ as complexes of right $B$-modules.
Inflation along $B\to R$ is exact, so each $W_i$ belongs to the thick subcategory of $\Db{B}$ generated by $W(i)$.
We show that a power of $J=W^{\rm op}\otimesL_{B^{\rm op}}\mathord{-}$ kills $B^{\rm op}$.
By Proposition~\ref{extension:one-sided}
and Lemma~\ref{abstract:equivalences}\textup{(1)}, $J$ preserves perfect complexes and is
fully faithful on $\thick(J^b B^{\rm op})$ for some $b\ge1$. If $J^b B^{\rm op}$
has a nonzero indecomposable summand $X$, then $JX$ is nonzero and indecomposable.
Exactly one term in its decomposition
$JX\simeq\bigoplus_i(W_i^{\rm op}\otimesL_{B^{\rm op}}X)$ is therefore nonzero.

Viewing left $B$-modules as right $B^{\rm op}$-modules, apply the functor
$\mathord{-}\otimesL_{B^{\rm op}}X:\Db{B}\to\Db{k}$, which takes values in the bounded category since $X$ is perfect over $B^{\rm op}$.
It sends $W_i$ to the underlying $k$-complex of the $i$-th summand of $JX$.
Each such complex therefore belongs to the thick subcategory generated by the others.
Since forgetting the right $B$-action reflects vanishing, the unique nonzero complex would belong to the thick subcategory generated by zero, a contradiction.
Thus $J^b B^{\rm op}=0$, and Theorem~\ref{intro:completion} over $B^{\rm op}$
gives $\id_A(A)<\infty$.

If $A$ is Iwanaga--Gorenstein, Proposition~\ref{extension:one-sided}\textup{(3)} over $B$ and $B^{\rm op}$ gives perfectness of $W$ on both sides, and \textup{(1)} gives tensor nilpotence.
Conversely, suppose that $W$ is perfect on both sides over $B$ and $W^{\otimes_B^{\mathbb L}n}=0$ for some $n\ge1$.
Then the $n$-th power of $W\otimesL_B\mathord{-}$ vanishes, so its right adjoint $G_W^n$ also vanishes.
Since $DB$ generates $\operatorname{per}(B)$ and $G_W(DB)\simeq D(W_B)$ is perfect, $G_W$ preserves perfect complexes.
Thus a cone of the unit $B\to G_W W$ and all its iterates under $G_W$ are perfect.
Corollary~\ref{extension:finite-unit-criterion} gives finite left self-injective dimension for $A$, and \textup{(1)} gives finiteness on the right.
\end{proof}

\begin{proof}[\textup{\textbf{Proof of Theorem~\ref{intro:preservation}\textup{(3)}.}}\nopunct]

Let $W=\bigoplus_{j=1}^s U_j^{\oplus d_j}$ with $d_j\ge2$ for each $j$, and suppose that $B=R\ltimes N$ satisfies Gorenstein symmetry.
Each copy of $U_j$ has an isomorphic partner, so the generation condition in Theorem~\ref{closure:multiplicities}\textup{(1)} holds on both sides.
If $R\ltimes(N\oplus W)$ has finite self-injective dimension on either side, then so does $B$ on that side.
By symmetry, $B$ is Iwanaga--Gorenstein. The same theorem now shows that $R\ltimes(N\oplus W)$ is Iwanaga--Gorenstein.
Taking $N=0$ and $W=M=U^{\oplus m}$ with $m\ge2$ proves \textup{(3)}.
\end{proof}

\Needspace{6\baselineskip}
We now keep $R$ fixed and ask which summands are needed for a counterexample.

\begin{Koro}\label{closure:reduction}
Suppose that $R$ satisfies Gorenstein symmetry and that $A$ has finite left and infinite right self-injective dimension.
Among the $R$-bimodule direct summands $N$ of $M$ for which $R\ltimes N$ also has finite left and infinite right self-injective dimension, choose one of least $k$-dimension.
Then $N\ne0$, and for every decomposition $N=U_1\oplus\cdots\oplus U_t$ into indecomposable $R$-bimodules,
\[
 {}_R U_i\notin\thick_{\Db{R}}\!\left(\bigoplus_{j\ne i}{}_R U_j\right)
 \qquad(1\le i\le t).
\]
In particular, the $U_i$ are pairwise nonisomorphic as left $R$-modules, and every ordering gives a strictly increasing chain
\[
 0=\mathcal V_0\subsetneq\mathcal V_1\subsetneq\cdots\subsetneq\mathcal V_t,
 \qquad
 \mathcal V_i=\thick_{\Db{R}}(U_1,\ldots,U_i)\quad(1\le i\le t).
\]
The analogous statement holds with left and right interchanged.
\end{Koro}
\begin{proof}
Since $R$ satisfies Gorenstein symmetry, $N$ cannot be zero.
Fix $i$ and put $U=U_i$, $V=\bigoplus_{j\ne i}U_j$ and $B=R\ltimes V$.
Suppose that ${}_R U\in\thick_{\Db{R}}({}_R V)$.
Apply Theorem~\ref{closure:multiplicities}\textup{(1)} to $N=V\oplus U$, with $U$ as the only summand to be removed.
Hence $\id_B(B)<\infty$.
If $B$ were Iwanaga--Gorenstein, the same theorem would imply that $R\ltimes N$ is Iwanaga--Gorenstein, a contradiction.
Thus $B$ has finite left and infinite right self-injective dimension, contradicting the minimality of $N$.

Thus no $U_i$ belongs to the thick subcategory generated by the remaining summands. In particular, $U_i\notin\mathcal V_{i-1}$ in any ordering.
Passing to opposite algebras proves the right-hand version.
\end{proof}

\begin{Rem}\label{closure:generation-examples}
For an Iwanaga--Gorenstein algebra $R$, Theorem~\ref{closure:multiplicities}\textup{(2)} gives symmetry for $R\ltimes(U\oplus V)$ whenever the $R$-bimodules $U$ and $V$ are isomorphic as left $R$-modules, regardless of their right $R$-actions.
For $m\ge2$, the same theorem shows that if $R\ltimes U^{\oplus m}$ is Iwanaga--Gorenstein, then some derived tensor power of $U^{\oplus m}$ vanishes.
This fails for $m=1$ and $R=U=k$, since $k\ltimes k\simeq k[\varepsilon]/(\varepsilon^2)$ is symmetric but every tensor power of $k$ over itself is nonzero.
\end{Rem}

\subsection{Self-injective bases and sharp bounds}\label{selfinj:section}

Over a self-injective base, finite projective dimension implies projectivity.
When $M$ is projective over $R$ on both sides, a single map between ordinary Hom spaces detects finiteness.

\Needspace{7\baselineskip}
\begin{Theo}\label{selfinj:symmetry}
Suppose that $R$ is self-injective with $t$ isomorphism classes of simple left $R$-modules.
Let $P_0=R$ and $P_j=M^{\otimes_R j}$ for $j\ge1$. Then the following hold.
\begin{enumerate}
\item $A$ satisfies Gorenstein symmetry. In the finite case, $\id_A(A)=\id_{A^{\rm op}}(A)\le t-1$.
\item $A$ is Iwanaga--Gorenstein if and only if $M$ is projective over $R$ on both sides and tensoring with $M$ induces an isomorphism
\[
 \Hom_R(P_t,R)\longrightarrow\Hom_R(P_{t+1},M),\qquad f\longmapsto 1_M\otimes f.
\]
\end{enumerate}
\end{Theo}
\begin{proof}
If $\id_A(A)<\infty$, Proposition~\ref{extension:one-sided}\textup{(3)} shows that ${}_RM$ is perfect, hence projective.
By Theorem~\ref{intro:preservation}\textup{(1)}, $\id_{A^{\rm op}}(A)<\infty$.
The same argument over $A^{\rm op}$ proves the converse and shows that $M_R$ is projective in the finite case.

We prove the criterion in \textup{(2)} before deriving the bound in \textup{(1)}.
Assume that $M$ is projective over $R$ on both sides.
On left $R$-modules, $F$ and $G$ agree with the exact functors $M\otimes_R\mathord{-}$ and $\Hom_R(M,-)$, respectively.
Exactness of $F$ implies that its right adjoint $G$ preserves injective left $R$-modules.
Since $R$ and $M$ are injective as left $R$-modules, each $G^jC_\lambda$ is represented
by the map $G^jR\to G^{j+1}M$ between injective left $R$-modules in degrees $-1$ and $0$.
For a left $R$-module $X$, write $\phi_X$ for the map
$\Hom_R(X,R)\to\Hom_R(M\otimes_R X,M)$ induced by $F$.
Under $G^j\simeq\Hom_R(P_j,-)$, the underlying linear map of $G^j\lambda$
is $\phi_{P_j}$. By Criterion~\ref{prelim:minamoto-yamaura} and symmetry, $A$ is
Iwanaga--Gorenstein exactly when $\phi_{P_j}$ is an isomorphism for all sufficiently large $j$.

Since $P_1\in\add(R)$, iterating $F$ gives $\add(P_{j+1})\subseteq\add(P_j)$,
and equality at one step implies equality at every later step. Each strict inclusion removes at least one of the $t$ isomorphism classes of indecomposable projective left $R$-modules.
Thus $\add(P_j)=\add(P_t)$ for $j\ge t$. If $P_t\ne0$, at least one class remains,
so $\add(P_{t-1})=\add(P_t)$ as well. The left $R$-modules $X$ for which $\phi_X$ is an
isomorphism are closed under finite sums and direct summands. Hence the condition for
all sufficiently large $j$ is equivalent to the invertibility of $\phi_{P_t}$, the map in \textup{(2)}.

To prove the bound in part~\textup{(1)}, suppose that $A$ is Iwanaga--Gorenstein. Then $G^jC_\lambda=0$ for $j\ge t$.
For $0\le j\le t-2$, the two-term injective complex above gives
$\id_R(G^jC_\lambda)+j+1\le t-1$.
For $j=t-1$ we distinguish two cases.
If $P_t\ne0$, equality of the additive closures at $t-1$ and $t$ makes
$\phi_{P_{t-1}}$ an isomorphism, so $G^{t-1}C_\lambda=0$.
If $P_t=0$, then $G^t=0$, and $G^{t-1}C_\lambda\simeq(G^{t-1}R)[1]$
is represented by an injective left $R$-module in degree $-1$. Thus $\id_R(G^{t-1}C_\lambda)+t\le t-1$.
Since $\id_R(M)\le0$, the dimension formula in the proof of Proposition~\ref{extension:one-sided} gives $\id_A(A)\le t-1$.
The two self-injective dimensions of an Iwanaga--Gorenstein algebra agree
(see~\cite[Section~5.3.2]{MY1}).
\end{proof}

\Needspace{5\baselineskip}
\begin{Ex}\label{selfinj:sharp}
\mbox{Theorems}~\ref{intro:completion} and~\ref{selfinj:symmetry}\textup{(1)} both give sharp bounds.
For $t\ge1$, let $Q$ be the linearly oriented quiver $1\to\cdots\to t$.
Let $J$ be the two-sided ideal of the path algebra $kQ$ generated by all arrows of~$Q$.
The vertex idempotents $e_1,\ldots,e_t$ span a subalgebra $R\simeq k^t$ of $A=kQ/J^2$, and $A=R\ltimes M$ with $M=J/J^2$. Write $S_i=Re_i$ and regard each $S_i$ as a left $A$-module via $A\to R$.

For $i<t$, the projective cover $Ae_i\to S_i$ has kernel $S_{i+1}$, while $Ae_t=S_t$.
Thus $\pd_A(S_i)=t-i$ and $\gd(A)=t-1$.
Since $\Hom_A(Ae_i,S_t)=0$ for $i<t$ and $\End_A(S_t)=k$, applying $\Hom_A(-,S_t)$ to the resolution of $S_1$ gives $\Ext_A^{t-1}(S_1,S_t)\simeq k$.
Since $S_t$ is a direct summand of $A$, we obtain \mbox{$d=\id_A(A)=t-1$}.
Reversing the vertices gives $A^{\rm op}\simeq A$, so the same equality holds on the right.

Over $R$, tensoring with $M$ sends $S_i$ to $S_{i+1}$ for $i<t$ and kills $S_t$. Hence $F^nR\simeq\bigoplus_{i=n+1}^t S_i$ for $0\le n\le t$, with the empty sum understood as zero. Since $R$ is semisimple, the thick images decrease strictly from $\mathcal T_0$ to $\mathcal T_t=0$. Thus the first equality $\mathcal T_t=\mathcal T_{t+1}$ occurs at $t=d+1$.
\end{Ex}

We can also apply Theorem~\ref{selfinj:symmetry}\textup{(1)} to the diagonal blocks of an upper triangular algebra.
Write \mbox{$1_R=e_1+\cdots+e_t$} as a sum of pairwise orthogonal nonzero idempotents.
Suppose that each $e_iRe_i$ is self-injective and that $e_jRe_i=e_jMe_i=0$ for $j>i$.
Then $A$ is upper triangular with diagonal blocks \mbox{$e_iAe_i\simeq e_iRe_i\ltimes e_iMe_i$}, each of which satisfies Gorenstein symmetry.
Now induction on $t$ using \mbox{\cite[Example~1\textup{(2)} and Proposition~8]{QH}} gives symmetry for $A$.

\section{Stabilization on subcategories and quotients}\label{layers:section}

We give several criteria for stabilization and show how to combine them along a filtration.
As in Section~\ref{abstract:section}, let $\mathcal K$ be an essentially small idempotent-complete triangulated category with a classical generator $C$ and $F$ an exact endofunctor of $\mathcal K$. Write $\mathcal T_n=\thick(F^n C)$ for $n\ge0$.

\subsection{Criteria for stabilization}\label{abstract:local}

In a Hom-finite category, we can prove stabilization by counting the indecomposable summands of $F^nC$ up to shift and isomorphism, provided a single finite list suffices for all large $n$.

\Needspace{4\baselineskip}
\begin{Lem}\label{abstract:finite-support}
Let $\mathcal U$ be an idempotent-complete Hom-finite triangulated category.
Fix $Q\in\mathcal U$, and denote by $d$ the number of isomorphism classes of
indecomposable summands of $Q$. Then the following hold.
\begin{enumerate}
\item If $\mathcal U=\add\{Q[r]:r\in\mathbb Z\}$, then $\mathcal U$ has at most $2^d$
thick subcategories, each of which is \mbox{finitely generated}.
\item Suppose that $P$ is a classical generator of $\mathcal U$ and $J:\mathcal U\to\mathcal U$
is exact. Set $\mathcal S_n=\thick_{\mathcal U}(J^nP)$ for $n\ge0$.
Fix an integer $b\ge0$. If $J^nP\in\add\{Q[r]:r\in\mathbb Z\}$ for every $n\ge b$,
then $\mathcal S_{b+d}=\mathcal S_{b+d+1}$.
\end{enumerate}
\end{Lem}
\begin{proof}
Write $\add(Q)=\add(Q_1\oplus\cdots\oplus Q_d)$ with the $Q_i$ indecomposable and pairwise
nonisomorphic. For a thick subcategory $\mathcal V$ of $\mathcal U$, put
$I(\mathcal V)=\{i:Q_i\in\mathcal V\}$.

Under the hypothesis of (1), closure under shifts and direct summands gives
\[
 \mathcal V=\add\{Q_i[r]:i\in I(\mathcal V),\ r\in\mathbb Z\}
 =\thick\!\left(\bigoplus_{i\in I(\mathcal V)}Q_i\right).
\]
Thus $I(\mathcal V)$ determines $\mathcal V$, proving (1).

For (2), let $n\ge b$. Every indecomposable
summand of $J^nP$ is a shift of some $Q_i$, so
$\mathcal S_n=\thick_{\mathcal U}(Q_i:i\in I(\mathcal S_n))$.
Each strict inclusion $\mathcal S_{n+1}\subsetneq\mathcal S_n$ therefore gives a
strict inclusion $I(\mathcal S_{n+1})\subsetneq I(\mathcal S_n)$.
These sets are contained in $\{1,\ldots,d\}$, so at most $d$ inclusions are strict.
Thus $\mathcal S_n=\mathcal S_{n+1}$ for some $b\le n\le b+d$.
Since $\mathcal S_{n+1}=\thick_{\mathcal U}(J(\mathcal S_n))$, equality persists
at all later indices, in particular at $b+d$.
\end{proof}

\begin{Koro}\label{prelim:artinian-dynkin}
Let $E$ be an algebra. In either of the following cases, $\operatorname{per}(E)$ has only finitely many thick subcategories, and each of them is finitely generated.
\begin{enumerate}
\item $\operatorname{per}(E)\simeq\Db{\mathcal H}$ for a representation-finite
hereditary abelian category $\mathcal H$.
\item $E\simeq CQ$, where $C$ is a commutative algebra and $Q$ is a
quiver of Dynkin type $A$, $D$ or $E$, with $CQ=C\otimes_k kQ$.
\end{enumerate}
\end{Koro}
\begin{proof}
For (1), let $H$ be the direct sum of one representative from each isomorphism
class of indecomposable objects of $\mathcal H$. Since $\mathcal H$ is hereditary, every bounded
complex is isomorphic in $\Db{\mathcal H}$ to a direct sum of shifts of its cohomology
objects. Thus $\Db{\mathcal H}=\add\{H[r]:r\in\mathbb Z\}$, and the claim follows
from Lemma~\ref{abstract:finite-support}\textup{(1)}.

For (2), both $\Spec(C)$ and the noncrossing-partition lattice of type $Q$ are finite,
so $\operatorname{per}(CQ)$ has only finitely many thick subcategories by \cite[Corollary~5.11]{AS}. Let $\mathcal V$ be a thick subcategory of $\operatorname{per}(CQ)$.
For each distinct thick subcategory generated by a single object of $\mathcal V$, choose one such generator $X_i$.
Every object of $\mathcal V$ belongs to some $\thick(X_i)$, so the direct sum of the finitely many $X_i$ generates $\mathcal V$.
\end{proof}

For a hereditary category of infinite representation type, the preceding finiteness argument need not apply. We study the chain of thick images directly.

An \emph{orthogonal decomposition} is a direct sum of triangulated subcategories with all Hom
groups between distinct factors zero in both directions and every degree. A nonzero
triangulated category is \emph{orthogonally indecomposable} if it admits no nontrivial orthogonal
decomposition.

In Subsection~\ref{hered:heart-proof} we prove the next theorem by comparing the left and right perpendiculars of $\mathcal T_n$ via the Euler pairing.

\begin{Theo}\label{hereditary:heart-stabilization}
Let $\mathcal H$ be an essentially small Ext-finite hereditary abelian category. Suppose
that \mbox{$\mathcal K=\Db{\mathcal H}$} has a classical generator $C$ and admits a
Serre functor $S$. Put
$V=K_0(\mathcal K)\otimes_{\mathbb Z}\mathbb R$ and $v(X)=[X]\otimes1$ for
$X\in\mathcal K$, and assume the following conditions.
\begin{enumerate}
\item The real vector space $V$ is finite-dimensional, and the Euler pairing of
$\mathcal K$ induces a nondegenerate bilinear form on $V$.
\item The class $v(X)$ is nonzero for every nonzero indecomposable object $X$ of $\mathcal H$.
\item For each nonzero finitely generated orthogonally indecomposable thick subcategory
$\mathcal U$ of $\mathcal K$, either $\mathcal U$ is left admissible in $\mathcal K$
or $\mathcal U\cap\mathcal H$ is a length category.
\end{enumerate}
Let $F:\mathcal K\to\mathcal K$ be an exact endofunctor, and set
$\mathcal T_n=\thick_{\mathcal K}(F^nC)$. Suppose that $F$ satisfies $(\mathrm M_a)$ for some integer $a\ge1$. Then
$\mathcal T_a=\mathcal T_{a+1}$, and this thick subcategory is both left and right
admissible in $\mathcal K$. If $F$ has a right adjoint on $\mathcal K$, condition \textup{(3)} may be omitted.
\end{Theo}

\Needspace{4\baselineskip}
For piecewise hereditary algebras, $F$ has a right adjoint, so we can omit condition \textup{(3)} of Theorem~\ref{hereditary:heart-stabilization}.

\begin{Koro}\label{hereditary:stabilization}
Let $R$ be a piecewise hereditary algebra over $k$, $C$ a classical generator of $\mathcal K=\Db{R}$, and $F:\mathcal K\to\mathcal K$ an exact endofunctor. If $F$ satisfies
$(\mathrm M_a)$ for some integer $a\ge1$, then $\mathcal T_a=\mathcal T_{a+1}$,
and this subcategory is both left and right admissible in $\mathcal K$.
The same assertion holds for an exact endofunctor of $\mathcal K^{\rm op}$
satisfying $(\mathrm M_a)$ in that category.
\end{Koro}
\begin{proof}
To apply Theorem~\ref{hereditary:heart-stabilization}, we verify its two
numerical hypotheses and show that $F$ has a right adjoint.
Since $R$ has finite global dimension, $\mathcal K=\operatorname{per}(R)$
has a Serre functor. The classes of the simple left $R$-modules $S_1,\ldots,S_t$
form a basis of $K_0(\mathcal K)$. If $P_j$ is the projective cover of $S_j$,
then $\chi(P_j,S_i)=\delta_{ij}\dim_k\End_R(S_i)$. Thus the Euler pairing
is nondegenerate on $K_0(\mathcal K)\otimes_{\mathbb Z}\mathbb R$.

Choose an equivalence $\Db{R}\simeq\Db{\mathcal H'}$ with $\mathcal H'$ Ext-finite and hereditary.
For each connected factor $R_i$ of $R$, the image $\mathcal U_i$ of $\Db{R_i}$ is a thick
subcategory of $\Db{\mathcal H'}$. By \cite[Proposition~4.4.17]{Krause},
$\mathcal U_i\simeq\Db{\mathcal U_i\cap\mathcal H'}$, where $\mathcal U_i\cap\mathcal H'$
is again Ext-finite and hereditary. Thus each $R_i$ is piecewise hereditary.
By \cite[p.~1144, before Theorem~4.3]{AKLY}, we may choose an equivalence
$\Db{R_i}\simeq\Db{\mathcal H_i}$ in which $\mathcal H_i$ is the category of finite-dimensional left $B_i$-modules for a hereditary algebra $B_i$ or the category of coherent sheaves on an exceptional curve.
Thus $\mathcal H=\prod_i\mathcal H_i$ is a hereditary heart for $\mathcal K$.
Every nonzero indecomposable $X\in\mathcal H$ lies in a single factor $\mathcal H_i$. To show that $v(X)\ne0$, it suffices to find an additive function on $\mathcal H_i$ that is positive on $X$. Via projection onto $\mathcal H_i$ and the identification $K_0(\mathcal H)\simeq K_0(\mathcal K)$, such a function induces a linear functional on $V$.

For left $B_i$-modules we take the $k$-dimension. For coherent sheaves on an exceptional curve, both rank and degree are additive. A sheaf of infinite length has positive rank, and a nonzero sheaf of finite length has positive degree (see~\cite[Section~4, pp.~1047--1048]{KussinLaking}). This proves condition~\textup{(2)} of Theorem~\ref{hereditary:heart-stabilization}.

It remains to construct a right adjoint to $F$. The radical filtration in Subsection~\ref{prelim:notation} gives a strong generator of $\mathcal K=\Db{R}$. Moreover, $\mathcal K$ is proper and idempotent-complete.
For each $Y\in\mathcal K$, the cohomological functor $\Hom_{\mathcal K}(F(-),Y)$ is of finite type since $\mathcal K$ is proper and $F$ is exact. It is therefore representable by the theorem of Bondal and Van den Bergh \cite[Theorem~1.3]{BVB}.
The representing objects define the required right adjoint, so Theorem~\ref{hereditary:heart-stabilization} applies.

Finally, $k$-duality identifies $\mathcal K^{\rm op}$ with $\Db{R^{\rm op}}$.
Since $\mathcal K\simeq\Db{\mathcal H}$, taking opposites gives
$\Db{R^{\rm op}}\simeq\Db{\mathcal H^{\rm op}}$, so $R^{\rm op}$ is piecewise
hereditary. Transporting the endofunctor of $\mathcal K^{\rm op}$ along the duality equivalence preserves $(\mathrm M_a)$, so the assertion follows from the case just proved.\qedhere
\end{proof}

We next use silting completion to test stabilization.
An object $P$ of a triangulated category $\mathcal U$ is \emph{presilting} if
$\Hom_{\mathcal U}(P,P[r])=0$ for $r>0$. It is \emph{silting} if, in addition,
$\thick(P)=\mathcal U$, and \emph{partial silting} if it is a direct summand of a
silting object. In a Krull--Schmidt category, an object is \emph{basic} if its
indecomposable summands are pairwise nonisomorphic.

\begin{Lem}\label{abstract:silting-completion}
Let $\mathcal U$ be an essentially small Hom-finite idempotent-complete triangulated
category with a silting object $P$, and let $J:\mathcal U\to\mathcal U$ be a fully
faithful exact functor. If $JP$ is partial silting in $\mathcal U$, then $J$ is an
autoequivalence.
\end{Lem}
\begin{proof}
Replacing $P$ by its basic representative preserves the partial silting property of $JP$, so we may assume that $P$ is basic. Since $J$ is fully faithful, it preserves indecomposability and reflects isomorphisms. Hence $JP$ is basic and has as many indecomposable summands as $P$.
Choose $Q$ such that $JP\oplus Q$ is basic silting. By \cite[Corollary~2.28]{AI},
it has the same number of indecomposable summands as $P$. Hence $Q=0$ and $JP$ is
silting. The essential image of $J$ is thick by full faithfulness and idempotent
completeness. It equals $\mathcal U$ since $JP$ generates.
\end{proof}

We now use two-term objects to check the partial silting condition in Lemma~\ref{abstract:silting-completion}.
For full subcategories $\mathcal A,\mathcal B$ of a triangulated category, write
$\mathcal A*\mathcal B$ for the objects occurring as middle terms of triangles
$U\to X\to V\to U[1]$ with $U\in\mathcal A$ and $V\in\mathcal B$. An object
is \emph{two-term} relative to $P$ if it belongs to $\add(P)*\add(P[1])$,
equivalently if it is the cone of a morphism between objects in $\add(P)$.

\begin{Lem}\label{abstract:two-term}
Let $\mathcal U$ be an essentially small idempotent-complete Hom-finite triangulated
category with a classical generator $P$, and let $J:\mathcal U\to\mathcal U$ be an exact
endofunctor. Write $\mathcal S_i=\thick_{\mathcal U}(J^iP)$ for $i\ge0$. Fix $n\ge0$ and put $Q=J^nP$. Suppose that $Q$ is presilting and that
$J|_{\mathcal S_n}:\mathcal S_n\to\mathcal S_n$ is fully faithful. Assume also
that $JQ\in\add(Q[s])*\add(Q[s+1])$ for some $s\in\mathbb Z$. Then $\mathcal S_n=\mathcal S_{n+1}$.

In particular, suppose that $J$ satisfies $(\mathrm M_a)$ in $\mathcal U$. If
$JP\in\add(P[s])*\add(P[s+1])$ for a fixed $s\in\mathbb Z$ and $J^nP$ is presilting for
some $n\ge a$, then $\mathcal S_a=\mathcal S_{a+1}$.
\end{Lem}
\begin{proof}
If $Q=0$, both subcategories are zero. Otherwise $Q$ is silting in
$\mathcal S_n$, and full faithfulness makes $JQ$ presilting there.
By hypothesis, $JQ$ is two-term with respect to the basic silting object
generating $\add(Q[s])$. By the completion lemma of Iyama--J\o rgensen--Yang
\cite[Lemma~4.2]{IJY}, $JQ$ is a summand of a silting object in $\mathcal S_n$.
Lemma~\ref{abstract:silting-completion},
applied to $J|_{\mathcal S_n}$ and $Q$, now shows that this restriction is
an autoequivalence. Its image is generated by $JQ$, so
$\mathcal S_{n+1}=\mathcal S_n$.

For the final assertion, choose $n\ge a$ such that $J^nP$ is presilting. By the mixed
condition and Lemma~\ref{abstract:equivalences}\textup{(1)}, $J$ is fully faithful on $\mathcal S_n$.
Applying $J^n$ to the triangle expressing $JP$ as a two-term object relative to $P[s]$ gives
$J^{n+1}P\in\add(J^nP[s])*\add(J^nP[s+1])$. Thus the first part applies to $Q=J^nP$
and gives $\mathcal S_n=\mathcal S_{n+1}$. Since $n\ge a$, Lemma~\ref{abstract:equivalences}\textup{(2)}
then gives $\mathcal S_a=\mathcal S_{a+1}$.
\end{proof}

For the trivial extension $A$, take $\mathcal K=\operatorname{per}(R)$, $F=M\otimesL_R\mathord{-}$ and $d=\id_A(A)$.
Lemma~\ref{abstract:two-term} gives a finite test on one derived tensor power.

\Needspace{6\baselineskip}
\begin{Koro}\label{extension:finite-hom}
Under the hypotheses of Theorem~\ref{intro:completion}, let $X=F^{d+1}R$. If $\pd_R(M)\le1$ and
\[
 \Hom_{\mathcal K}(X,X[r])=0
 \qquad\text{for all integers }1\le r\le d/2,
\]
then $A$ is Iwanaga--Gorenstein.
\end{Koro}
\begin{proof}
Write $X_j=F^jR$ for $j\ge0$. For $r>d/2$ we will deduce vanishing at $X$ from vanishing at an earlier~iterate~$X_j$.

Fix $j\ge0$. For $Y\in\mathcal K$ and $s\in\mathbb Z$, consider the map
\[
 \phi_Y^s\colon\Hom_{\mathcal K}(X_j,Y[s])\longrightarrow
 \Hom_{\mathcal K}(X_{j+1},FY[s])
\]
induced by $F$. The adjunction $F\dashv G$ identifies $\phi_R^s$ with $H^s(G^j\lambda)$ as in the proof of Proposition~\ref{extension:one-sided}\textup{(2)}. The proof of Proposition~\ref{extension:one-sided}\textup{(1)} gives
$H^s(G^j C_\lambda)=0$ for $s\ge d-j$. The long exact cohomology sequence therefore shows that
$\phi_R^s$ is surjective for $s\ge d-j$ and an isomorphism for $s>d-j$.

The targets $Y$ satisfying both conditions are closed under nonnegative shifts, finite direct sums, direct summands and extensions.
For extensions, compare the long exact Hom sequences for a triangle \mbox{$U\to Y\to V\to U[1]$}.
For $s\ge d-j$, surjectivity of $\phi_U^s$ and $\phi_V^s$ and injectivity of $\phi_U^{s+1}$ give surjectivity of $\phi_Y^s$.
For $s>d-j$, surjectivity of $\phi_V^{s-1}$ and injectivity of $\phi_U^s$ and $\phi_V^s$ give injectivity of $\phi_Y^s$.

A projective resolution of the left $R$-module $M$ gives $FR\simeq M\in\add(R)*\add(R[1])$.
Applying $F^j$ gives $X_{j+1}\in\add(X_j)*\add(X_j[1])$.
It follows by induction that $X_j$ is obtained from the shifts $R[i]$ with $0\le i\le j$ by finite direct sums, direct summands and extensions.
Thus $\phi_{X_j}^s$ is surjective for $s\ge d-j$. Moreover, $\Hom_{\mathcal K}(X_j,X_j[r])=0$ for $r>j$,
since $\Hom_{\mathcal K}(R[i],R[h+r])=0$ for $0\le i,h\le j$ and $r>j$.

Fix an integer $r>d/2$ and set $j=\max\{0,d-r\}$. Then $r>j$, so $\Hom_{\mathcal K}(X_j,X_j[r])=0$.
For every $\ell\ge j$, we have $r\ge d-\ell$, so $F$ induces a surjection
\[
 \Hom_{\mathcal K}(X_\ell,X_\ell[r])\longrightarrow
 \Hom_{\mathcal K}(X_{\ell+1},X_{\ell+1}[r]).
\]
Iterating up to $X_{d+1}=X$ gives $\Hom_{\mathcal K}(X,X[r])=0$. Together with the hypothesis, this proves that \mbox{$X$ is presilting}.

By Proposition~\ref{extension:one-sided}\textup{(2)}, $F$ satisfies $(\mathrm M_{d+1})$.
Lemma~\ref{abstract:two-term} with $J=F$, $P=R$, $s=0$ and $n=d+1$ gives $\mathcal T_{d+1}=\mathcal T_{d+2}$.
Thus $A$ is Iwanaga--Gorenstein by Theorem~\ref{intro:completion}.
\end{proof}

Consider Question~\ref{intro:question-ig}\textup{(1)}, where $R$ has self-injective dimension one on both sides.
In a counterexample with $d=\id_A(A)<\infty$, the left $R$-module $M$ would be nonprojective by Theorem~\ref{intro:preservation}\textup{(1)} and perfect by Proposition~\ref{extension:one-sided}\textup{(3)}.
Hence $0<p=\pd_R(M)<\infty$. A minimal projective resolution gives $\Ext_R^p(M,R)\ne0$, so $\id_R(R)=1$ forces $p=1$.
Thus for $X=F^{d+1}R$, Corollary~\ref{extension:finite-hom} forces $\Hom_{\mathcal K}(X,X[r])\ne0$ for some integer $1\le r\le d/2$.

\subsection{Subcategories, factorizations and quotient layers}\label{abstract:assembly}

We return to an exact endofunctor $F$ of $\mathcal K$ with $\mathcal T_n=\thick(F^nC)$ for a classical generator $C$.
We first reduce stabilization to a family of subcategories preserved by a common power of $F$.
Their thick closure need only contain one iterate $F^bC$, since it then contains $\mathcal T_n$ for all $n\ge b$.

\begin{Prop}\label{abstract:unified}
Assume $(\mathrm M_a)$. Let $\mathcal U_1,\ldots,\mathcal U_t$ be thick subcategories of $\mathcal K$,
and choose a classical generator $P_i$ of each $\mathcal U_i$. Put
$\mathcal D=\thick(\mathcal U_1,\ldots,\mathcal U_t)$. Suppose that there are
integers $b\ge0$ and $q\ge1$ such that $F^bC\in\mathcal D$ and
$F^q(\mathcal U_i)\subseteq\mathcal U_i$ for every $i$. Let
$J_i=F^q|_{\mathcal U_i}:\mathcal U_i\to\mathcal U_i$. If every sequence
$(\thick_{\mathcal U_i}(J_i^nP_i))_{n\ge0}$ stabilizes, then
$\mathcal T_a=\mathcal T_{a+1}$.
\end{Prop}
\begin{proof}
For $n\ge0$, the subcategory $\mathcal S_n=\thick(F^{qn}\mathcal D)$ is generated by the objects $F^{qn}P_i=J_i^nP_i$.
Since there are only finitely many $i$, we can choose a common index $N$ such that $\thick_{\mathcal U_i}(J_i^nP_i)$ is constant for all $n\ge N$ and all $i$.
Hence $\mathcal S_n=\mathcal S_N$ for all $n\ge N$. Applying $F^{qn}$ to $\mathcal T_b\subseteq\mathcal D\subseteq\mathcal K$ and taking thick closures gives
$\mathcal T_{qn+b}\subseteq\mathcal S_n\subseteq\mathcal T_{qn}$.
For every $m\ge qN+b$, the first inclusion at $N$ gives $\mathcal T_m\subseteq\mathcal S_N$.
Choose $n\ge N$ with $qn\ge m$. The second inclusion then gives
$\mathcal S_N=\mathcal S_n\subseteq\mathcal T_{qn}\subseteq\mathcal T_m$. Thus the chain stabilizes,
and Lemma~\ref{abstract:equivalences}\textup{(2)} gives $\mathcal T_a=\mathcal T_{a+1}$.
\end{proof}

In the second reduction we do not need the mixed Hom condition.

\begin{Prop}\label{abstract:factorization}
Let $\mathcal K$ be a thick subcategory of a triangulated category $\mathcal A$ and $C$ a classical generator of $\mathcal K$.
Let $F:\mathcal K\to\mathcal K$ be an exact endofunctor.
Suppose that a triangulated category $\mathcal E$ satisfies \textup{(FDCC)} and that there are exact functors
$H:\mathcal K\to\mathcal E$ and $I:\mathcal E\to\mathcal A$ with $F^b\simeq IH$ as functors into $\mathcal A$ for some $b\ge1$.
Then the chain $\mathcal T_n=\thick_{\mathcal K}(F^nC)$ stabilizes.
\end{Prop}
\begin{proof}
By exactness of $H$, the subcategories
$\mathcal S_n=\thick_{\mathcal E}(H(\mathcal T_n))=\thick_{\mathcal E}(HF^nC)$
form a descending chain. Each has one generator, so the chain stabilizes by \textup{(FDCC)}.
Since $I$ is exact and $\mathcal K$ is thick in $\mathcal A$, we have
$\thick_{\mathcal A}(I(\mathcal S_n))=\thick_{\mathcal A}(IHF^nC)=\mathcal T_{n+b}$.
Thus $(\mathcal T_n)$ stabilizes.
\end{proof}

Suppose that the thick images stabilize on an $F$-invariant thick subcategory. The following
proposition reduces stabilization in $\mathcal K$ to the same question in the quotient.
It also shows that $(\mathrm M_a)$ passes to the quotient with the same index $a$.

\Needspace{4\baselineskip}
\begin{Prop}\label{abstract:gluing}
Let $\mathcal E\subseteq\mathcal K$ be an $F$-invariant thick subcategory. Put
$\overline{\mathcal K}=(\mathcal K/\mathcal E)^\natural$ and let
$p:\mathcal K\to\overline{\mathcal K}$ be the quotient followed by idempotent
completion. The functor $F$ induces an endofunctor
$\overline F:\overline{\mathcal K}\to\overline{\mathcal K}$ with
$\overline Fp\simeq pF$. For $n\ge0$, put
$\mathcal E_n=\thick_{\mathcal K}(F^n(\mathcal E))$. Suppose that this sequence
is eventually constant. Then the following hold.
\begin{enumerate}
\item The chain $(\mathcal T_n)$ stabilizes if and only if the chain of thick images
$\overline{\mathcal T}_n=\thick_{\overline{\mathcal K}}(\overline F^{\,n}pC)$ stabilizes.
\item If $F$ satisfies $(\mathrm M_a)$, then $\overline F$ satisfies
$(\mathrm M_a)$ with generator $pC$. In this case, eventual constancy of
$\overline{\mathcal T}_n$ implies $\mathcal T_a=\mathcal T_{a+1}$.
\end{enumerate}
\end{Prop}
\begin{proof}
Choose $m\ge0$ such that $\mathcal E_j=\mathcal E_m$ for all $j\ge m$, and set $\mathcal S=\mathcal E_m$.
For every $r\ge0$, we have $\mathcal S=\mathcal E_{m+r}=\thick(F^{m+r}\mathcal E)\subseteq\mathcal T_r$.

For (1), stabilization passes to the quotient because
$\overline{\mathcal T}_n=\thick(p(\mathcal T_n))$. Conversely, suppose that $\overline{\mathcal T}_n=\overline{\mathcal T}_{n+1}$ for some $n\ge0$. To prove that $\mathcal T_{n+m}=\mathcal T_{n+m+1}$, it suffices to show that $F^{n+m}C$ becomes zero modulo $\mathcal T_{n+m+1}$. Let
$u:\mathcal K\to(\mathcal K/\mathcal T_{n+m+1})^\natural$ denote the quotient followed
by idempotent completion. Since $F^m(\mathcal E)\subseteq\mathcal S\subseteq\mathcal T_{n+m+1}$,
$uF^m$ kills $\mathcal E$ and factors through $p$ by idempotent completeness of its target. The induced functor
$\overline{\mathcal K}\to(\mathcal K/\mathcal T_{n+m+1})^\natural$
annihilates $pF^{n+1}C$, hence also $pF^nC$, because these objects generate the
same thick subcategory. Thus $uF^{n+m}C=0$. The kernel of $u$ is the thick
subcategory $\mathcal T_{n+m+1}$, giving $\mathcal T_{n+m}=\mathcal T_{n+m+1}$.
This equality persists under further applications of $F$ and thick closure.

For (2), we take the quotient in two stages. On $\mathcal S$ the functor $F$ acts by an equivalence, whereas after quotienting by $\mathcal S$ a power of the induced functor kills the image of $\mathcal E$.
Since $\mathcal S\subseteq\mathcal T_a$, condition $(\mathrm M_a)$ implies that $F$ is fully faithful on $\mathcal S$. Its image is thick because $\mathcal S$ is
idempotent-complete, and its thick closure is $\mathcal E_{m+1}=\mathcal S$.
Thus $F$ restricts to an autoequivalence of $\mathcal S$. Write
$q_1:\mathcal K\to\mathcal K_1=(\mathcal K/\mathcal S)^\natural$ for the quotient
followed by idempotent completion, and $F_1:\mathcal K_1\to\mathcal K_1$ for the
induced functor.

To check $(\mathrm M_a)$ for $F_1$, fix $X\in\mathcal T_a$ and $Y\in\mathcal K$.
An element of $\Hom_{\mathcal K_1}(q_1X,q_1Y[r])$ is represented by a roof
$X\xleftarrow{s}Z\to Y[r]$ with $\Cone(s)\in\mathcal S$. The triangle for $s$
places $Z$ in $\mathcal T_a$. Likewise, every denominator ending at $FX$ has
source in $\mathcal T_{a+1}$, since $\mathcal S\subseteq\mathcal T_{a+1}$.
By Lemma~\ref{abstract:equivalences}\textup{(1)}, $F:\mathcal T_a\to\mathcal T_{a+1}$
is an equivalence carrying $\mathcal S$ onto itself. It therefore identifies
the denominators ending at $X$ with those ending at $FX$, up to isomorphism,
and also identifies their common refinements. For each such $Z$, the mixed
condition identifies $\Hom_{\mathcal K}(Z,Y[r])$ with $\Hom_{\mathcal K}(FZ,FY[r])$, naturally in $Z$.
Thus the correspondence between roofs respects and reflects equality after a common refinement, giving the mixed Hom isomorphism in the quotient.
In particular, taking $X=F^aC$ and $Y=C$ verifies $(\mathrm M_a)$ for $F_1$ by Remark~\ref{prelim:generator-test}, since $q_1C$ generates~$\mathcal K_1$.

For the second stage, put $\mathcal E'=\thick_{\mathcal K_1}(q_1(\mathcal E))$.
We claim that $\mathcal T_a^{(1)}=\thick_{\mathcal K_1}(F_1^a q_1C)$ is left orthogonal to $\mathcal E'$.
Since $F^m(\mathcal E)\subseteq\mathcal S$, we have $F_1^m(\mathcal E')=0$.
For $X\in\mathcal T_a^{(1)}$, $Y\in\mathcal E'$ and $r\in\mathbb Z$, iteration of the mixed condition gives
$\Hom_{\mathcal K_1}(X,Y[r])\simeq
\Hom_{\mathcal K_1}(F_1^mX,F_1^mY[r])=0$.
Hence $\mathcal T_a^{(1)}\subseteq{}^\perp\mathcal E'$. By
\cite[Lemma~3.2.4]{Krause}, the quotient by $\mathcal E'$ preserves all Hom groups
with source in $\mathcal T_a^{(1)}$. Since $F_1(\mathcal T_a^{(1)})\subseteq\mathcal T_a^{(1)}$, this applies to both Hom groups in the mixed condition.
The quotient embeds fully faithfully into its idempotent completion, which is generated by the image of $q_1C$. Taking $X=F_1^aq_1C$ and $Y=q_1C$ therefore verifies $(\mathrm M_a)$ in the completion by Remark~\ref{prelim:generator-test}.

By transitivity of Verdier quotients
\cite[Proposition~3.2.6]{Krause} and the universal property of idempotent completion,
$(\mathcal K_1/\mathcal E')^\natural$ is equivalent to $\overline{\mathcal K}$. Indeed, both are universal
for exact functors out of $\mathcal K$ that annihilate $\mathcal E$ and take values
in an \mbox{idempotent-complete} triangulated category. The equivalence intertwines the two functors induced by $F$, so $\overline F$ satisfies $(\mathrm M_a)$. If the thick images of
$\overline F$ stabilize, then (1) gives stabilization for $F$, and
Lemma~\ref{abstract:equivalences}\textup{(2)} gives $\mathcal T_a=\mathcal T_{a+1}$.
\end{proof}

We apply Proposition~\ref{abstract:gluing} successively along a finite filtration.
The criterion for stabilization may vary from one layer to the next.

\Needspace{4\baselineskip}
\begin{Koro}\label{abstract:flag-criteria}
Let $0=\mathcal K_0\subseteq\cdots\subseteq\mathcal K_t=\mathcal K$ be a filtration by finitely generated thick subcategories.
Suppose that $J=F^q$ preserves every $\mathcal K_i$ for some fixed $q\ge1$.
For $1\le i\le t$, put $\mathcal D_i=(\mathcal K_i/\mathcal K_{i-1})^\natural$.
Let $J_i$ be the endofunctor induced by $J$ on $\mathcal D_i$ and choose a classical generator $P_i$ of $\mathcal D_i$.
Then the following hold.
\begin{enumerate}
\item If $\thick_{\mathcal D_i}(J_i^nP_i)$ is eventually constant in $n$ for every $i$, then $(\mathcal T_n)$ stabilizes.
If, in addition, $F$ satisfies $(\mathrm M_a)$, then $\mathcal T_a=\mathcal T_{a+1}$.
\item Suppose that $F$ satisfies $(\mathrm M_a)$. Then $\mathcal T_a=\mathcal T_{a+1}$ if each triple $(\mathcal D_i,J_i,P_i)$ satisfies at least one of the following conditions.
In \textup{(P)} and \textup{(T)}, assume also that $\mathcal D_i$ is Hom-finite.
\begin{enumerate}
\item[\textup{(H)}] $\mathcal D_i\simeq\Db{B_i}$ for a piecewise hereditary $k$-algebra $B_i$.
\item[\textup{(P)}] $J_i(P_i)\in\add\{P_i[r]:r\in\mathbb Z\}$.
\item[\textup{(T)}] There is an integer $s_i$ such that
$J_i(P_i)\in\add(P_i[s_i])*\add(P_i[s_i+1])$ and $J_i^n(P_i)$ is presilting for
\mbox{arbitrarily large $n$}.
\item[\textup{(D)}] $\mathcal D_i$ satisfies condition \textup{(FDCC)}.
\end{enumerate}
\end{enumerate}
\end{Koro}
\begin{proof}
In both cases we prove by induction on $i$ that the thick images of $J|_{\mathcal K_i}$ stabilize.
This holds for $\mathcal K_0=0$. Suppose it holds for $\mathcal K_{i-1}$.
By Proposition~\ref{abstract:gluing}\textup{(1)}, it suffices to prove stabilization on $\mathcal D_i$.
Indeed, the image of a classical generator of $\mathcal K_i$ generates $\mathcal D_i$, and the thick images are independent of the choice of generator.
In \textup{(1)}, stabilization on $\mathcal D_i$ holds by hypothesis.

In \textup{(2)}, choose $b\ge1$ with $qb\ge a$. The $b$-th thick image of $J|_{\mathcal K_i}$ lies in $\mathcal T_{qb}\subseteq\mathcal T_a$.
Iterating the mixed Hom isomorphisms $q$ times gives $(\mathrm M_b)$ for this restriction.
By the induction hypothesis and Proposition~\ref{abstract:gluing}\textup{(2)}, $J_i$ also satisfies $(\mathrm M_b)$.
In case \textup{(H)}, stabilization follows from Corollary~\ref{hereditary:stabilization}.
In~case~\textup{(P)}, \mbox{$J_i^nP_i\in\add\{P_i[r]:r\in\mathbb Z\}$} for all $n\ge0$, so Lemma~\ref{abstract:finite-support}\textup{(2)} applies.
In case \textup{(T)}, choose $n\ge b$ with $J_i^nP_i$ presilting and use Lemma~\ref{abstract:two-term}.
In case \textup{(D)}, each thick image is finitely generated, so \textup{(FDCC)} applies.
This completes the induction.

At $i=t$ we obtain stabilization of $(\mathcal T_{qn})$. Since $(\mathcal T_n)$ is descending, it also stabilizes.
Under $(\mathrm M_a)$, Lemma~\ref{abstract:equivalences}\textup{(2)} gives $\mathcal T_a=\mathcal T_{a+1}$.
\end{proof}

\Needspace{4\baselineskip}
We finish with an admissibility criterion for filtrations.

\begin{Lem}\label{abstract:strong-flag}
Suppose that $\mathcal K$ is proper and has a finite filtration
$0=\mathcal K_0\subseteq\cdots\subseteq\mathcal K_t=\mathcal K$ of thick
subcategories. If every $(\mathcal K_i/\mathcal K_{i-1})^\natural$ has a strong
generator, then each $\mathcal K_i$ has a strong generator and is admissible in
$\mathcal K$.
\end{Lem}
\begin{proof}
Let $\mathcal U$ be a strongly generated thick subcategory of $\mathcal K$. To construct the two adjoints to its inclusion, we use representability on $\mathcal U$ and $\mathcal U^{\rm op}$. Both categories are proper and idempotent-complete. For $X\in\mathcal K$ and every $U\in\mathcal U$, properness gives
$\sum_{r\in\mathbb Z}\dim_k\Hom_{\mathcal K}(U[r],X)<\infty$.
By \cite[Theorem~1.3]{BVB}, the cohomological functor $\Hom_{\mathcal K}(-,X)|_{\mathcal U}$ is therefore represented by an object of $\mathcal U$. The same theorem applied to $\mathcal U^{\rm op}$ shows that $\Hom_{\mathcal K}(X,-)|_{\mathcal U}$ is also representable. These representing objects, with
functoriality supplied by Yoneda, give the two adjoints to the inclusion of $\mathcal U$.

We now proceed by induction, starting with $\mathcal K_0=0$. Suppose that
$\mathcal K_{i-1}$ is strongly generated and admissible in $\mathcal K$. Its right
projection gives, for every $X\in\mathcal K_i$, a triangle
$U_X\to X\to V_X\to U_X[1]$ with $U_X\in\mathcal K_{i-1}$ and
$V_X\in\mathcal V_i:=\mathcal K_i\cap\mathcal K_{i-1}^\perp$.
By \mbox{\cite[Proposition~3.2.8]{Krause}}, we have $\mathcal K_i/\mathcal K_{i-1}\simeq\mathcal V_i$. Since $\mathcal V_i$ is thick in the idempotent-complete category $\mathcal K$, it is already idempotent-complete and hence has a strong generator by hypothesis. The direct sum of strong generators of $\mathcal K_{i-1}$ and $\mathcal V_i$ strongly generates $\mathcal K_i$. Indeed, if the respective bounds on the numbers of successive extensions are $m$ and $n$, the projection triangle gives the bound $m+n+1$ for the direct sum. The representability argument now gives both adjoints to the inclusion of $\mathcal K_i$, completing the induction.
\end{proof}

\subsection{Invariant filtrations of the perfect category}\label{applications:flags}

We return to $A=R\ltimes M$ and $\mathcal K=\operatorname{per}(R)$, with $F=M\otimesL_R\mathord{-}$ and its right adjoint $G=\rHom_R(M,-)$ on $\D{R}$.
We test stabilization on successive quotients to pass from finite left to finite right self-injective dimension. For the converse, we use right admissibility to construct a filtration over $R^{\rm op}$.

\Needspace{4\baselineskip}
\begin{Theo}\label{layers:filtration}
\setlength{\abovedisplayskip}{6pt plus 2pt minus 2pt}
\setlength{\belowdisplayskip}{6pt plus 2pt minus 2pt}
Suppose that $R$ is Iwanaga--Gorenstein and that $\mathcal K$ has a finite filtration by finitely generated thick subcategories
\[
0=\mathcal K_0\subseteq\mathcal K_1\subseteq\cdots\subseteq\mathcal K_t=\mathcal K.
\]
Suppose that there is an integer $q\ge1$ such that $F^q(\mathcal K_i)\subseteq\mathcal K_i$ for all $1\le i<t$. Let $\mathcal D_i$ be the idempotent completion of
$\mathcal K_i/\mathcal K_{i-1}$ for $1\le i\le t$. Suppose that each
$\mathcal D_i$ satisfies at least one of the following conditions.
\begin{enumerate}
\item[\textup{(H)}] $\mathcal D_i\simeq\Db{B_i}$ for a piecewise hereditary $k$-algebra $B_i$.
\item[\textup{(D)}] $\mathcal D_i$ satisfies condition \textup{(FDCC)}.
\end{enumerate}
Then the following hold.
\begin{enumerate}
\item If $A$ has finite left self-injective dimension, then $A$ is Iwanaga--Gorenstein.
\item If each intermediate term $\mathcal K_i$ is right admissible in $\mathcal K$,
then $A$ satisfies Gorenstein symmetry.
\end{enumerate}
In particular, the conclusion of \textup{(2)} holds if every layer satisfies \textup{(H)}.
\end{Theo}

\begin{proof}
For \textup{(1)}, assume $\id_A(A)<\infty$. By Theorem~\ref{intro:completion}, it suffices to prove stabilization. Proposition~\ref{extension:one-sided} shows that $F$ preserves $\mathcal K$ and satisfies $(\mathrm M_a)$ for some $a\ge1$.
Each layer of the $F^q$-invariant filtration satisfies \textup{(H)} or \textup{(D)}. Hence Corollary~\ref{abstract:flag-criteria}\textup{(2)} gives $\mathcal T_a=\mathcal T_{a+1}$.

For \textup{(2)}, assume that each intermediate term is right admissible. In view of \textup{(1)}, it remains to treat the case $\id_{A^{\rm op}}(A)<\infty$.
Write $F_{\rm op}=M^{\rm op}\otimesL_{R^{\rm op}}\mathord{-}$ on $\D{R^{\rm op}}$.
To use \textup{(1)} for $A^{\rm op}$, we construct an $F_{\rm op}^{\,q}$-invariant filtration of $\operatorname{per}(R^{\rm op})$ whose layers satisfy \textup{(H)} or \textup{(D)}.

Proposition~\ref{extension:one-sided}\textup{(3)} applied to $A^{\rm op}$ shows that $M_R$ is perfect, so $F_{\rm op}$ preserves $\operatorname{per}(R^{\rm op})$. Since $R$ is Iwanaga--Gorenstein, $D$ gives a duality
between the two perfect categories. For $X\in\mathcal K$, derived tensor--Hom duality gives
$G(X)\simeq D(F_{\rm op}(DX))$ in $\D{R}$. Here $DX$ and
$F_{\rm op}(DX)$ are perfect over $R^{\rm op}$, so $G(X)$ is perfect over $R$.

To obtain terms preserved by $G^q$, we use the right perpendiculars of the original filtration.
For \mbox{$1\le i<t$}, $X\in\mathcal K_i^\perp$, $Y\in\mathcal K_i$ and $r\in\mathbb Z$,
adjunction gives $\Hom_{\D{R}}(Y,G^qX[r])\simeq\Hom_{\D{R}}(F^qY,X[r])=\nobreak 0$.
Thus \mbox{$G^q(\mathcal K_i^\perp)\subseteq\mathcal K_i^\perp$}. The same inclusion at $i=0,t$
follows from $G(\mathcal K)\subseteq\mathcal K$ and $\mathcal K_t^\perp=0$. Since each
$\mathcal K_i$ is right admissible, $\mathcal K_i^\perp$ is left admissible. Under the
contravariant equivalence $D$, these left adjoints become right adjoints. It follows that
$F_{\rm op}^{\,q}$ preserves the right admissible filtration
\[
 \mathcal L_i=D(\mathcal K_{t-i}^\perp)
 \quad(0\le i\le t)
 \qquad\text{in }\operatorname{per}(R^{\rm op}).
\]
Each term is finitely generated because the right adjoint to its inclusion sends a classical generator of the ambient category to a classical generator of that term.

We compare the layers in reverse order. Fix $1\le i\le t$ and set $j=t-i+1$. Under $D$, the inclusion $\mathcal L_{i-1}\subseteq\mathcal L_i$ corresponds to $\mathcal K_j^\perp\subseteq\mathcal K_{j-1}^\perp$.
To compare $\mathcal K_{j-1}^\perp/\mathcal K_j^\perp$ with $\mathcal K_j/\mathcal K_{j-1}$, put
$\mathcal C_j=\mathcal K_j\cap\mathcal K_{j-1}^\perp$. Let $r_j:\mathcal K\to\mathcal K_j$
be the right adjoint to the inclusion. For $X\in\mathcal K_{j-1}^\perp$,
adjunction gives $r_jX\in\mathcal C_j$. The cone of the counit $r_jX\to X$
belongs to $\mathcal K_j^\perp$. The quotient therefore inverts the counit, and $r_j$ vanishes on $\mathcal K_j^\perp$. Hence $r_j$ induces an equivalence
$\mathcal K_{j-1}^\perp/\mathcal K_j^\perp\simeq\mathcal C_j$
whose inverse is the inclusion followed by the quotient.
Since $\mathcal K_{j-1}$ is right admissible in $\mathcal K_j$,
the quotient $\mathcal K_j/\mathcal K_{j-1}$ is also equivalent to
$\mathcal C_j$. Both quotients are idempotent-complete because $\mathcal C_j$ is
thick in $\mathcal K$. Thus $D$ identifies the $i$th layer of the new filtration with
$\mathcal D_j^{\rm op}$. Condition \textup{(H)} passes to the opposite category
by the duality used in Corollary~\ref{hereditary:stabilization}. Condition \textup{(D)} also passes to the opposite category since the poset of finitely generated thick subcategories is unchanged. Thus \textup{(1)} applies to $A^{\rm op}$, and $A$ is Iwanaga--Gorenstein.

Finally, if all layers satisfy \textup{(H)}, each has a strong generator by Subsection~\ref{prelim:notation}. By Lemma~\ref{abstract:strong-flag}, every term is admissible in $\mathcal K$, so \textup{(2)} applies.
\end{proof}

The proof of Theorem~\ref{layers:filtration}\textup{(1)} allows any of the four conditions in Corollary~\ref{abstract:flag-criteria}\textup{(2)} on each layer.
Conditions \textup{(P)} and \textup{(T)} require Hom-finiteness and depend on the functor induced by $F^q$ and the chosen generator.
If the intermediate terms are right admissible, the same argument gives symmetry provided each layer of the filtration over $R^{\rm op}$ constructed above also satisfies one of the four conditions for the functor induced by $F_{\rm op}^{\,q}$.

For a filtration with just one layer, there are no invariance or admissibility conditions to check.

\Needspace{6\baselineskip}
\begin{Koro}\label{hereditary:extensions}
Suppose that $R$ is piecewise hereditary, or that $R$ is Iwanaga--Gorenstein and $\operatorname{per}(R)$ satisfies \textup{(FDCC)}.
Then $A$ satisfies Gorenstein symmetry for every $R$-bimodule $M$.
\end{Koro}
\begin{proof}
Consider the filtration $0\subseteq\mathcal K$ in Theorem~\ref{layers:filtration}\textup{(2)}.
In the first case $R$ has finite global dimension, so $\mathcal K=\Db{R}$ satisfies \textup{(H)}.
In the second case $\mathcal K$ satisfies \textup{(D)} by assumption.
\end{proof}

\begin{Rem}\label{layers:canonical}
For algebras derived equivalent to hereditary algebras, Corollary~\ref{hereditary:extensions} recovers Tang's result \cite[Theorem~1.1]{Tang}.
It also applies to every algebra derived equivalent to a split canonical algebra $\Lambda$ with distinct $k$-rational marked points.
Indeed, the canonical tilting bundle on the corresponding weighted projective line $\mathbb X$ has endomorphism algebra $\Lambda$ (see~\cite[Section~7.1 and Example~7.4.3]{CK}).
Viewing right $\Lambda$-modules as left $\Lambda^{\rm op}$-modules gives an equivalence $\Db{\operatorname{coh}\mathbb X}\simeq\Db{\Lambda^{\rm op}}$ over $k$.
Thus $\Lambda^{\rm op}$ is piecewise hereditary, and so is $\Lambda$ by $k$-duality, as in the proof of Corollary~\ref{hereditary:stabilization}.
\end{Rem}

For quasi-hereditary algebras, projective resolutions provide a test for the invariance of the filtration associated with a heredity chain.

For an idempotent $e$ of an algebra $B$, the ideal $BeB$ is a \emph{heredity ideal} if it is projective as a left $B$-module and $eBe$ is semisimple (see~\cite[p.~280]{DR}).
A \emph{heredity chain} is a chain of ideals $0=J_0\subsetneq\cdots\subsetneq J_s=B$ such that $J_i/J_{i-1}$ is a heredity ideal of $B/J_{i-1}$ for every $i$.
An algebra is \emph{quasi-hereditary} if it has a heredity chain. Every such algebra has finite global dimension (see~\cite[Statement~9]{DR}).

\Needspace{7\baselineskip}
\begin{Koro}\label{layers:quasi-hereditary}
Suppose that $R$ is quasi-hereditary.
Let $e_1,\ldots,e_t$ be pairwise orthogonal primitive idempotents of $R$ giving a heredity chain
\[
 0=I_0\subsetneq I_1\subsetneq\cdots\subsetneq I_t=R,
 \qquad I_i=R(e_1+\cdots+e_i)R\quad(1\le i\le t).
\]
Suppose that for each $1\le j<t$ the left $R$-module $Me_j$ has a finite projective resolution with all terms in $\add(Re_1\oplus\cdots\oplus Re_j)$.
Then $A$ satisfies Gorenstein symmetry.
\end{Koro}
\begin{proof}
Let $\mathcal K_0=0$ and $\mathcal K_i=\thick(P_i)$, where $P_i=Re_1\oplus\cdots\oplus Re_i$ for $1\le i\le t$.
Since $I_t=R$, we have $R\in\add(P_t)$, so $\mathcal K_t=\operatorname{per}(R)=\Db{R}$.

For $1\le j<t$, the hypothesis is equivalent to $Me_j\in\mathcal K_j$.
Indeed, the idempotent-complete category $\Kb{\add(P_j)}$ embeds fully faithfully in $\operatorname{per}(R)$ with image $\mathcal K_j$.
If a complex in $\Kb{\add(P_j)}$ represents $Me_j$ and ends in positive degree, its last differential is surjective onto a projective left $R$-module. Splitting off the resulting contractible summand and repeating gives the required resolution.
Since $F(Re_j)\simeq Me_j\in\mathcal K_j\subseteq\mathcal K_i$ for $j\le i<t$, the functor $F$ preserves every intermediate term.

It remains to identify the layers of this filtration.
Put $B_i=R/I_{i-1}$, let $\bar e_i$ be the image of $e_i$ in $B_i$ and write $\Delta_i=B_i\bar e_i$, viewed as a left $R$-module via $R\to B_i$.
The algebra $D_i=\bar e_i B_i\bar e_i$ is a division algebra, being a nonzero semisimple quotient of the local algebra $e_iRe_i$.

We claim that $\Delta_i\in\mathcal K_i$ and that $Re_i\to\Delta_i$ becomes an isomorphism modulo $\mathcal K_{i-1}$.
Indeed, $I_j/I_{j-1}$ is projective as a left $B_j$-module and generated by $\Delta_j$, so it belongs to $\add(\Delta_j)$.
The kernel $I_{i-1}e_i$ has a filtration with factors $(I_j/I_{j-1})e_i\in\add(\Delta_j)$ for $j<i$.
Induction on $i$ gives $I_{i-1}e_i\in\mathcal K_{i-1}$, proving the claim.

Since $e_j\Delta_i=0$ for $j<i$, we have $\Delta_i\in\mathcal K_{i-1}^\perp$.
Thus passing to the quotient preserves morphisms into shifts of $\Delta_i$. Indeed, any morphism whose cone lies in $\mathcal K_{i-1}$ induces an isomorphism under $\Hom_{\mathcal K_i}(-,\Delta_i[r])$ for every $r$.
The morphisms from $\Delta_i$ to $\Delta_i[r]$ in the quotient are therefore computed by $\Hom_{\mathcal K_i}(Re_i,\Delta_i[r])$, which vanishes for $r\ne0$.
Right multiplication identifies $\End_R(\Delta_i)$ with $D_i^{\rm op}$.
It follows that $\Delta_i\otimes_{D_i}\mathord{-}$ followed by the quotient induces an equivalence from $\operatorname{per}(D_i)$ to $(\mathcal K_i/\mathcal K_{i-1})^\natural$.
Indeed, it is fully faithful on shifts of the generator $D_i$, hence on its thick closure, and its image is thick and contains the generator $\Delta_i$.
All layers satisfy \textup{(H)}, so Theorem~\ref{layers:filtration} with $q=1$ gives the result.
\end{proof}

\section{Further applications}\label{classes:section}

We first vary the base algebra and allow arbitrary bimodules. We then impose conditions on the bimodule, using factorizations and external tensor products.

\subsection{Derived-discrete and gentle algebras}\label{applications:central}

An algebra $B$ over an algebraically closed field $k$ is
\emph{derived-discrete} if, for each sequence $(d_i)_{i\in\mathbb Z}$ of
nonnegative integers with finite support, only finitely many isomorphism classes of
indecomposable objects $X\in\Db{B}$ satisfy $\dim_k H^i(X)=d_i$ for all $i$.
The stabilization index then admits a bound \mbox{depending only on $B$}.

\Needspace{4\baselineskip}
\begin{Prop}\label{derived-discrete:height}
Let $B$ be a derived-discrete algebra over an algebraically closed
field. There is an integer $h\geq0$ such that every chain of thick subcategories of
$\operatorname{per}(B)$ has at most $h$ strict inclusions.
In particular, every exact endofunctor $J$ of $\operatorname{per}(B)$ satisfies
$\thick(J^hB)=\thick(J^{h+1}B)$.
\end{Prop}
\begin{proof}
It suffices to bound the lengths of finite strictly descending chains.
Write $B=\prod_i B_i$ as a product of connected algebras. Every thick subcategory of $\operatorname{per}(B)=\prod_i\operatorname{per}(B_i)$ is the product of its projections, since it is closed under direct summands.
Each strict inclusion is therefore strict in at least one factor. Thus bounds $h_i$ for the factors give the bound $\sum_i h_i$ for $B$.

Each $B_i$ is derived-discrete because extension by zero identifies $\Db{B_i}$ with a direct factor of $\Db{B}$ and preserves cohomology dimensions. Derived equivalence preserves the perfect category, so the Dynkin case follows from Corollary~\ref{prelim:artinian-dynkin}\textup{(1)}. By \cite[Theorem~A]{BGS}, every remaining factor is derived equivalent to a normal form $\Lambda(r,n,m)$ with $1\le r\le n$ and $m\ge0$.

Take $B=\Lambda(r,n,m)$ with $r<n$. Then $B$ has finite global dimension and
$\operatorname{per}(B)=\Db{B}$. The Auslander--Reiten quiver of $\Db{B}$ has $3r$ components, denoted by $\mathcal X^i,\mathcal Y^i,\mathcal Z^i$ for $0\le i<r$ (see~\cite[\mbox{Section}~1]{Broomhead}). Write $\mathcal X$ for the additive subcategory generated by the indecomposable objects in the components $\mathcal X^i$, and define $\mathcal Y$ and $\mathcal Z$ analogously.

Fix a finite strictly descending chain of thick subcategories of $\Db{B}$. The terms containing an indecomposable object of $\mathcal Z$ form an initial segment. If this segment is nonempty, choose
such an object $Z$ in its last term. Every term $\mathcal U$ in the segment then
contains $Z$, so the proof of
\cite[Proposition~2.1]{Broomhead} gives
\[
 Z^\perp\simeq\Db{kA_{n+m-1}},\qquad
 \mathcal U=\thick(Z,\mathcal U\cap Z^\perp).
\]
Thus intersecting with $Z^\perp$ preserves all strict inclusions in this segment.
By Corollary~\ref{prelim:artinian-dynkin}\textup{(1)}, the number of terms is bounded by the number of thick subcategories of $\Db{kA_{n+m-1}}$, independently of $Z$.

In each remaining term $\mathcal U$, every indecomposable object belongs to $\mathcal X$ or $\mathcal Y$.
By orthogonality in all degrees, $\mathcal U=(\mathcal U\cap\mathcal X)\oplus(\mathcal U\cap\mathcal Y)$.
For each of $\mathcal X$ and $\mathcal Y$, the proof of \cite[Lemma~2.2]{Broomhead} gives a fixed finite list of objects up to shift from which one can choose generators for every thick subcategory contained in it.
The subsets of these two lists therefore give only finitely many possibilities for $\mathcal U$. Both bounds are independent of the chain, as required.

For $r=n$, we embed $\operatorname{per}(\Lambda(n,n,m))$ into
$\operatorname{per}(S)$ for $S=\Lambda(n,n+1,m)$ to use the preceding bound.
In the presentation of
\cite[Introduction]{BGS}, the only nonzero composition of two consecutive cycle
arrows is the path $0\to1\to2$, with cycle vertices read modulo $n+1$. Put $e=1-e_1$,
where $e_1$ is the idempotent at vertex $1$. Every path in $eSe$ passing through
vertex $1$ contains these two arrows in succession. Contracting the pair leaves the tail at
vertex $0$ unchanged and gives an oriented $n$-cycle on which all products of
consecutive arrows vanish. Expansion of the contracted arrow identifies the nonzero
path bases and preserves multiplication, so $eSe\simeq\Lambda(n,n,m)$. For $n=1$
the contracted arrow is a square-zero loop. The functor $Se\otimes_{eSe}\mathord{-}$ identifies
finitely generated projective left $eSe$-modules with $\add(Se)$ in the category of left $S$-modules.
Passing to bounded homotopy categories identifies $\operatorname{per}(eSe)$ with the
thick subcategory of $\operatorname{per}(S)$ generated by $Se$. Its thick subcategories
are thick in $\operatorname{per}(S)$ and inherit the height bound just proved.

Finally, suppose that $\thick(J^hB)\ne\thick(J^{h+1}B)$. Equality at any earlier
index would persist under application of $J$ and thick closure. Hence the chain
from $\thick(B)$ to $\thick(J^{h+1}B)$ would have $h+1$ strict inclusions,
contrary to the height bound.
\end{proof}

We pass to an algebraic closure to apply this bound.
For a field extension $K/k$, write $X_K=X\otimes_k K$.

A \emph{gentle algebra} has, up to Morita equivalence, a presentation $kQ/I$ with at most
two arrows entering and at most two leaving each vertex. The ideal $I$ is generated by paths of length two.
At either end of an arrow, at most one continuation gives a path in $I$ and
at most one gives a path outside $I$ (see~\cite[Section~2.1]{GeissReiten}). When passing to the underlying graph, we retain loops and parallel edges.

\Needspace{4\baselineskip}
\begin{Koro}\label{derived-discrete:extensions}
Let $\bar k$ be an algebraic closure of $k$. Suppose that each connected factor of $R\otimes_k\bar k$ is
either derived-discrete or derived equivalent to a gentle algebra whose underlying graph is a tree or has exactly one cycle. Then $A$ satisfies
Gorenstein symmetry for every $R$-bimodule $M$.
\end{Koro}
\begin{proof}
We first show that scalar extension preserves both self-injective dimensions, including infinite values.
Let $B$ be a $k$-algebra and $K/k$ a field extension. For $L\in\{k,K\}$, write $D_L=\Hom_L(-,L)$.
Extending scalars in a minimal projective resolution of $D_kB$ as a left or right $B$-module preserves exactness and all nonzero terms by faithful flatness. The resolution remains minimal since
$\rad(B)\otimes_k K$ is a nilpotent ideal of $B_K$ and hence lies in $\rad(B_K)$.
As $(D_kB)\otimes_k K\simeq D_K(B_K)$, duality gives the assertion.

Taking $B=A$ and $K=\bar k$, we have $A_{\bar k}\simeq R_{\bar k}\ltimes M_{\bar k}$.
By Corollary~\ref{hereditary:extensions}, it suffices to prove that
$R_{\bar k}$ is \mbox{Iwanaga--Gorenstein} and $\operatorname{per}(R_{\bar k})$ satisfies \textup{(FDCC)}.
We check these properties on the connected factors of the base, since $M_{\bar k}$ may have nonzero components between distinct factors.

Up to derived equivalence, each connected factor of $R_{\bar k}$ is either
derived-discrete or hereditary of type $A_n$ or $\widetilde A_n$.
By \cite[Theorem~2.3]{AssemHappel}, every gentle tree algebra is iterated tilted of type $A_n$, hence derived equivalent to a hereditary algebra of type $A_n$. For a gentle algebra
with a unique cycle, the clock condition requires that the cycle contain equally
many clockwise and counterclockwise zero relations. If the clock condition holds, \cite[Theorem~2.1]{BGS} gives a derived equivalence with a hereditary algebra of type $\widetilde A_n$. If it fails, the algebra is derived-discrete by \cite[Theorem~2.2]{BGS}.

The Iwanaga--Gorenstein property and condition \textup{(FDCC)} for the perfect category are invariant under derived equivalence
(Subsection~\ref{prelim:notation}). For a derived-discrete algebra $C$,
Proposition~\ref{derived-discrete:height} gives \textup{(FDCC)} for $\operatorname{per}(C)$.
For a hereditary algebra of type $A_n$ or $\widetilde A_n$, the same conclusion
follows from Theorem~\ref{hereditary:fdcc-type}. A factor derived equivalent to a hereditary
algebra is Iwanaga--Gorenstein by finiteness of global dimension. This includes
the derived-discrete factors of Dynkin type. By \cite[Theorem~A]{BGS}, every other derived-discrete factor is derived equivalent to a gentle algebra. Gentle algebras are Iwanaga--Gorenstein \mbox{by \cite[\mbox{Theorem}~3.4]{GeissReiten}}.

Injective resolutions are computed componentwise, so $R_{\bar k}$ is Iwanaga--Gorenstein. As in the proof of Proposition~\ref{derived-discrete:height}, a thick subcategory of $\operatorname{per}(R_{\bar k})$ is determined by its projections. Each projection of a finitely generated thick subcategory is generated by the image of a generator. Thus \textup{(FDCC)} on the finitely many factors implies \textup{(FDCC)} for $\operatorname{per}(R_{\bar k})$, completing the proof.
\end{proof}

\subsection{Tensor products with local Hopf algebras}\label{applications:hopf}

Tensoring with a local Hopf algebra preserves both self-injective dimensions and the lattice of thick subcategories of the perfect category.

We work with ordinary, ungraded Hopf algebras. For a Hopf algebra $H$, write
$\Delta:H\to H\otimes_kH$, $\varepsilon:H\to k$ and $S_H:H\to H$ for its
comultiplication, counit and antipode. We use Sweedler notation
$\Delta(h)=\sum h_{(1)}\otimes h_{(2)}$. For left $H$-modules $V,W$, the diagonal
action on $V\otimes_kW$ is $h(v\otimes x)=\sum h_{(1)}v\otimes h_{(2)}x$ for
$h\in H$, $v\in V$ and $x\in W$.
If $H$ is local, $\varepsilon$ induces an isomorphism $H/\rad(H)\simeq k$.
We write $\Thick(\mathcal U)$ for the lattice of thick subcategories of
$\mathcal U$, ordered by inclusion.

\Needspace{5\baselineskip}
\begin{Prop}\label{abstract:hopf-lattice}
Let $H$ be a local Hopf algebra, $B$ an algebra, and $E=H\otimes_kB$. Restriction $U:\operatorname{per}(E)\to\operatorname{per}(B)$ and induction
$L=E\otimes_B\mathord{-}:\operatorname{per}(B)\to\operatorname{per}(E)$ are taken along
$B\hookrightarrow E$, $b\mapsto 1_H\otimes b$.
The assignments
\[
\begin{aligned}
\Thick(\operatorname{per}(E))&\longrightarrow\Thick(\operatorname{per}(B)),
    &\mathcal V&\longmapsto\thick_B(U\mathcal V),\\
\Thick(\operatorname{per}(B))&\longrightarrow\Thick(\operatorname{per}(E)),
    &\mathcal W&\longmapsto\thick_E(L\mathcal W)
\end{aligned}
\]
are inverse lattice isomorphisms. They restrict to inverse bijections between
the finitely generated thick subcategories.
\end{Prop}
\begin{proof}
Since $E$ is free of finite rank on both sides over $B$, both $U$ and $L$ preserve perfect complexes.
For $Y\in\operatorname{per}(B)$ we have $ULY\simeq Y^{\oplus\dim_kH}$. For $X\in\operatorname{per}(E)$ we will show that $\thick_E(X)=\thick_E(LUX)$.

The inclusion $X\in\thick_E(LUX)$ uses only that $H$ is a finite-dimensional algebra.
Write $\Loc_S(Y)$ for the smallest triangulated subcategory of $\D{S}$ containing $Y$ and closed under arbitrary coproducts.
The exact functor
$-\otimesL_H X:\D{H^e}\to\D{E}$
preserves coproducts, with $H$ acting on the first factor and $B$ on $X$.
It sends the diagonal $H$-bimodule $H$ to $X$ and the free left $H^e$-module $H^e$ to $H\otimes_k UX\simeq LUX$.
Since $H\in\Loc_{H^e}(H^e)=\D{H^e}$, we obtain $X\in\Loc_E(LUX)$.
Both $X$ and $LUX$ are perfect, hence compact in $\D{E}$.
The compact-generation formula in \cite[Sections~8.3 and~8.7]{Keller} gives $X\in\thick_E(LUX)$.

To prove $LUX\in\thick_E(X)$, we use a composition series of the regular
left $H$-module, as in the proof of \cite[Lemma~6.1]{FN}. Since $H$ is local
and its residue field is $k$, each factor is isomorphic to the trivial left $H$-module $k$.
Thus $H\in\thick_{\Db{H}}(k)$. To carry this inclusion to $\Db{E}$, we represent
$X$ by a bounded complex of finitely generated projective left $E$-modules, again denoted by $X$.
Tensoring over $k$ with $X$, using the diagonal $H$-action and the $B$-action on $X$,
defines an exact functor $\Db{H}\to\Db{E}$ sending $k$ to $X$. Its value on the
left regular $H$-module, denoted by $(H\otimes_k X)_{\mathrm{diag}}$, therefore
belongs to $\thick_E(X)$. It remains to identify this value with $LUX$.

By the definition of induction, we identify $LUX=E\otimes_B UX$ with $H\otimes_k UX$,
where $H$ acts by left multiplication on the first factor and $B$ acts on $UX$.
An isomorphism of complexes of left $E$-modules and its inverse are given in each degree by
\[
\begin{aligned}
 \phi\colon LUX &\longrightarrow (H\otimes_k X)_{\mathrm{diag}},
 & h\otimes x &\longmapsto \sum h_{(1)}\otimes h_{(2)}x,\\
 \phi^{-1}\colon (H\otimes_k X)_{\mathrm{diag}} &\longrightarrow LUX,
 & h\otimes x &\longmapsto \sum h_{(1)}\otimes S_H(h_{(2)})x .
\end{aligned}
\]
Here $h\in H$ and $x\in X^n$ for $n\in\mathbb Z$. The identity $\Delta(ah)=\Delta(a)\Delta(h)$ for $a\in H$ gives $H$-linearity of $\phi$, and the antipode identities show that the displayed maps
are inverse to each other. Both maps commute with the $B$-action and the differential
of $X$. Consequently $LUX\simeq(H\otimes_k X)_{\mathrm{diag}}\in\thick_E(X)$,
as required.

Exactness gives $\thick_E(LU\mathcal V)=\mathcal V$ and $\thick_B(UL\mathcal W)=\mathcal W$ by the two equalities just proved.
Thus the assignments are mutually inverse and preserve inclusion.
They also preserve finite generation since $\thick_B(U\mathcal V)=\thick_B(UX)$ if $\mathcal V=\thick_E(X)$, and similarly for $L$.
\end{proof}

Proposition~\ref{abstract:hopf-lattice} transfers \textup{(FDCC)} from $\operatorname{per}(B)$ to $\operatorname{per}(H\otimes_kB)$ when $H$ is local. The comparison of self-injective dimensions holds for every finite-dimensional Hopf algebra.

\begin{samepage}
\begin{Koro}\label{applications:hopf-coefficients}
Let $H$ be a Hopf algebra, $B$ an algebra, and $R=H\otimes_kB$. Then the following hold.
\begin{enumerate}
\item $\id_R(R)=\id_B(B)$ and $\id_{R^{\rm op}}(R)=\id_{B^{\rm op}}(B)$.
\item Suppose that $H$ is local, $B$ is Iwanaga--Gorenstein, and $\operatorname{per}(B)$ satisfies condition \textup{(FDCC)}.
Then $A$ satisfies Gorenstein symmetry for every
$R$-bimodule $M$.
\end{enumerate}
\end{Koro}
\end{samepage}
\begin{proof}
By the Larson--Sweedler theorem (see~\cite[Section~VI.3]{SY}), $H$ is Frobenius, so $DH\simeq H$ both as a
left $H$-module and as a right $H$-module. Tensoring the left $H$-module isomorphism with $DB$ over $k$ gives $DR\simeq DH\otimes_k DB\simeq R\otimes_B DB$ as left $R$-modules. Inducing a projective resolution of the left $B$-module $DB$ along $B\hookrightarrow R$ gives
$\pd_R(DR)\le\pd_B(DB)$. Restriction to $B$ preserves projectivity and sends the left $R$-module $DR$ to a
nonzero finite direct sum of copies of $DB$, giving the reverse inequality. Hence
$\pd_R(DR)=\pd_B(DB)$. Duality gives
$\id_{R^{\rm op}}(R)=\id_{B^{\rm op}}(B)$. Using the right $H$-module isomorphism $DH\simeq H$ and the right $B$-module $DB$ gives
the equality of the left self-injective dimensions, proving~(1).

Under the hypotheses of (2), part (1) shows that $R$ is Iwanaga--Gorenstein, and
the lattice isomorphism of Proposition~\ref{abstract:hopf-lattice} preserves finite
generation. Hence $\operatorname{per}(R)$ satisfies \textup{(FDCC)}, and
Corollary~\ref{hereditary:extensions} gives Gorenstein symmetry for $A$.
\end{proof}

\Needspace{4\baselineskip}
\begin{Ex}\label{applications:group-example}
Let $k$ be a field of characteristic $p$ and $P$ a finite $p$-group. Since $kP$ is local, \mbox{Corollary}~\ref{applications:hopf-coefficients} applies with $H=kP$. Take $p=2$, $P=D_8$ (the dihedral group of order $8$), and $B=kA_2$,
where $A_2$ has one arrow. Write $T_2(C)$ for the algebra of upper triangular
$2\times2$ matrices over $C$. Then $R=kD_8\otimes_k kA_2\simeq T_2(kD_8)$ has dimension $24$ and
self-injective dimension $1$ on each side. By \mbox{Proposition}~\ref{abstract:hopf-lattice},
the thick subcategories of $\operatorname{per}(R)$ correspond to those of
$\operatorname{per}(kA_2)$. The three nonzero proper thick subcategories of $\operatorname{per}(R)$ are
$\thick_R(R\otimes_{kA_2}X)$, where $X$ runs through the three indecomposable left \mbox{$kA_2$-modules} up to isomorphism. Thus
$A$ satisfies Gorenstein symmetry for every $R$-bimodule $M$.

\end{Ex}

\subsection{Factorizations and idempotent corners}\label{extension:constructions}

If a derived tensor power of $M$ factors through another algebra $E$, a chain condition on $\operatorname{per}(E)$ can force stabilization over $R$.

\Needspace{4\baselineskip}
\begin{Prop}\label{factor:extension}
Suppose that $R$ is Iwanaga--Gorenstein.
Let $E$ be an algebra such that $\operatorname{per}(E)$ satisfies \textup{(FDCC)}, and let $U$ and $V$ be
bounded complexes of $R$-$E$-bimodules and $E$-$R$-bimodules,
respectively. Assume that $U_E$ and ${}_EV$ are perfect and that for some $b\ge1$ the $b$-fold derived tensor power $C_b$ of $M$ over $R$ satisfies
$C_b\simeq U\otimesL_EV$ in $\D{R^e}$. Then $A$ satisfies Gorenstein symmetry.
\end{Prop}
\begin{proof}
Suppose that $\id_A(A)<\infty$. By Proposition~\ref{extension:one-sided}\textup{(3)}, $F$ preserves $\mathcal K$.
Since ${}_EV$ is perfect, $H=V\otimesL_R\mathord{-}$ sends $\mathcal K$ to $\operatorname{per}(E)$.
For $I=U\otimesL_E\mathord{-}$ we only need $I(\operatorname{per}(E))\subseteq\Db{R}$, which follows from $I(E)=U\in\Db{R}$.
By associativity of the derived tensor product, $F^b\simeq IH$ as functors from $\mathcal K$ to $\Db{R}$.
Thus \mbox{Proposition}~\ref{abstract:factorization}, with $\mathcal A=\Db{R}$, gives stabilization of the thick images. Theorem~\ref{intro:completion} implies that $A$ is \mbox{Iwanaga--Gorenstein}.

Perfect $E$-duality $\rHom_E(-,E)$ is a contravariant equivalence between
$\operatorname{per}(E)$ and $\operatorname{per}(E^{\rm op})$, so \mbox{\textup{(FDCC)}} also
holds for $\operatorname{per}(E^{\rm op})$. Reversing the bimodule actions identifies the factorization of
$C_b^{\rm op}$ with the derived tensor product of $V^{\rm op}$ and $U^{\rm op}$ over
$E^{\rm op}$. The complexes $V^{\rm op}_{E^{\rm op}}$ and
${}_{E^{\rm op}}U^{\rm op}$ are perfect by the hypotheses on ${}_EV$ and $U_E$,
respectively. Applying the same argument to $A^{\rm op}$ shows that finite right self-injective dimension of $A$ implies finiteness on the left. Hence $A$ satisfies Gorenstein symmetry.
\end{proof}

For example, let $R$ be Iwanaga--Gorenstein and $t\ge1$. For $1\le i\le t$, let $U_i$ be a left $R$-module and $V_i$ a right $R$-module.
The coordinate actions of $E=k^t$ give
\[
 \Bigl(\bigoplus_i U_i\Bigr)\otimesL_E\Bigl(\bigoplus_i V_i\Bigr)
 \simeq\bigoplus_i(U_i\otimes_k V_i)=:M.
\]
Since $E$ is semisimple, Proposition~\ref{factor:extension} with $b=1$ gives Gorenstein symmetry for $A$.
Minamoto and Yamaura observed this for $t=1$ when $R$ has finite global dimension and both $U_1$ and $V_1$ are nonzero (see~\cite[Remark~6.11]{MY2}).

For a general $R$-bimodule $M$, its right $R$-action gives a natural factorization. A left $R$-module $U$ is a generator if $R\in\add(U)$.

\Needspace{6\baselineskip}
\begin{samepage}
\begin{Koro}\label{factor:end-model}
Let $R$ be Iwanaga--Gorenstein and $M$ a nonzero $R$-bimodule.
Set $S=\End_R({}_RM)^{\rm op}$. Regard $M$ as a right $S$-module by evaluation.
Assume that $\operatorname{per}(S)$ satisfies \textup{(FDCC)}. Then the following hold.
\begin{enumerate}
\item If $\id_A(A)<\infty$, then $A$ is Iwanaga--Gorenstein.
\item If $M_S$ is perfect, then $A$ satisfies Gorenstein symmetry.
\end{enumerate}
If ${}_RM$ is a generator, then $M_S$ is projective, so \textup{(2)} applies.
In this case \textup{(1)} holds even without \textup{(FDCC)}.
The conclusion of \textup{(2)} also holds if $S$ is derived equivalent
to a representation-finite hereditary algebra.
\end{Koro}
\end{samepage}
\begin{proof}
Right multiplication $\rho_r(m)=mr$ $(r\in R,\ m\in M)$ satisfies
$\rho_{rr'}=\rho_{r'}\circ\rho_r$. Thus $\rho:R\to S$, $r\mapsto\rho_r^{\rm op}$,
is an algebra homomorphism. Give the regular left $S$-module $S_\rho$ the right
action $s\cdot r=s\rho(r)$ for $s\in S$ and $r\in R$. Since $S_\rho$ is free as a left $S$-module, evaluation gives
$M\otimesL_S S_\rho\simeq M$ in $\D{R^e}$.

For (1), suppose that $\id_A(A)<\infty$. By Proposition~\ref{extension:one-sided}\textup{(3)}, $F$ preserves $\mathcal K$.
The evaluation isomorphism identifies $F$ with the composite of
$S_\rho\otimesL_R\mathord{-}:\operatorname{per}(R)\to\operatorname{per}(S)$ and
$M\otimesL_S\mathord{-}:\operatorname{per}(S)\to\Db{R}$.
Since $\operatorname{per}(S)$ satisfies \textup{(FDCC)},
Proposition~\ref{abstract:factorization} gives stabilization of the thick
images of $F$, so Theorem~\ref{intro:completion} shows that $A$ is Iwanaga--Gorenstein.

For (2), if $M_S$ is perfect, Proposition~\ref{factor:extension} applies with $b=1$ since $S_\rho$ is free as a left $S$-module.

If ${}_RM$ is a generator, then ${}_RR\in\add({}_RM)$. Applying $\Hom_R(-,M)$
gives $\Hom_R(R,M)\in\add(S_S)$, where the right $S$-action is
$h\cdot f^{\rm op}=f\circ h$ for $h\in\Hom_R(R,M)$ and
$f\in\End_R(M)$. Evaluation $h\mapsto h(1_R)$ identifies this right
$S$-module with $M_S$. If $\id_A(A)<\infty$, then Proposition~\ref{extension:one-sided} shows that $M$ is perfect as a left $R$-module. Hence \mbox{$\mathcal T_1=\thick(M)=\mathcal K=\mathcal T_0$}.
Thus Theorem~\ref{intro:completion} gives (1) without any chain \mbox{condition on $\operatorname{per}(S)$}.

Finally, suppose that $S$ is derived equivalent to a representation-finite hereditary
algebra $H$. By \mbox{Subsection}~\ref{prelim:notation}, $S$ has finite global dimension,
so the right $S$-module $M_S$ is perfect. The induced equivalence
$\operatorname{per}(S)\simeq\Db{H}$ transfers \textup{(FDCC)} from
Corollary~\ref{prelim:artinian-dynkin}\textup{(1)}. Thus both hypotheses of (2) hold.\looseness=-1
\end{proof}

In the next case, we use induction and restriction to prove stabilization without assuming \textup{(FDCC)}.

\begin{Prop}\label{applications:algebra-bimodule}
Let $\varphi:R\to S$ be a unital algebra homomorphism with $R$ Iwanaga--Gorenstein.
Regard $S$ as an $R$-bimodule via $\varphi$. Then $R\ltimes S$ satisfies Gorenstein symmetry.
\end{Prop}
\begin{proof}
Here $M=S$ and $A=R\ltimes S$. Suppose that $\id_A(A)<\infty$. Consider the adjunction between derived induction and restriction along $\varphi$
\[
 L=S\otimesL_R\mathord{-}:\D{R}\rightleftarrows\D{S}:U,\qquad L\dashv U.
\]
By Proposition~\ref{extension:one-sided}\textup{(3)}, the left $R$-module $S$ is perfect, so $F$ preserves $\mathcal K$. We identify $F$ with $UL$. Write $\iota$ and $\epsilon$ for the unit and counit, respectively. The triangle identity gives a retraction
\[
 FR\xrightarrow{\iota_{FR}}F^2R
   \xrightarrow{U(\epsilon_{LR})}FR.
\]
Thus $FR$ is a direct summand of $F^2R$, so $\mathcal T_1\subseteq\mathcal T_2$.
Since the chain is descending, $\mathcal T_1=\mathcal T_2$. It follows from Theorem~\ref{intro:completion} that $A$ is Iwanaga--Gorenstein.

Since $R^{\rm op}$ is Iwanaga--Gorenstein and $\varphi^{\rm op}:R^{\rm op}\to S^{\rm op}$ induces the opposite bimodule, the same argument applies to $A^{\rm op}\simeq R^{\rm op}\ltimes S^{\rm op}$. Thus $A$ satisfies Gorenstein symmetry.
\end{proof}

We next consider a bimodule induced from an idempotent corner. To compare the two
extensions, we check separately the conditions on the bimodule and on the cone of the
unit in Minamoto and Yamaura's~criterion.

\begin{samepage}
\begin{Prop}\label{applications:corner-transfer}
Let $R$ be an Iwanaga--Gorenstein algebra and $e$ a nonzero idempotent of $R$. Put $B=eRe$.
Regard $Re$ as an $R$-$B$-bimodule and $eR$ as a $B$-$R$-bimodule by
multiplication. Suppose that \mbox{$\pd_{B^{\rm op}}(Re)<\infty$} and $\pd_B(eR)<\infty$.
Let $N$ be a $B$-bimodule and put $M=Re\otimes_BN\otimes_BeR$.
Assume that the canonical map to zeroth cohomology
$Re\otimesL_BN\otimesL_BeR\to M$
is an isomorphism in $\D{R^e}$. Put $A=R\ltimes M$ and $C=B\ltimes N$. Then $B$ is Iwanaga--Gorenstein and
\[
 \id_A(A)<\infty\ \Longleftrightarrow\ \id_C(C)<\infty,
 \qquad
 \id_{A^{\rm op}}(A)<\infty\ \Longleftrightarrow\ \id_{C^{\rm op}}(C)<\infty.
\]
In particular, $A$ satisfies Gorenstein symmetry if and only if $C$ does.
\end{Prop}
\end{samepage}
\begin{proof}
We first show that $B$ is Iwanaga--Gorenstein so that we can use perfect complexes over both algebras in Criterion~\ref{prelim:minamoto-yamaura}. Consider the functors
\[
 i=Re\otimesL_B\mathord{-}:\D{B}\to\D{R},\qquad
 p=e(-):\D{R}\to\D{B},\qquad
 j=\rHom_B(eR,-):\D{B}\to\D{R}.
\]
Since $p(R)=eR$ is perfect as a left $B$-module, $p$ preserves perfect objects. In
particular, $p(DR)\simeq D((Re)_B)$ is perfect because $R$ is Iwanaga--Gorenstein.
Thus $(Re)_B$ and its direct summand $B_B$ have finite injective dimension.
Applying the same argument to $R^{\rm op}$ gives finite injective dimension for ${}_BB$. Hence $B$ is Iwanaga--Gorenstein.

We have $i\dashv p\dashv j$. The unit of $i\dashv p$ is invertible since $pi\simeq eRe\otimesL_B\mathord{-}$.
The counit $pj\to\operatorname{Id}_{\D{B}}$ is also invertible. Indeed, for a $K$-injective resolution $I$ of $Y\in\D{B}$, restriction to $eRe$ and evaluation at $e$ give
$e\Hom_B(eR,I)\simeq\Hom_B(eRe,I)\simeq I$.

The functor $i$ preserves perfect objects
because $i(B)=Re$ is a projective left $R$-module. Since $B$ is Iwanaga--Gorenstein, $DB$ generates
$\operatorname{per}(B)$.

The functor $j$ preserves perfect objects because \mbox{$j(DB)\simeq D(eR)$} is injective as a left $R$-module and hence perfect.
It reflects perfectness because $pj\simeq\operatorname{Id}_{\D{B}}$ and $p$ preserves perfect
objects. Moreover, $j$ preserves bounded derived categories since~${}_BeR$~is~perfect.

Write $J=N\otimesL_B\mathord{-}$ and $H=\rHom_B(N,-)$ on $\D{B}$. Since $p\simeq eR\otimesL_R\mathord{-}$, the hypothesis on the comparison map gives $F\simeq iJp$.
Taking right adjoints gives $G\simeq jHp$. Cancelling $pj$ between successive factors yields $G^n\simeq jH^np$ for $n\ge1$.

Since $R$ and $B$ are Iwanaga--Gorenstein, condition~\textup{(1)} of
Criterion~\ref{prelim:minamoto-yamaura} for $A$ and $C$ amounts to perfectness of the
left $R$-module $M$ and the left $B$-module $N$, respectively. The
$R$-bimodule $M$, viewed in $\D{R}$, is isomorphic to $iJ(eR)$. If ${}_BN$ is perfect, then $J$
preserves $\operatorname{per}(B)$, and $iJ(eR)$ is perfect. Conversely, if ${}_RM$ is
perfect, then $pM\simeq J(eR)$ is perfect. The left regular $B$-module is a direct summand of ${}_BeR$,
so $N=JB$ is a direct summand of $J(eR)$ and is perfect.

Assume these equivalent conditions, so $G$ and $H$ preserve $\Db{R}$ and $\Db{B}$, respectively.
We compare the cones at every index for Criterion~\ref{prelim:minamoto-yamaura}\textup{(2)} and test invertibility only at large indices for \textup{(3)}.
Write
\[
 \eta^J:\operatorname{Id}_{\D{B}}\to HJ\qquad\text{and}\qquad
 \alpha:\operatorname{Id}_{\D{R}}\to jp
\]
for the units of $J\dashv H$ and $p\dashv j$, respectively. Under the preceding
identifications, the unit of the composite adjunction at $R$ is
\[
 \lambda\colon R\xrightarrow{\alpha_R}jpR
       \xrightarrow{j(\eta^J_{eR})}jHJ(eR).
\]
Here the unit of $i\dashv p$ identifies $J(eR)$ with $piJ(eR)$, since $i$
is fully faithful.
At $n=0$, both $\lambda$ and $\eta^J_{eR}$ have perfect sources, so their cones are perfect precisely when their targets are. The targets are $jHJ(eR)$ and $HJ(eR)$, and $j$ preserves and reflects perfectness.

For $n\ge1$, the triangle identity for $p\dashv j$ identifies $p(\alpha_R)$ with $1_{eR}$ under $pj\simeq\operatorname{Id}_{\D{B}}$. Hence $G^n\lambda$ identifies with $jH^n(\eta^J_{eR})$.
The exact functor $j$ reflects isomorphisms since $pj\simeq\operatorname{Id}_{\D{B}}$. Thus $G^n\lambda$ is invertible if and only if $H^n(\eta^J_{eR})$ is, and the cone of one is perfect if and only if the cone of the other is.

It remains to replace $eR$ by $B$ in these tests. Both generate $\operatorname{per}(B)$, since $eR$ is perfect and contains $B$ as a direct summand. For $n\ge0$, consider
\[
 H^n\eta^J:H^n\to H^{n+1}J
\]
on $\operatorname{per}(B)$ with values
in $\Db{B}$. Here $J$ preserves perfect objects and $H$ preserves $\Db{B}$.
For each fixed $n$, the objects at which this natural transformation is invertible form a thick subcategory, by exactness and naturality. The same holds after passing to $\mathscr D_{\rm sg}(B)$, where invertibility means that the cone is perfect.
Each subcategory contains $eR$ if and only if it contains $B$. This proves the required comparisons at $B$, so Criterion~\ref{prelim:minamoto-yamaura} gives the first equivalence.

Passing to opposite algebras interchanges the two projective dimension hypotheses and reverses the tensor factors in the comparison map. The same argument therefore gives the second equivalence.
\end{proof}

\Needspace{8\baselineskip}
\begin{Rem}\label{applications:corner-example}
Let $R$ be an Iwanaga--Gorenstein algebra, $e$ a nonzero idempotent of $R$, and $B=eRe$.
Suppose that $Re$ is projective as a right $B$-module and $eR$ is projective as a left $B$-module. Then
\[
 R\ltimes(Re\otimes_B DB\otimes_B eR)
\]
is Iwanaga--Gorenstein.

Indeed, by projectivity the comparison map in Proposition~\ref{applications:corner-transfer} is an isomorphism for every $B$-bimodule $N$. Taking $N=DB$ gives the assertion since $B\ltimes DB$ is symmetric.
\end{Rem}

\subsection{External tensor products}\label{applications:products}

We compare an extension by an external tensor product with the extensions defined by its factors. Tensor products indexed by $i$ are over $k$, with componentwise actions.

\Needspace{6\baselineskip}
\begin{Theo}\label{applications:external-tensors}
Let $R_1,\ldots,R_d$ be Iwanaga--Gorenstein algebras with $d\ge2$. For each $i$ let $U_i$ be an $R_i$-bimodule. Put
\[
 A_i=R_i\ltimes U_i,\qquad R=\bigotimes_i R_i,\qquad
 M=\bigotimes_i U_i,\qquad A=R\ltimes M.
\]
For $n\ge1$ let $U_{i,n}$ be the $n$-fold derived tensor power of $U_i$ over $R_i$ in $\D{R_i^e}$, and put $U_{i,0}=R_i$. Then the following hold.
\begin{enumerate}
\item If $U_{i,n}=0$ for some $i$ and some $n\ge1$, then $A$ satisfies Gorenstein symmetry.
\item Suppose that $U_{i,n}\ne0$ for every $i$ and every $n\ge1$. Then finiteness of either self-injective dimension of $A$ implies finiteness on the same side for every $A_i$.
\end{enumerate}
In both cases, if every $A_i$ satisfies Gorenstein symmetry, then so does $A$.
\end{Theo}
\begin{proof}
Tensoring finite projective resolutions of the $DR_i$ over $k$ gives a finite projective resolution of $DR$ over $R$ on either side. Thus $R$ is Iwanaga--Gorenstein.

Assume $\id_A(A)<\infty$. Then $F$ preserves $\mathcal K$ by Proposition~\ref{extension:one-sided}\textup{(3)}.
The $n$-th derived tensor power of $M$ satisfies $C_n\simeq\bigotimes_i U_{i,n}$ in $\D{R^e}$, as one sees by taking projective bimodule resolutions of the $U_i$ and regrouping the factors.
If some $U_{i,n}$ vanishes, the thick images stabilize at zero, so Theorem~\ref{intro:completion} gives finite right self-injective dimension of $A$.

Suppose that every $U_{i,n}$ is nonzero. We first prove $\id_{A_i}(A_i)<\infty$ for all $i$ using Corollary~\ref{extension:finite-unit-criterion}.
Since $R$ is free as a left $R_i$-module, restriction preserves perfect complexes. In particular, the restriction of the perfect left $R$-module $M$ is a nonzero finite direct sum of copies of $U_i$. Thus $U_i$ and all its derived tensor powers are perfect in $\D{R_i}$.

Write $G=\rHom_R(M,-)$ and $G_i=\rHom_{R_i}(U_i,-)$.
Let $\lambda:R\to GM$ and $\lambda_i:R_i\to G_iU_i$ be the respective adjunction units at $R$ and $R_i$.
We must show that $f_{i,j}=G_i^j\lambda_i$ has a perfect cone for every $j\ge0$
and is an isomorphism for all sufficiently large $j$. To compare $G^j\lambda$ with $\bigotimes_i f_{i,j}$, we use the natural morphism in $\D{R}$
\[
 \bigotimes_i \rHom_{R_i}(U_{i,j},X_i)
 \longrightarrow \rHom_R\!\left(C_j,\bigotimes_i X_i\right)
 \qquad (X_i\in\Db{R_i},\ j\ge0).
\]
Under the adjunction $C_j\otimesL_R\mathord{-}\dashv\rHom_R(C_j,-)$, this morphism corresponds to the external tensor product of the derived evaluation maps
$U_{i,j}\otimesL_{R_i}\rHom_{R_i}(U_{i,j},X_i)\to X_i$.

To prove that the comparison morphism is an isomorphism, it suffices to forget the left $R$-action. Represent each $U_{i,j}$ in $\D{R_i}$ by a bounded complex of finitely generated projective left $R_i$-modules. The comparison then reduces degree by degree to the tensor--Hom isomorphism for such modules.
At $j=1$ and $X_i=U_i$ it identifies $\bigotimes_i\lambda_i$ with $\lambda$,
since both are adjoint to the identity of $M$. For arbitrary $j$, derived
adjunction identifies $\rHom_{R_i}(U_{i,j},-)$ with $G_i^j$ and
$\rHom_R(C_j,-)$ with $G^j$. By naturality with respect to the maps
$\lambda_i:R_i\to G_iU_i$, the comparison identifies $\bigotimes_i f_{i,j}$ with
$G^j(\bigotimes_i\lambda_i)$. The isomorphism $\bigotimes_i G_iU_i\simeq GM$ obtained for $j=1$ identifies the latter map with~$G^j\lambda$.

Put $u_j=\bigotimes_h f_{h,j}$. By Corollary~\ref{extension:finite-unit-criterion}, $\Cone(u_j)$ is perfect for every $j\ge0$ and $u_j$ is an isomorphism for $j\gg0$. We show that both properties pass to each factor.

We first check that the source and target of each $f_{i,j}$ are nonzero.
Since $U_{i,j}$ is nonzero and perfect as a complex of left $R_i$-modules, its derived $R_i$-dual $G_i^jR_i\simeq\rHom_{R_i}(U_{i,j},R_i)$ is nonzero.
Thus $u_j$ has nonzero source by the K\"unneth formula. For $j\gg0$ it is an isomorphism, so its target $\bigotimes_h G_h^{j+1}U_h$ is also nonzero.
If $G_i^{j+1}U_i$ vanished for some $j$, applying $G_i$ repeatedly would give $G_i^{m+1}U_i=0$ for all $m\ge j$, a contradiction.

Fix $i$ and $j$. Write $f=f_{i,j}\colon X\to Y$ in $\Db{R_i}$ and regard $g=\bigotimes_{h\ne i}f_{h,j}\colon V\to W$ as a morphism in $\Db{k}$.
By the K\"unneth formula, $V,W\ne0$. We can write the restriction of $u_j$ to $R_i$ as
\[
 f\otimes_k g
 =(1_Y\otimes_k g)\circ(f\otimes_k 1_V)
 =(f\otimes_k 1_W)\circ(1_X\otimes_k g).
\]
Let $q$ be either the identity functor on $\Db{R_i}$ or the quotient functor to $\mathscr D_{\rm sg}(R_i)$.
Suppose that $q(f\otimes_k g)$ is invertible.
The first factorization gives a left inverse for $q(f\otimes_k 1_V)$ and the second gives a right inverse for $q(f\otimes_k 1_W)$.
Since every bounded complex of $k$-vector spaces splits into its cohomology groups in $\Db{k}$, both $V$ and $W$ contain a shift of $k$ as a direct summand.
Thus each of the two maps contains a shift of $q(f)$ as a direct summand. By composing with the corresponding inclusions and projections and shifting back, we obtain a left and a right inverse for $q(f)$. Hence $q(f)$ is invertible.

Restriction preserves perfect complexes, so $f\otimes_k g$ becomes invertible in $\mathscr D_{\rm sg}(R_i)$ for every $j\ge0$. Hence so does $f_{i,j}$, which means that $\Cone(f_{i,j})$ is perfect.
For $j\gg0$, $f\otimes_k g$ is already invertible in $\Db{R_i}$, and so is $f_{i,j}$.
Corollary~\ref{extension:finite-unit-criterion} now gives $\id_{A_i}(A_i)<\infty$ for every $i$.

Finally, if every $A_i$ satisfies Gorenstein symmetry, each is now Iwanaga--Gorenstein.
By Theorem~\ref{intro:completion}, the chains over the finitely many $R_i$ stabilize, so for some common $n$ we have $U_{i,n}\in\thick_{R_i}(U_{i,n+1})$ for all $i$.
The external tensor product is exact and additive in each variable. Replacing one factor at a time and using transitivity of thick generation gives $C_n\in\thick_R(C_{n+1})$. Thus $\mathcal T_n=\mathcal T_{n+1}$, and Theorem~\ref{intro:completion} gives finite right self-injective dimension of $A$.
The same argument applies to the opposite algebras.
\end{proof}

Let $H$ be a self-injective algebra, $B$ a hereditary algebra, and $R=H\otimes_k B$.
On both sides, $DH$ is projective over $H$ and $DB$ has projective dimension at most one over $B$. Thus both self-injective dimensions of $R$ are at most one. By Theorem~\ref{selfinj:symmetry}\textup{(1)}, Corollary~\ref{hereditary:extensions} and Theorem~\ref{applications:external-tensors}, $R\ltimes(L\otimes_k V)$ satisfies Gorenstein symmetry for every $H$-bimodule $L$ and every $B$-bimodule $V$.

\section{Failure of stabilization}\label{reduction:section}

Starting from any counterexample to the Gorenstein symmetry conjecture, we construct a trivial extension for which $F$ is fully faithful on $\operatorname{per}(R)$ and the chain $(\mathcal T_n)_{n\ge0}$ is strictly descending. We first reduce to the case where the center is $k$.

\Needspace{6\baselineskip}
\begin{Lem}\label{transfer:triangular}
Let $E$ be a $k$-algebra with $\id_E(E)=d<\infty$ and $\id_{E\opp}(E)=\infty$. Then the algebra
\[
 B=\begin{pmatrix}E&E\\0&k\end{pmatrix}
\]
satisfies $Z(B)=k$, $\id_B(B)=d$ and $\id_{B\opp}(B)=\infty$.
\end{Lem}
\begin{proof}
Let $f$ and $g$ be the first and second diagonal idempotents of $B$, respectively.
An element of $Z(B)$ commutes with $f$ and hence is diagonal. Commuting with $1_E$ in the upper right entry forces its diagonal entries to be $\lambda 1_E$ and $\lambda$ for some $\lambda\in k$.
Since $fBg$ is free on both sides, $\id_{B\opp}(B)=\infty$ by \cite[Theorem~4]{Sakano} or \cite[Corollary~6.4\textup{(2)}]{MY1}.

We compute the left self-injective dimension of $B$. Since self-injectivity is two-sided for finite-dimensional algebras, $d\ge1$.
The functor $f(-)$ preserves injectives since its left adjoint $Bf\otimes_E\mathord{-}$ is exact. Since $V=fB$ is free of rank two as a left $E$-module, $\id_B(B)\ge\id_E(V)=d$.

Via the diagonal projections, regard $V$ and any $k$-space $W$ as left $B$-modules $(V,0)$ and $(0,W)$, respectively.
Applying $\Hom_E(-,V)$ to the sequence $0\to fBg\to fB\to E\to0$ of $E$-$B$-bimodules, which splits over $E$ on the left, gives an exact sequence
\[
 0\longrightarrow(V,0)\longrightarrow\Hom_E(fB,V)
 \longrightarrow(0,V)\longrightarrow0.
\]
The right adjoint $\Hom_E(fB,-)$ of $f(-)$ is exact and preserves injectives. Thus the middle term has injective dimension at most $d$ over $B$.
Every $(0,W)$ is injective since $(0,-)$ is right adjoint to the exact functor $g(-)$.
It follows that the left $B$-module $(V,0)$ has injective dimension at most $\max\{d,1\}=d$.
The exact sequence $0\to(V,0)\to B\to(0,k)\to0$ now gives $\id_B(B)\le d$.
\end{proof}

\Needspace{16\baselineskip}
We now refine Theorem~\ref{intro:transfer}.
Recall that a left $R$-module $U$ is \emph{self-orthogonal} if $\Ext_R^i(U,U)=0$ for all $i>0$. Self-orthogonality for right $R$-modules is defined similarly.

\begin{Theo}\label{transfer:detail}
Let $E$ be a finite-dimensional $k$-algebra with $\id_E(E)=d<\infty$ and $\id_{E\opp}(E)=\infty$.
Then there exist a $k$-algebra $R$ and an $R$-bimodule $M$ such that the following hold for $A=R\ltimes M$.
\begin{enumerate}
\item We have $R\simeq R\opp$, $Z(R)=k$ and $\id_R(R)=\id_{R\opp}(R)=\infty$.
\item The bimodule $M$ satisfies $\pd_R(M)=\id_R(M)=d$ and $\pd_{R\opp}(M)=\id_{R\opp}(M)=\infty$.
\item The left $R$-module $M$ and the right $R$-module $M$ are self-orthogonal. The two actions induce algebra isomorphisms $R\opp\simeq\End_R(M)$ and $R\simeq\End_{R\opp}(M)$. Moreover, $\End_{R^e}(M)=k$.
\item We have $\id_A(A)=d$ and $\id_{A\opp}(A)=\infty$.
\item The functor $F=M\otimesL_R\mathord{-}$ is fully faithful on $\operatorname{per}(R)$, and $F^nR\in\mathcal T_n\setminus\mathcal T_{n+1}$ for each $n\ge0$. Hence~$\operatorname{per}(R)=\mathcal T_0\supsetneq\mathcal T_1\supsetneq\mathcal T_2\supsetneq\cdots$.
\end{enumerate}
\end{Theo}
\begin{proof}
Let $B$ be the algebra in Lemma~\ref{transfer:triangular} and $C=B\opp$. Set
\[
 R=B\otimes_k C,\qquad M=B\otimes_k DC,\qquad A=R\ltimes M\simeq B\otimes_k T(C).
\]
Here $M$ has the componentwise actions and $T(C)=C\ltimes DC$. Interchanging the factors identifies $R\opp$ with $R$. Expanding a central element in a $k$-basis of $C$ shows that its coefficients lie in $Z(B)=k$. Hence $Z(R)=1\otimes Z(C)=k$.

Restriction from a tensor product of algebras over $k$ to either factor preserves projectives and injectives since the tensor product is free over that factor on both sides.
In particular, restriction to $C$ gives $\id_R(R)=\infty$ since $\id_C(C)=\infty$. The same holds on the right since $R\simeq R\opp$.

To prove \textup{(2)} and \textup{(4)}, let $S$ be a $k$-algebra and $Y$ a nonzero injective left $S$-module.
By $k$-duality, tensor products of finite-dimensional injectives are injective. Tensoring an injective resolution of the left $B$-module $B$ with $Y$ therefore gives one of $B\otimes_k Y$ over $B\otimes_k S$.
Restriction to $B$ gives the reverse bound. Thus $\id_{B\otimes_k S}(B\otimes_k Y)=\id_B(B)$.
Apply this equality on both sides with $(S,Y)=(C,DC)$ and $(T(C),T(C))$, using self-injectivity of $T(C)$.
For projective dimensions, tensor projective resolutions of $DC$ with $B$ and restrict to $C$ for the reverse bounds. By duality and Lemma~\ref{transfer:triangular}, we obtain
\[
\begin{aligned}
 \id_R(M)&=\id_A(A)=d, & \id_{R\opp}(M)&=\id_{A\opp}(A)=\infty,\\
 \pd_R(M)&=\pd_C(DC)=d, & \pd_{R\opp}(M)&=\pd_{C\opp}(DC)=\infty.
\end{aligned}
\]

For \textup{(3)}, the same projective resolution of the left $R$-module $M$ gives
\[
 \Ext_R^i(M,M)\simeq B\opp\otimes_k\Ext_C^i(DC,DC)\qquad(i\ge0).
\]
In degree zero, duality identifies $C\opp$ with $\End_C(DC)$ via the right action. Thus the right action on $M$ induces the isomorphism $R\opp\simeq\End_R(M)$.
The higher groups vanish since $DC$ is an injective left $C$-module.
The same argument over $R\opp$ gives the other action isomorphism and self-orthogonality of the right $R$-module $M$.
Under the first isomorphism, the bimodule endomorphisms correspond to $Z(R\opp)=k$.

Since $\pd_R(M)=d$, the functor $F$ preserves $\operatorname{per}(R)$. Part~\textup{(3)} gives full faithfulness on the shifts of $R$. Taking thick closures in both variables as in Remark~\ref{prelim:generator-test} gives full faithfulness on $\operatorname{per}(R)$.
By \textup{(1)(2)(4)}, Corollary~\ref{extension:strict} gives $\mathcal T_{n+1}\subsetneq\mathcal T_n$ for all $n\ge0$. Since $F^nR$ generates $\mathcal T_n$, it cannot belong to $\mathcal T_{n+1}$.
\end{proof}

\begin{proof}[\textup{\textbf{Proof of Theorem~\ref{intro:transfer}.}}\nopunct]
Replacing a counterexample $E$ over $k$ by $E\opp$ if necessary, we may assume that $\id_E(E)<\infty$ and $\id_{E\opp}(E)=\infty$.
By Theorem~\ref{transfer:detail}\textup{(1)(3)}, $R$ satisfies Gorenstein symmetry and $M$ is indecomposable as an $R$-bimodule since $\End_{R^e}(M)=k$. Now apply \textup{(4)(5)}.
\end{proof}

\Needspace{9\baselineskip}
We record a consequence for Wakamatsu tilting modules.
A self-orthogonal left $R$-module $U$ is called a \emph{Wakamatsu tilting module} if there is an exact sequence $0\to R\to U_0\to U_1\to\cdots$ that remains exact under $\Hom_R(-,U)$ and has $U_i\in\add(U)$ for every $i\ge0$.
An $R$-bimodule $U$ is \emph{Wakamatsu tilting} if it is Wakamatsu tilting on both sides and the actions induce isomorphisms $R\opp\simeq\End_R(U)$ and $R\simeq\End_{R\opp}(U)$.

\begin{Koro}\label{transfer:wakamatsu}
Let $R$ and $M$ be as in Theorem~\ref{transfer:detail}. Then $M$ is a Wakamatsu tilting $R$-bimodule. The left $R$-module $M$ has finite projective and injective dimensions but is neither tilting nor cotilting.
\end{Koro}
\begin{proof}
Take a projective resolution $\cdots\to P_1\to P_0\to M\to0$ of the right $R$-module $M$. By Theorem~\ref{transfer:detail}\textup{(3)}, applying $\Hom_{R\opp}(-,M)$ gives an exact sequence
\[
 0\longrightarrow R\longrightarrow\Hom_{R\opp}(P_0,M)\longrightarrow\Hom_{R\opp}(P_1,M)\longrightarrow\cdots.
\]
All terms after $R$ belong to $\add({}_RM)$. We show that applying $\Hom_R(-,M)$ recovers the original resolution. For a right $R$-module $X$, consider the natural evaluation map
\[
 X\longrightarrow\Hom_R(\Hom_{R\opp}(X,M),M).
\]
For $X=R$, this map sends $r$ to right multiplication by $r$ on $M$. It is an isomorphism of right $R$-modules by Theorem~\ref{transfer:detail}\textup{(3)} and hence so is the evaluation map for each $P_i$.
For $X=M$, the left action identifies $\Hom_{R\opp}(M,M)$ with $R$, so evaluation becomes the identity on $M$ under $\Hom_R(R,M)\simeq M$.
Naturality now identifies the resulting sequence with the original resolution. Thus the left $R$-module $M$ is Wakamatsu tilting. Interchanging left and right proves that $M$ is a Wakamatsu tilting $R$-bimodule.

By Theorem~\ref{transfer:detail}\textup{(1)(2)}, the left $R$-module $M$ has finite projective and injective dimensions, but $\id_R(R)=\pd_R(DR)=\infty$.
If $M$ were tilting, a finite coresolution of $R$ by modules in $\add({}_RM)$ would give $\id_R(R)<\infty$. If $M$ were cotilting, a finite resolution of $DR$ by modules in $\add({}_RM)$ would give $\pd_R(DR)<\infty$.
\end{proof}

\begin{Rem}\label{transfer:powers}
In Theorem~\ref{transfer:detail}, let $\mathcal K=\operatorname{per}(R)$. Since $F^n$ is fully faithful for every $n\ge0$, we have $\End_{\mathcal K}(F^nR)\simeq R\opp$ and $\Hom_{\mathcal K}(F^nR,F^nR[i])=0$ for all $i\ne0$.
Thus, if the Gorenstein symmetry conjecture fails over $k$, the hypothesis $\pd_R(M)\le1$ in Corollary~\ref{extension:finite-hom} cannot be weakened to $\pd_R(M)<\infty$, even under this stronger vanishing condition.
\end{Rem}

\appendix
\section{Stabilization and descending chains in hereditary categories}\label{hered:appendix}

We prove Theorem~\ref{hereditary:heart-stabilization} and characterize \textup{(FDCC)} for connected hereditary algebras over algebraically closed fields.

\subsection{Stabilization in hereditary hearts}\label{hered:heart-proof}

Throughout this subsection, $\mathcal H$ is an essentially small Ext-finite hereditary
abelian category and $\mathcal K=\Db{\mathcal H}$. By hereditary splitting and Ext-finiteness, $\mathcal K$ is proper and Krull--Schmidt.

In Lemma~\ref{hered:ext-graph}, an acyclic Ext-quiver gives an exceptional sequence. A directed cycle gives an object whose Euler pairing with every object of the subcategory is nonpositive in both orders.

\Needspace{3\baselineskip}
An object $E$ of a $k$-linear triangulated category $\mathcal L$ is \emph{exceptional}
if $\End_{\mathcal L}(E)$ is a finite-dimensional division $k$-algebra and
$\Hom_{\mathcal L}(E,E[r])=0$ for every $r\ne0$. An ordered sequence
$(E_1,\ldots,E_t)$ of exceptional objects in $\mathcal L$ is an \emph{exceptional sequence}
if $\Hom_{\mathcal L}(E_j,E_i[r])=0$ for all $j>i$ and all $r\in\mathbb Z$.

\begin{Lem}[{\cite[Lemmas~3.1 and~3.2]{RVdB}}]\label{hered:exceptional}
Let $(E_1,\ldots,E_t)$ be an exceptional sequence in a proper idempotent-complete triangulated category $\mathcal L$, and set $\mathcal U=\thick_{\mathcal L}(E_1,\ldots,E_t)$. Then the inclusion $j:\mathcal U\hookrightarrow\mathcal L$ has a left adjoint $j^*$ and a right adjoint $j^!$.
\end{Lem}
\begin{proof}
Let $\mathcal B$ be the triangulated subcategory generated by $E_1,\ldots,E_t$.
Reiten and Van den Bergh use the reverse order for exceptional sequences. Since $\mathcal L$ is proper, their Lemmas~3.1 and~3.2 applied to $(E_t,\ldots,E_1)$ give a right adjoint
to the inclusion of $\mathcal B$ and yield $\mathcal B={}^\perp(\mathcal B^\perp)$.
Thus $\mathcal B$ is closed under direct summands and equals $\mathcal U$.
Applying the same result to $(E_1,\ldots,E_t)$ in $\mathcal L^{\rm op}$ gives a
right adjoint to $j^{\rm op}$ and hence a left adjoint to $j$.
\end{proof}

Since $\mathcal H$ is hereditary, every $X\in\mathcal K$ splits as
$X\simeq\bigoplus_q H^q(X)[-q]$ by \cite[Proposition~4.4.15]{Krause}.
Thus a thick subcategory of $\mathcal K$ is determined by its intersection with $\mathcal H$.

A full additive subcategory of $\mathcal H$ is \emph{wide} if it is
closed under kernels, cokernels and extensions in $\mathcal H$. For any length category $\mathcal W$ and any set $\Sigma$ of isomorphism
classes of its simple objects, let $\mathcal W_\Sigma$ denote the full subcategory
of objects whose composition factors represent classes in $\Sigma$.

\Needspace{4\baselineskip}
\begin{Lem}\label{hered:wide}
Let $\mathcal T$ be a thick subcategory of $\mathcal K$, and put
$\mathcal W=\mathcal T\cap\mathcal H$. Then the following hold.
\begin{enumerate}
\item The subcategory $\mathcal W$ is wide in $\mathcal H$. An object $X\in\mathcal K$
belongs to $\mathcal T$ if and only if $H^q(X)\in\mathcal W$ for every $q\in\mathbb Z$.
In particular, $\mathcal T=\thick_{\mathcal K}(\mathcal W)$.
\item Suppose that $\mathcal T=\thick_{\mathcal K}(C)$ and $\mathcal W$ is a
length category. Then every simple object of $\mathcal W$ is isomorphic to
a composition factor of some $H^q(C)$ in $\mathcal W$. In particular,
$\mathcal W$ has only finitely many simple objects up to isomorphism.
\end{enumerate}
\end{Lem}
\begin{proof}
Since $\mathcal H$ is hereditary, \cite[Proposition~4.4.17]{Krause} shows that
$\mathcal W$ is wide and that the inclusion \mbox{$\mathcal W\hookrightarrow\mathcal H$} induces an equivalence $\Db{\mathcal W}\simeq\mathcal T$.
The decomposition $X\simeq\bigoplus_q H^q(X)[-q]$ gives the membership criterion
and the equality $\mathcal T=\thick_{\mathcal K}(\mathcal W)$ in \textup{(1)}.

For \textup{(2)}, let $\Sigma$ be the set of isomorphism classes of composition factors of
the $H^q(C)$ in $\mathcal W$. This set is finite since $C$ is bounded and
$\mathcal W$ is a length category. As $\mathcal W_\Sigma$ is a Serre subcategory
of $\mathcal W$, the long exact cohomology sequence shows that the objects of
$\mathcal T$ with cohomology in $\mathcal W_\Sigma$ form a thick subcategory of
$\mathcal T$. This subcategory contains $C$ and hence equals $\mathcal T$. In particular,
every simple object of $\mathcal W$ belongs to $\mathcal W_\Sigma$ and represents a class in $\Sigma$.
\end{proof}

For a wide length subcategory $\mathcal W$ of $\mathcal H$, choose one representative of each isomorphism class of simple objects in $\mathcal W$.
These representatives form the vertices of the Ext-quiver of $\mathcal W$.
We draw a single arrow $S\to T$ whenever $\Ext^1_{\mathcal W}(S,T)\ne0$.
For $Y\in\mathcal W$, write $\operatorname{supp}Y$ for the set of vertices represented among its
composition factors. Since $\mathcal W$ is closed under extensions,
$\Ext^1_{\mathcal W}(X,Y)\simeq\Ext^1_{\mathcal H}(X,Y)$ for all $X,Y\in\mathcal W$.
Thus the Euler form of $\Db{\mathcal H}$ satisfies $\chi(X,Y)=\dim_k\Hom_{\mathcal W}(X,Y)-\dim_k\Ext^1_{\mathcal W}(X,Y)$.

\Needspace{6\baselineskip}
\begin{Lem}\label{hered:ext-graph}
Let $\mathcal W$ be a wide length subcategory of $\mathcal H$ with finitely many simple objects up to isomorphism. Then the following hold.
\begin{enumerate}
\item If the underlying undirected graph of the Ext-quiver is nonempty and connected, there exists
an indecomposable object $X\in\mathcal W$ such that every simple object of $\mathcal W$
occurs, up to isomorphism, exactly once as a composition factor of $X$ in $\mathcal W$. If the Ext-quiver
has a directed cycle, every such $X$ is nonprojective in $\mathcal W$.
\item If the Ext-quiver is acyclic, we can number its vertices $S_1,\ldots,S_t$
so that every arrow $S_i\to S_j$ satisfies $i<j$. With any such numbering,
$(S_1,\ldots,S_t)$ is an exceptional sequence generating $\thick_{\Db{\mathcal H}}(\mathcal W)$.
\item Suppose that the Ext-quiver contains a directed cycle. Choose distinct
vertices $U_1,\ldots,U_m$ with arrows $U_i\to U_{i+1}$ for $1\le i\le m$,
where $U_{m+1}=U_1$. We allow a loop $(m=1)$. Then there is an indecomposable
$Z\in\mathcal W$ whose composition factors in $\mathcal W$ are $U_1,\ldots,U_m$,
each occurring once.
For any $Z$ with these factors, $\chi(T,Z)\le0$ and $\chi(Z,T)\le0$ for all $T\in\mathcal W$.
\end{enumerate}
\end{Lem}
\begin{proof}
For \textup{(1)}, we construct $X$ by starting with any simple object and adjoining one
new composition factor at a time while preserving indecomposability. Suppose that
$Y$ is indecomposable and has pairwise nonisomorphic composition factors in $\mathcal W$. If its support is proper, connectedness gives a simple object $S$
outside the support that is adjacent to a vertex in it. Since $S$ is not a composition
factor of $Y$, we have $\Hom_{\mathcal W}(S,Y)=\Hom_{\mathcal W}(Y,S)=0$. Additivity of the Euler form gives
\[
 \dim_k\Ext^1_{\mathcal W}(Y,S)=\sum_{T\in\operatorname{supp}Y}\dim_k\Ext^1_{\mathcal W}(T,S),\qquad
 \dim_k\Ext^1_{\mathcal W}(S,Y)=\sum_{T\in\operatorname{supp}Y}\dim_k\Ext^1_{\mathcal W}(S,T).
\]
By adjacency, at least one sum is positive.
We claim that every nonsplit extension in either direction has an indecomposable middle term.
Consider first a nonsplit sequence $0\to Y\to E\to S\to0$. If $E=U\oplus V$ with both summands nonzero,
exactly one summand, say $U$, has $S$ as a composition factor. The quotient map
vanishes on $V$, so $Y\simeq\ker(U\to S)\oplus V$. Since $Y$ is indecomposable,
$\ker(U\to S)=0$. Hence $U\to S$ is an isomorphism, contradicting the choice of a nonsplit extension.
The dual argument applies to a nonsplit extension of $Y$ by $S$. In either case,
the composition factors of $E$ are those of $Y$ together with one copy of $S$.
Induction gives the required $X$.

Suppose that $X$ is projective in $\mathcal W$. We show that every arrow goes from a
later to an earlier factor in any composition series of $X$. Fix a series
$0=X_0\subset X_1\subset\cdots\subset X_s=X$ and write $S_i=X_i/X_{i-1}$.
Projectivity in $\mathcal W$ and extension closure give $\Ext^1_{\mathcal H}(X,S_j)=0$
for all $j$. Since $\mathcal H$ is hereditary, $\Ext^2_{\mathcal H}(X/X_i,S_j)=0$,
so restriction along $X_i\hookrightarrow X$ gives a surjection
$\Ext^1_{\mathcal H}(X,S_j)\to\Ext^1_{\mathcal H}(X_i,S_j)$. Thus
$\Ext^1_{\mathcal H}(X_i,S_j)=0$, and the boundary map
$\Hom_{\mathcal H}(X_{i-1},S_j)\to\Ext^1_{\mathcal H}(S_i,S_j)$ is surjective. An arrow $S_i\to S_j$
therefore gives an epimorphism $X_{i-1}\to S_j$ in $\mathcal W$. Since $S_j$ occurs only once, $j<i$. This excludes a directed cycle.

For \textup{(2)}, we number the vertices of the acyclic Ext-quiver by successively removing
a vertex with no incoming arrows. In any numbering with all arrows directed from
smaller to larger indices, $\Ext^1_{\mathcal W}(S_j,S_i)=0$ for $j>i$, and the absence of loops
gives $\Ext^1_{\mathcal W}(S_i,S_i)=0$. By Schur's lemma, each $\End_{\mathcal W}(S_i)$ is a division algebra and $\Hom_{\mathcal W}(S_j,S_i)=0$ for $j\ne i$. All extensions in degrees at least two vanish in the hereditary category $\mathcal H$. Thus $(S_1,\ldots,S_t)$ is an exceptional sequence in $\Db{\mathcal H}$. It generates
$\thick_{\Db{\mathcal H}}(\mathcal W)$ because every object of $\mathcal W$
has a finite composition series.

For \textup{(3)}, let $\Sigma$ be the set of isomorphism classes of $U_1,\ldots,U_m$.
Since $\mathcal W_\Sigma$ is a Serre subcategory of $\mathcal W$ and $\mathcal W$ is wide in $\mathcal H$,
$\mathcal W_\Sigma$ is wide in $\mathcal H$. In particular, its Ext-quiver retains all arrows of the cycle and is connected.
By \textup{(1)}, there is an indecomposable $Z\in\mathcal W_\Sigma$ with each $U_i$ occurring exactly once
as a composition factor. It remains indecomposable in $\mathcal H$ because $\mathcal W_\Sigma$ is closed under direct summands in $\mathcal H$.

To prove the two Euler inequalities, it suffices to consider simple objects $T$,
since every object of $\mathcal W$ has finite length and $\chi$ is additive
in each variable. Every $Z$ with these composition factors has class
$[Z]=[U_1]+\cdots+[U_m]$ in $K_0(\Db{\mathcal H})$, by the triangles of a
composition series.
If $T$ is outside the cycle, then $\Hom_{\mathcal W}(T,U_i)=\Hom_{\mathcal W}(U_i,T)=0$ for all $i$,
so both Euler pairings are nonpositive. If $T$ lies on the cycle, the only positive term in each Euler pairing is
$\dim_k\End_{\mathcal W}(T)$.
For simple objects $S,S'$, pullback and pushout make $\Ext^1_{\mathcal W}(S,S')$ a right
$\End_{\mathcal W}(S)$-space and a left \mbox{$\End_{\mathcal W}(S')$-space}, respectively. These endomorphism
rings are division algebras, so any nonzero $\Ext^1_{\mathcal W}(S,S')$ has $k$-dimension at
least $\max\{\dim_k\End_{\mathcal W}(S),\dim_k\End_{\mathcal W}(S')\}$. The outgoing arrow at $T$
therefore contributes an Ext term of dimension at least $\dim_k\End_{\mathcal W}(T)$ to
$\chi(T,Z)$, and the incoming arrow does the same for $\chi(Z,T)$.
Since the Ext terms occur with a minus sign, both inequalities follow.
\end{proof}

\begin{proof}[\textup{\textbf{Proof of Theorem~\ref{hereditary:heart-stabilization}.}}\nopunct]
We adapt Tang's use of the Euler pairing in step~\textup{(i)} and of relative Serre duality in
steps~\textup{(iv)} and~\textup{(v)} (see~\cite[proof of Theorem~3.4, equations (3.6)--(3.9)]{Tang}).
When $F$ has a right adjoint, Lemma~\ref{abstract:equivalences}\textup{(3)}
reduces the equality $\mathcal T_a=\mathcal T_{a+1}$ to a question of right orthogonality.
Under hypothesis~\textup{(3)}, we prove the same equality using left orthogonality and
left admissibility of $\mathcal T_{a+1}$.

\emph{(i) We first prove that for all integers $d,e\ge a$,}
\[
 \mathcal T_d\cap\mathcal T_e^\perp=0
 \qquad\text{and}\qquad
 \mathcal T_d\cap{}^\perp\mathcal T_e=0.
\]
Let $B=K_0(F)\otimes_{\mathbb Z}\operatorname{id}_{\mathbb R}:V\to V$ and let $U_n\subseteq V$ be the real span
of the classes $v(T)$ for $T\in\mathcal T_n$. We show that $U_n$ is independent of $n$ for $n\ge a$.
For such $n$, the equivalence
$F:\mathcal T_n\to\mathcal T_{n+1}$ of Lemma~\ref{abstract:equivalences}\textup{(1)}
gives $BU_n=U_{n+1}\subseteq U_n$. Taking Euler characteristics in $(\mathrm M_a)$
gives $\chi(x,y)=\chi(Bx,By)$ for $x\in U_n$ and $y\in V$, since $\mathcal T_n\subseteq\mathcal T_a$. If $Bx=0$, then
$\chi(x,V)=0$, so $x=0$ by hypothesis~\textup{(1)}. Thus $B$ is injective on
the finite-dimensional space $U_n$, and $U_{n+1}=U_n$.

We next show that the restriction of $\chi$ to this common subspace $U=U_a$ is nondegenerate.
Since $BU=U$, we have $B^aU=U$, while $F^a(\mathcal K)\subseteq\mathcal T_a$
gives $B^aV\subseteq U$.
Let $u$ lie in the left radical of $\chi|_U$, so that $\chi(u,U)=0$.
Write $u=B^ax$ with $x\in U$. Iterating the Euler identity gives
$\chi(x,y)=\chi(u,B^ay)=0$ for every $y\in V$. Hence $x=0$ and $u=0$.
Thus $U\to\Hom_{\mathbb R}(U,\mathbb R)$, $u\mapsto\chi(u,-)|_U$, is an
isomorphism by finite dimensionality. The right radical of $\chi|_U$ is therefore zero as well.

If either intersection in \textup{(i)} is nonzero, it contains a nonzero indecomposable
$H\in\mathcal H$ by hereditary splitting and closure under shifts and direct summands. Then $v(H)\in U_d=U$. If $H\in\mathcal T_e^\perp$, then $\chi(U_e,v(H))=0$. If $H\in{}^\perp\mathcal T_e$, then $\chi(v(H),U_e)=0$. Since $U_e=U$, nondegeneracy on $U$ would
give $v(H)=0$, contrary to hypothesis~\textup{(2)}.

\emph{(ii) If $F$ has a right adjoint $G$, we use \textup{(i)} to prove
stabilization and then obtain both adjoints to the inclusion of $\mathcal T_a$.}
With $d=a$ and $e=2a+1$, the first
vanishing in \textup{(i)} is precisely the criterion in
Lemma~\ref{abstract:equivalences}\textup{(3)} for $\mathcal T_a=\mathcal T_{a+1}$.
Theorem~\ref{abstract:fitting}\textup{(1)} now gives right admissibility.
To obtain left admissibility, we use the Serre functor $S$. For $X,Y\in\mathcal K$,
Serre duality and $F\dashv G$ give natural isomorphisms
\[
 \Hom_{\mathcal K}(S^{-1}GSX,Y)\simeq D\Hom_{\mathcal K}(Y,GSX)
 \simeq D\Hom_{\mathcal K}(FY,SX)\simeq\Hom_{\mathcal K}(X,FY).
\]
Thus $S^{-1}GS$ is a left adjoint to $F$, and Theorem~\ref{abstract:fitting}\textup{(4)}
gives left admissibility. This proves the theorem in this case using only
hypotheses~\textup{(1)} and~\textup{(2)}.

\emph{(iii) Under hypothesis~\textup{(3)}, we reduce the conclusion to proving
left admissibility for each orthogonal factor of $\mathcal T_{a+1}$.}
Put $b=a+1$. Suppose that $\mathcal T_b$ is left admissible. For each $L\in\mathcal T_a$,
the cone of the unit from $L$ to its left projection onto $\mathcal T_b$ belongs
to $\mathcal T_a\cap{}^\perp\mathcal T_b=0$ by \textup{(i)}. Thus $L\in\mathcal T_b$,
so $\mathcal T_a=\mathcal T_b$. Right admissibility now follows from
Theorem~\ref{abstract:fitting}\textup{(1)}. The zero subcategory is left admissible,
so we may assume $\mathcal T_b\ne0$.

To apply hypothesis~\textup{(3)}, choose an orthogonal decomposition
$\mathcal T_b=\bigoplus_{i=1}^s\mathcal B_i$ with as many nonzero factors as possible.
In any such decomposition, the projection of $F^bC$ onto each factor generates that factor.
Thus the number of nonzero factors is bounded by the number of indecomposable summands
of $F^bC$. A maximal choice exists, and each $\mathcal B_i$ is finitely generated
and orthogonally indecomposable. If each $\mathcal B_i$ is left admissible in $\mathcal K$,
the direct sum of their left projections gives the required left adjoint for $\mathcal T_b$.

We compare $\mathcal T_b$ with $\mathcal T_c$ for $c=2b$. This choice lets us use $F^b$
in two ways. It sends every object of $\mathcal K$ into $\mathcal T_b$, including the Serre
images used below, and it restricts to an equivalence $\mathcal T_b\to\mathcal T_c$
by Lemma~\ref{abstract:equivalences}\textup{(1)}.

Set $\mathcal C_i=\mathcal T_c\cap\mathcal B_i$. Since $\mathcal T_c$ is closed under direct summands,
$\mathcal T_c=\bigoplus_i\mathcal C_i$. If $\mathcal C_i=0$, orthogonality to the other factors gives
$\mathcal B_i\subseteq\mathcal T_b\cap\mathcal T_c^\perp=0$ by \textup{(i)}.
All $s$ factors are therefore nonzero, and $s$ is maximal since $\mathcal T_c\simeq\mathcal T_b$. Hence each $\mathcal C_i$ is orthogonally
indecomposable and is generated by the corresponding \mbox{projection of $F^cC$}.

Suppose that $\mathcal C_i$ is left admissible in $\mathcal K$. For $L\in\mathcal B_i$ the cone of the unit of its left projection onto
$\mathcal C_i$ lies in $\mathcal B_i\cap{}^\perp\mathcal C_i$. It is also left
orthogonal to $\mathcal C_j\subseteq\mathcal B_j$ for $j\ne i$, so it lies in
$\mathcal T_b\cap{}^\perp\mathcal T_c=0$. Thus $L\in\mathcal C_i$, proving $\mathcal C_i=\mathcal B_i$. In particular,
if $\mathcal B_i$ fails to be left admissible, so does $\mathcal C_i$.

\emph{(iv) Suppose that $\mathcal B_i$ is not left admissible. We construct a nonzero
indecomposable $Z\in\mathcal B_i\cap\mathcal H$ and derive the duality formula
needed to prove $\chi(U,v(Z))=0$.}
Since $v(Z)\in U$, this vanishing would force $v(Z)=0$ by nondegeneracy,
contrary to hypothesis~\textup{(2)}.

Fix such an $i$. By \textup{(iii)}, $\mathcal C_i$ also fails to be left admissible.
Set $\mathcal W_b=\mathcal B_i\cap\mathcal H$ and $\mathcal W_c=\mathcal C_i\cap\mathcal H$.
By hypothesis~\textup{(3)} and Lemma~\ref{hered:wide}, these are wide length categories
with finitely many simple objects up to isomorphism, and they generate their respective factors. If either Ext-quiver
were disconnected, the simples in distinct components would be orthogonal in all
degrees by heredity. The thick subcategories generated by the simple objects in each connected component would then give an orthogonal decomposition of the corresponding factor. Hence both Ext-quivers are connected.
Each quiver contains a directed cycle, since an acyclic quiver would give a generating
exceptional sequence by Lemma~\ref{hered:ext-graph}\textup{(2)}, and hence left
admissibility by Lemma~\ref{hered:exceptional}.

Choose a directed cycle in the Ext-quiver of $\mathcal W_b$.
Let $Z\in\mathcal W_b$ be the indecomposable object supplied by
Lemma~\ref{hered:ext-graph}\textup{(3)} for this cycle, and put $z=v(Z)$. For every $T\in\mathcal W_b$, the lemma gives
\[
 \chi(v(T),z)\le 0,\qquad \chi(z,v(T))\le 0.
\]
The classes of objects of $\mathcal T_c$ span $U$, and all factors $\mathcal C_j$ with $j\ne i$
are orthogonal to $Z$. By hereditary splitting it suffices to prove that $\chi(-,z)$
vanishes on the classes of objects of $\mathcal W_c$.
By Lemma~\ref{hered:ext-graph}\textup{(1)}, choose an indecomposable nonprojective
$X\in\mathcal W_c$ with each simple object of $\mathcal W_c$ occurring exactly once as a composition factor up to isomorphism.
Since $\mathcal W_c\subseteq\mathcal W_b$, each of these simple objects contributes a
nonpositive term to $\chi(v(X),z)$. Thus it suffices to prove $\chi(v(X),z)=0$.

To obtain the opposite inequality, we use Serre duality in $\mathcal K$.
Let $Q:\mathcal T_c\to\mathcal T_b$ be a quasi-inverse to
$F^b|_{\mathcal T_b}$. Since $F^b(\mathcal K)\subseteq\mathcal T_b$, we have
$P:=F^bS(QX)\in\mathcal T_b$. For $T\in\mathcal T_c$ we have natural isomorphisms
\[
 D\Hom_{\mathcal T_c}(X,T)\simeq D\Hom_{\mathcal T_b}(QX,QT)
 \simeq\Hom_{\mathcal K}(QT,S(QX))\simeq\Hom_{\mathcal K}(T,P).
\]
The middle isomorphism uses the fullness of $\mathcal T_b$ in $\mathcal K$ and Serre
duality in $\mathcal K$. The last follows by applying
$F^b$ to both arguments using Lemma~\ref{abstract:equivalences}\textup{(1)},
since $QT\in\mathcal T_b\subseteq\mathcal T_a$ and $F^bQT\simeq T$.

We claim that $P$ is indecomposable. By Yoneda's lemma and $k$-duality,
the endomorphism ring of $D\Hom_{\mathcal T_c}(X,-)$ is isomorphic to the local
ring $\End_{\mathcal T_c}(X)$. Hence $\Hom_{\mathcal K}(-,P)|_{\mathcal T_c}$ is indecomposable.
Every nonzero summand of $P$ induces a nonzero functor on $\mathcal T_c$
by $\mathcal T_b\cap\mathcal T_c^\perp=0$. A nontrivial decomposition of $P$
would therefore split the restricted functor.

Since $X\in\mathcal C_i\subseteq\mathcal B_i$ and
$\Hom_{\mathcal K}(X,P)\simeq D\End_{\mathcal T_c}(X)\ne0$, orthogonality of the
factors of $\mathcal T_b$ forces $P\in\mathcal B_i$. Hereditary splitting gives $P\simeq Y[h]$ for some
$Y\in\mathcal W_b$. Since $X,Y\in\mathcal H$ and $\Hom_{\mathcal K}(X,Y[h])\ne0$, we have $h\in\{0,1\}$. Nonprojectivity of $X$ in $\mathcal W_c$ gives an object
$T'\in\mathcal W_c$ with $\Ext^1_{\mathcal W_c}(X,T')\ne0$. As $\mathcal W_c$
is full and \mbox{extension-closed} in $\mathcal H$, evaluation at $T'[1]$ gives
$\Hom_{\mathcal K}(T',Y[h-1])\simeq D\Ext^1_{\mathcal W_c}(X,T')\ne0$.
Heredity now gives $h-1\in\{0,1\}$, so $h=1$.

\emph{(v) We use the resulting duality to show that $\chi(v(X),z)=0$.}
For $T\in\mathcal T_c$, the duality at $T[r]$ identifies $D\Hom_{\mathcal T_c}(X,T[r])$
with $\Hom_{\mathcal K}(T,Y[1-r])$. Since $\mathcal T_c$ is full in $\mathcal K$,
taking the alternating sum and replacing $r$ by $1-r$ gives
$\chi(v(X),v(T))=-\chi(v(T),v(Y))$. The classes $v(T)$ span $U_c=U_b$.
Thus, even though $Z$ was chosen in $\mathcal W_b$, linearity lets us evaluate
the identity at $z=v(Z)$. Since $X,Y\in\mathcal W_b$, applying the first inequality in \textup{(iv)}
to $X$ and the second to $Y$ gives $0\ge\chi(v(X),z)=-\chi(z,v(Y))\ge0$.
It follows that $\chi(v(T),z)=0$ for every simple $T$ of $\mathcal W_c$,
since these nonpositive terms sum to $\chi(v(X),z)=0$. Additivity along composition series
gives the same vanishing throughout $\mathcal W_c$, and hereditary splitting then
gives it throughout $\mathcal C_i$. For $j\ne i$, every object of
$\mathcal C_j\subseteq\mathcal B_j$ is orthogonal to $Z\in\mathcal B_i$.
Thus the pairing with $z$ vanishes on all of $\mathcal T_c$, whose classes span $U$.
We have proved $\chi(U,z)=0$, so nondegeneracy on $U$ gives $z=0$. This contradicts
hypothesis~\textup{(2)} for the nonzero indecomposable object $Z\in\mathcal H$.

Every $\mathcal B_i$ is therefore left admissible in $\mathcal K$.
By \textup{(iii)}, $\mathcal T_a=\mathcal T_{a+1}$ and this subcategory is both
left and right admissible in $\mathcal K$.
\end{proof}

\subsection{Descending chains of finitely generated thick subcategories}\label{hered:fdcc-appendix}

For a tame hereditary algebra $H$ we use regular tubes to prove \textup{(FDCC)}. In the wild case we construct a strictly descending chain inside
a thick subcategory generated by two left $H$-modules.

\begin{Theo}\label{hereditary:fdcc-type}
Let $H$ be a connected hereditary algebra over an algebraically closed
field $k$. Then $\operatorname{per}(H)$ satisfies \textup{(FDCC)} if and only if $H$
has finite or tame representation type.
\end{Theo}
\begin{proof}
Up to Morita equivalence, $H=kQ$ for a finite connected acyclic quiver $Q$. Write
$\mathcal D=\operatorname{per}(H)=\Db{H}$.
If $H$ is representation-finite,
Corollary~\ref{prelim:artinian-dynkin}\textup{(1)} gives a finite lattice of thick
subcategories.

Suppose that $H$ is tame, so $Q$ is Euclidean. Assume for a contradiction that there is an infinite strictly descending chain of finitely generated thick subcategories of $\mathcal D$. By Matou\v{s}ek's lemma, some term of the chain is contained in the thick subcategory generated by the left $H$-modules in the regular components (see~\cite[Lemma~2.25]{Matousek}). Write this term as $\mathcal U=\thick(P)$. The indecomposable summands of the left $H$-modules $H^j(P)$ lie in finitely many regular tubes. By hereditary splitting and orthogonality of distinct tubes in all degrees, $\mathcal U$ is contained in the direct sum of their bounded derived categories. Each of these categories has only finitely many thick subcategories by \cite[Corollary~9.2\textup{(2)} and Remark~9.3\textup{(1)(3)}]{KrauseStrings}.
Their finite direct sum has the same property since thick subcategories are determined by their projections. Thus only finitely many terms can follow $\mathcal U$, a contradiction.

Finally, suppose that $H$ is wild. By strict wildness, there is a fully faithful exact
$k$-linear functor from finite-dimensional left $k\langle x,y\rangle$-modules to
$H\text{-}\mathrm{mod}$ (see~\cite[Propositions~5 and~7]{Ariki}).
For $i=1,2$, let $S_i$ be the one-dimensional left $k\langle x,y\rangle$-module on which $x$ acts by $i-1$ and $y$ by zero.
For $i,j\in\{1,2\}$, make $E_{ij}=ku\oplus kv$ a left $k\langle x,y\rangle$-module by
$xu=(j-1)u$, $xv=(i-1)v$, $yu=0$ and $yv=u$. The submodule $ku$ is isomorphic
to $S_j$ and the quotient to $S_i$. This extension is nonsplit because $y$ acts
nontrivially on $E_{ij}$ and trivially on $S_j\oplus S_i$. Let $X_i$ denote the image of $S_i$. The functor preserves exact sequences and, by full faithfulness, reflects splitting and induces isomorphisms on Hom spaces. Thus $\End_H(X_i)=k$,
$\Hom_H(X_i,X_j)=0$ for $i\ne j$, and $\Ext^1_H(X_i,X_j)\ne0$ for all $i,j$.

Since $H$ is hereditary, every finite-dimensional left $H$-module has a projective resolution of length at most one.
Together with the Hom computations, this verifies the hypotheses of \cite[Lemma~3.5]{ELcurves}.
Hence the derived endomorphism algebra of $X_1\oplus X_2$ is formal.
By \cite[Lemma~3.2 and Proposition~3.9]{ELcurves}, $\thick(X_1,X_2)$ is equivalent to the
bounded derived category of finite-dimensional nilpotent right $kQ'$-modules, where $Q'$ has $\dim_k\Ext_H^1(X_j,X_i)$ arrows from $i$
to $j$. Here the reversed indices follow the right-module convention in
\cite[Remark~3.8]{ELcurves}. Thus $Q'$ has a loop at each vertex and arrows
in both directions between the two vertices.
For such a quiver, the proof of \cite[Proposition~3.13]{ELcurves} constructs an
infinite strictly descending chain of thick subcategories, each of which is generated by two objects. Its image in $\mathcal D$ shows that \textup{(FDCC)} fails.
\end{proof}

\medskip
\noindent\textbf{Acknowledgements.} The research was supported by the National Natural Science Foundation of China (Grant~12571035).

\Needspace{4\baselineskip}

\section*{Declaration of generative AI and AI-assisted technologies}

Before using AI in this project, the authors had begun studying trivial extensions as an approach to the Gorenstein symmetry conjecture for finite-dimensional algebras. They had observed that the conjecture is equivalent to the assertion that trivial extensions by bimodules preserve Gorenstein symmetry and had obtained partial results on Gorenstein symmetry for trivial extension algebras. The authors directed the research, contributed homological and categorical ideas, and took an active part in developing and revising the proofs. ChatGPT (OpenAI) provided substantial assistance in extending the initial results by suggesting possible generalizations and helping to develop arguments for them. It also assisted with the literature review and the drafting and reorganization of the manuscript. The authors critically reviewed the manuscript and take full responsibility for the final text, including its mathematical content and the accuracy of its references.

\Needspace{4\baselineskip}

\bigskip
\noindent\begin{minipage}[t]{.54\linewidth}\raggedright
\textsc{Hongxing Chen}\\
School of Mathematical Sciences \&\\Academy for Multidisciplinary Studies,\\
Capital Normal University, 100048 Beijing, P.~R.~China\\
Email: \href{mailto:chenhx@cnu.edu.cn}{\texttt{chenhx@cnu.edu.cn}}

\end{minipage}\hfill%
\begin{minipage}[t]{.35\linewidth}\raggedright
\textsc{Jiangsheng Hu}\\
School of Mathematics,\\Hangzhou Normal University,\\
Hangzhou 311121, P.~R.~China\\
Email: \href{mailto:hujs@hznu.edu.cn}{\texttt{hujs@hznu.edu.cn}}
\end{minipage}

\end{document}